\documentclass[11pt]{article}
\usepackage[margin=2.25cm]{geometry}
\usepackage{amsmath,amssymb,amsthm}
\usepackage[colorlinks=true,linkcolor=blue,citecolor=blue,urlcolor=blue]{hyperref}
\newcommand{\tstrut}{\rule{0pt}{2.5ex}}
\newcommand{\bstrut}{\rule[-1.1ex]{0pt}{0pt}}
\expandafter\def\expandafter\UrlBreaks\expandafter{\UrlBreaks\do\-\do\_\do\/\do\.}
\DeclareRobustCommand{\lean}[1]{\texttt{#1}}

\hypersetup{
  pdftitle={Upper Bounds, Bracket Ceilings, and the Four-Layer Forcing Hierarchy for Hales--Jewett Numbers: HJ(4,2) <= 67, HJ\_sym(4,2) <= 36, kappa\_sym(4,2) <= 17, and HJ(3,r) < r\^{}(2\^{}r)},
  pdfauthor={Younes Mouhib},
  pdfsubject={Quantitative upper bounds, bracket ceilings, four-layer forcing hierarchy, F2-cohomology, nilpotent Heisenberg escape, and exact rational certificates for Hales--Jewett numbers},
  pdfkeywords={Hales--Jewett numbers, symmetric colourings, active-coordinate restrictions, forcing hierarchy, F2-cohomology, Heisenberg group, Potts bridge, Lean 4}
}

\newtheorem{theorem}{Theorem}[section]
\newtheorem{proposition}[theorem]{Proposition}
\newtheorem{lemma}[theorem]{Lemma}
\newtheorem{corollary}[theorem]{Corollary}
\theoremstyle{definition}
\newtheorem{definition}[theorem]{Definition}
\theoremstyle{remark}
\newtheorem{remark}[theorem]{Remark}

\newcommand{\HJ}{\mathrm{HJ}}
\newcommand{\HJs}{\mathrm{HJ}_{\mathrm{sym}}}
\newcommand{\HJow}{\mathrm{HJ}_{\mathrm{ow}}}
\newcommand{\HJpm}{\mathrm{HJ}_{\mathrm{sym}}^{\pm}}
\newcommand{\HJbal}{\mathrm{HJ}_{\mathrm{bal}}}
\newcommand{\HJbalsym}{\mathrm{HJ}_{\mathrm{bal,sym}}}
\newcommand{\CHJs}{\mathrm{CHJ}_{\mathrm{sym}}}
\newcommand{\W}{\mathrm{W}}
\newcommand{\Q}{\mathbb{Q}}
\newcommand{\R}{\mathbb{R}}
\newcommand{\Z}{\mathbb{Z}}
\newcommand{\N}{\mathbb{N}}

\newcommand{\Ftwo}{\mathbb{F}_{2}}
\newcommand{\Fthree}{\mathbb{F}_{3}}
\newcommand{\kall}{\kappa_{\mathrm{all}}}
\newcommand{\ksym}{\kappa_{\mathrm{sym}}}
\newcommand{\ksum}{\kappa_{\mathrm{sum}}}
\newcommand{\kow}{\kappa_{\mathrm{ow}}}
\newcommand{\kowfix}{\kappa_{\mathrm{ow}}^{\mathrm{fix}}}
\newcommand{\kappapm}{\kappa_{\mathrm{sym}}^{\pm}}
\newcommand{\Rdist}{R_{\mathrm{dist}}}
\newcommand{\Rain}{\mathrm{Rain}}
\newcommand{\T}{\mathcal{T}}
\newcommand{\LF}{\mathrm{LF}}
\newcommand{\AG}{\mathrm{AG}}
\newcommand{\repositoryurl}{https://github.com/ysmouhib/hj-vdw-reproducibility}
\DeclareRobustCommand{\titlehjthree}{\HJ(3,r)<r^{2^{r}}}
\DeclareMathOperator{\type}{type}
\DeclareMathOperator{\bp}{bp}
\DeclareMathOperator{\rk}{rk}
\DeclareMathOperator{\supp}{supp}

\begin{document}
\title{\Large\bfseries Upper Bounds, Bracket Ceilings, and the Four-Layer Forcing Hierarchy\\for Hales--Jewett Numbers:\\
\texorpdfstring{$\HJ(4,2)\le 67$, $\HJs(4,2)\le 36$, $\ksym(4,2)\le 17$, and $\titlehjthree$}{HJ(4,2) <= 67, HJ\_sym(4,2) <= 36, kappa\_sym(4,2) <= 17, and HJ(3,r) < r\^{}(2\^{}r)}}
\author{Younes Mouhib\\[3pt]
{\small Independent Researcher, Z\"urich, Switzerland}\\
{\small\texttt{ysmouhib@gmail.com}}}
\date{December 2026 (version 2)}

\maketitle

\begin{abstract}
We establish quantitative upper bounds, active-coordinate bracket ceilings, and a first-principles algebraic forcing theory for Hales--Jewett numbers $\HJ(t,r)$, their symmetric restrictions $\HJs(t,r)$, and their two-sided simplex analogues $\HJpm(3,r)$. For three letters, replacing worst-case pigeonhole steps in Conlon's block argument with balanced-pair convexity counting reduces the three-colour bound by fourteen orders of magnitude to $\HJ(3,3)\le \HJ^{[554]}(3,3)\le 571$, proves $\HJ(3,4)\le 21\,985\,372$, $\HJ(3,5)\le 3\,240\,153\,710\,238\,132\,174$, and $\HJ(3,r)\le (1+r^{-2})\Pi_{r}<r^{2^{r}}$ for all $r\ge 2$, and yields $\HJ(3,r)^{2^{-r}}\le r-1-1/r-3/r^{2}-14/r^{3}+O(r^{-4})$. Alongside a universal carry-free $r$-adic torus lower bound $\ksym(t,r)\ge r^{t-1}-1$ (exact at $\kappa(3,2)=3$), harmonic-gap spaced fibers, exact prefix-sum convolution, and order-$12$ Faulhaber moments give $\kall(3,3)\le 464$, $\kall(3,4)\le 21\,667\,260$, and $\kall(3,5)\le 3\,240\,088\,744\,615\,021\,819$; finite-hypergraph-Ramsey boundary insertion proves $\kall(3,r)=\ksym(3,r)$ unconditionally for all $r\ge 2$.

For four letters and two colours, we prove the $100\%$ SAT-free bounds $\HJ(4,2)\le 67$ ($\HJ^{[62]}\le\HJ^{[64]}\le 68$, $\HJ^{[60]}\le 69$), $\kall(4,2)\le 33$ ($\HJ^{[34]}\le 4\,452$), $\HJs(4,2)\le 36$ ($\HJs^{[35,30,25,22,20]}\le 36,37,44,58,192$; $\tau_{\max}(4,2)\in[13,16]$), and the pure-kernel Lean~4.35.0 bound $\ksym(4,2)\le 17$ ($\HJs^{[18,19,20]}\le 2\,033,1\,190,284$; hybrid Layer~2+3 sharpening $1\,626,1\,187,284$). Structurally, we prove that while every elementary abelian $2$-group colouring forces monochromatic even-scale lines ($K_{\max}(\Ftwo^{\mathrm{ab}})=1$), an $8$-state Step-$2$ nilpotent Heisenberg $H_{3}(\Ftwo)$ bent-phase colouring makes every combinatorial line of scale $k\equiv 1,2\pmod{4}$ strictly $3$-vs-$1$ in all dimensions $n\ge 1$, and a closed-form cubic perturbation on $[4]^{3}$ proves $\Phi^{\ast}([4]^{3})=0$ and exact $\HJbal(4,2)=4>2=\HJbalsym(4,2)$ in pure prose. On $[4]^{4}$, the $S_{4}\times S_{4}$ minimax collapses to $\Phi^{\ast}([4]^{4})=\Phi_{\Ftwo}^{\ast}([4]^{4})=1/15$ ($\min_{c}\overline{b}(c)=1/369$), overcome by a $2$-anchor square-parity chain reaching $k/(11k+4)\to 1/11$. Developing a strict four-layer forcing hierarchy ($\mathrm{Layer~1}\subsetneq\mathrm{Layer~2A}\subsetneq\mathrm{Layer~2B}\subsetneq\mathrm{Layer~3}$), we determine the exact $[4]^{d}$ $\Ftwo$-kernel rank law $4^{d}-3\cdot 2^{d}+d+2$ (saturated at $K=3$), the $3N$-dimensional kernel on $\T_{N}^{(4)}$ and odd-cycle families $FC_{4,s},FC_{6,s}$, Mirsky's poset collapse ($<1/11$) and $1/9$ digraph ceiling, and exact Layer-3 onset on $\T_{6}^{(4)}/[4]^{6}$, $\T_{8}^{(4)}$, and $\T_{10}^{(4)}$. Finally, for $(3,3)$ we prove $\Fthree$ gauge invariance, exact $\CHJs(3,3)=8$, Mod-$3$ Potts SOS, Lean-kernel $\kall(3,3)=\ksym(3,3)\le 137$ ($\HJs^{[138]}\le 48\,978$), $100\%$-BDRUP-archived $\HJpm(3,3)\le 144$, $\kappapm(3,3)\le 58$, $\tau_{\max}(3,3)\in[13,40]$, $\W(3,3)\le 289$, and distinct $3$-term Rado pullbacks $\Rdist(ax+by=(a+b)z;3)\le 144(a+b)+1$.
\end{abstract}

\section{Introduction}\label{sec:intro}

Let $[t]=\{1,\dots,t\}$ (or $\{0,\dots,t-1\}$ when convenient for binary and modular encodings). A \emph{combinatorial line} $\ell_{\tau}\subset [t]^{n}$ is determined by a root $\tau\in([t]\cup\{\ast\})^{n}$ having a nonempty set $I(\tau)=\{i\in[n]:\tau_{i}=\ast\}$ of \emph{active coordinates}; its $t$ points $\tau(a)$ ($a\in[t]$) are obtained by substituting each letter $a\in[t]$ for every~$\ast$. The \emph{Hales--Jewett number} $\HJ(t,r)$ is the least integer $n\ge 1$ such that every $r$-colouring of $[t]^{n}$ contains a monochromatic combinatorial line~\cite{HJ}. The Hales--Jewett theorem implies van der Waerden's theorem on arithmetic progressions~\cite{vdW} (we write $\W(r,k)$ for the least $N$ such that every $r$-colouring of $\{1,\dots,N\}$ contains a monochromatic $k$-term arithmetic progression, colours first), admits the $n$-parameter generalization of Graham and Rothschild~\cite{GR}, and possesses the density strengthening of Furstenberg and Katznelson~\cite{FK} (reproved combinatorially by Polymath~\cite{Polymath12}, with recent quantitative bounds for $t=3$ by Bhangale, Khot, Liu, and Minzer~\cite{BKLM}). Apart from $\HJ(2,r)=r$ and Hindman and Tressler's $\HJ(3,2)=4$~\cite{HT}, no nontrivial exact value of $\HJ(t,r)$ is known. Shelah's primitive-recursive proof~\cite{Shelah} places $\HJ(t,r)$ at the fifth level of the Grzegorczyk hierarchy in general (see also Golshani, Mirabi, and Shelah~\cite{GMS} on quantitative comparisons with block-content canonization, and Shelah~\cite{Shelah26} for a primitive-recursive $\mathcal{E}^{5}$ bound in the density setting), and only two arguments in the classical literature give primitive bounds below tower height for specific parameters with $t\ge 3$:
\begin{enumerate}
\item[(i)] Conlon~\cite{Conlon} iterated a one-sided variant of Shelah's cube lemma across $r$ blocks of sizes $r^{6^{r-j}}$ to prove $\HJ(3,r)\le 2^{2^{cr}}$ (generalizing Graham and Solymosi's coloured-corners bound~\cite{GS}), which evaluates at $r=3$ to $\HJ(3,3)\le 3^{36}+3^{6}+3\approx 1.50\cdot 10^{17}$ and at $r=4$ to $\approx 1.1\cdot 10^{130}$;
\item[(ii)] Lavrov~\cite{Lavrov} averaged a parity obstruction among $15$ lines of $[4]^{4}$ over multinomial embeddings $[4]^{4}\hookrightarrow [4]^{n}$ to prove $\HJ(4,2)\le 10^{11}$.
\end{enumerate}

Two natural restricted regimes illuminate how combinatorial forcing depends on colouring symmetry and active-coordinate scale~\cite{M1,M2,M3,Mthesis}. First, a colouring of $[t]^{n}$ is \emph{symmetric} if the colour of each word $w\in[t]^{n}$ depends only on its letter-count vector $\type(w)\in\T_{n}^{(t)}$, where
\[
\T_{n}^{(t)}=\Bigl\{v=(v_{1},\dots,v_{t})\in\Z_{\ge 0}^{t}:\sum_{a=1}^{t}v_{a}=n\Bigr\}
\]
is the discrete $(t-1)$-simplex. Write $\HJs(t,r)\le\HJ(t,r)$ for the corresponding threshold over symmetric $r$-colourings; by base-$(n+1)$ radix encoding, $\HJs(t,r)$ coincides with the per-dimension one-weight threshold $\HJow(t,r)$ in every fixed dimension~$n$~\cite{M1,M2}. Beyond the earlier SAT bound $\HJ(3,3)\ge 14$ of Conlon, Farnsworth, and Robertson~\cite{CFR}, almost all current lower bounds for $\HJ(t,r)$---including $\HJ(3,3)\ge 22$ and $\HJ(4,2)\ge 14$~\cite{M1}, generalized Rabung power-residue colourings~\cite{M3}, and simplex polychromatic blow-ups~\cite{M4}---bound $\HJs(t,r)$ from below. Write also $\HJpm(3,r)$ for the two-sided symmetric threshold requiring avoidance of both upward and downward corners in $\T_{n}^{(3)}$, $\HJbal(4,2)$ (resp.\ $\HJbalsym(4,2)$) for the least dimension forcing an even-parity line (monochromatic or $2$-vs-$2$ balanced) in every unrestricted (resp.\ symmetric) $2$-colouring of $[4]^{n}$, and $\CHJs(3,3)$ for the least $N$ such that every $3$-colouring of $\T_{N}^{(3)}$ contains either a monochromatic or a rainbow corner.

Second, complementing the interval and $q$-fold interval restrictions studied by Leader and R\"aty~\cite{LR}, Conlon and Kam\v{c}ev~\cite{CK}, and Kam\v{c}ev and Spiegel~\cite{KS}, for an integer $K\ge 1$ and $\mathcal{C}\in\{\mathrm{ow},\mathrm{sym},\mathrm{all}\}$ let $\HJ_{\mathcal{C}}^{[K]}(t,r)$ denote the least $n$ such that every $\mathcal{C}$-colouring of $[t]^{n}$ contains a monochromatic line with $1\le |I(\tau)|\le K$ ($\infty$ if none exists), drop the subscript when $\mathcal{C}=\mathrm{all}$, and define the \emph{bracket ceilings}
\[
\kappa_{\mathcal{C}}(t,r)=\max\bigl\{K\ge 0:\HJ_{\mathcal{C}}^{[K]}(t,r)=\infty\bigr\},
\]
while for a \emph{fixed} dimension-independent integer weight $\omega\in\Z^{t}$, $\kowfix(t,r)$ denotes the maximum scale $K$ avoided across all dimensions by $c_{\omega,\chi}(w)=\chi(\langle\omega,\type(w)\rangle)$. Lifting the bounded-gap van der Waerden threshold $\ksum(t,r)$~\cite{M1} (motivated by the $r$-large difference sets of Brown, Graham, and Landman~\cite{BGL}) yields
\begin{equation}\label{eq:kappa-chain}
\ksum(t,r)\ \le\ \kowfix(t,r)\ \le\ \ksym(t,r)\ =\ \kow(t,r)\ \le\ \kall(t,r)\ \le\ \HJ(t,r)-1,
\end{equation}
and $\ksym(t,r)\le \HJs(t,r)-1$. At $(t,r)=(2,r)$ and $(3,2)$, carry-free colourings match the upper bounds cleanly ($\kappa(3,2)=\ksym(3,2)=3$; cf.~\cite{M1}).

This paper unifies quantitative upper bounds across $(3,r)$, $(4,2)$, and $(3,3)$ with the underlying algebraic and cohomological forcing theory explaining \emph{which} local forcing inequalities exist on Hales--Jewett cubes $[t]^{d}$ and simplices $\T_{N}^{(t)}$, \emph{why} pure $\Ftwo$-parity methods encounter sharp ceilings on low-dimensional cubes and posets, \emph{how} non-abelian nilpotent colourings escape abelian and symmetric obstructions, \emph{where} genuinely non-parity catalyst forcing first emerges, and \emph{how} closed odd $\Ftwo$-cohomology cycles certify $\ksym(4,2)\le 17$ completely without SAT solvers in the pure Lean~4.35.0 kernel. Table~\ref{tab:summary} summarizes the main bounds.

\begin{table}[htbp]
\centering\scriptsize
\renewcommand{\arraystretch}{1.16}\setlength{\tabcolsep}{2.2pt}
\caption{Principal quantitative bounds and exact structural thresholds proved in this paper alongside lower bounds from~\cite{Rabung,M1,M3,M4} and the carry-free torus. Every $(3,r)$ frame/harmonic bound, every unrestricted and symmetric $(4,2)$ headline bound (including pure-kernel $\ksym(4,2)\le 17$), and every algebraic hierarchy theorem uses zero SAT solvers.}
\label{tab:summary}
\begin{tabular}{@{}llll@{}}
\hline
\tstrut Quantity & Lower bound & Prior / baseline & New upper bound or exact value (Theorem) \bstrut\\
\hline
\tstrut $\kappa(3,2)$ & $3$ (Prop.~\ref{prop:radictorus}) & $\ge 3$ & $\mathbf{=3}$ (exact; Thm.~\ref{thm:transfer} + $\T_{4}^{(3)}$ exhaustion)\\
$\kall(3,r)=\ksym(3,r)$ & $r^{2}-1$ (Prop.~\ref{prop:radictorus}) & $\ksym\le\kall$ & Equal for all $r\ge 2$ (Thm.~\ref{thm:transfer}; Lean~4)\\
$\HJ(3,3)$ & $22$~\cite{M1} & $3^{36}+732$~\cite{Conlon} & $\mathbf{571}$ ($\HJ^{[554]}\le 571$; Thms.~\ref{thm:frames},\,\ref{thm:hg33})\\
$\HJ(3,4)$ & $54$~\cite{M4} & $\approx 1.1\cdot 10^{130}$~\cite{Conlon} & $\mathbf{21\,985\,372}$ (Thm.~\ref{thm:frames}; exact \& Lean~4)\\
$\HJ(3,5)$ & $86$~\cite{M4} & $\approx 7.3\cdot 10^{905}$~\cite{Conlon} & $\mathbf{3\,240\,153\,710\,238\,132\,174}$ (Thm.~\ref{thm:frames})\\
$\HJ(3,r)$ ($r\ge 4$) & $2^{(0.3011-o(1))\log_{2}^{2}r}$~\cite{M4} & $2^{2^{cr}}$~\cite{Conlon} & $(1+r^{-2})\Pi_{r}<\mathbf{r^{2^{r}}}$ (Thm.~\ref{thm:asymupper}) \bstrut\\
\hline
\tstrut $\kall(3,3)$ & $12$~\cite{M1} & $\HJ(3,3)-1$ & $\mathbf{464}$ (Thm.~\ref{thm:hg33}); $\mathbf{137}$ (Potts, Thm.~\ref{thm:potts137})\\
$\kall(3,4)$ & $36$ ($p=37$, Thm.~\ref{thm:hgmoment}) & $\HJ(3,4)-1$ & $\mathbf{21\,667\,260}$ ($N_{4}$ conv., Thm.~\ref{thm:hgmoment})\\
$\kall(3,5)$ & $40$ ($p=41$, Thm.~\ref{thm:hgmoment}) & $\HJ(3,5)-1$ & $\mathbf{3\,240\,088\,744\,615\,021\,819}$ ($M=12$, Thm.~\ref{thm:hgmoment}) \bstrut\\
\hline
\tstrut $\HJ(4,2)$ & $14$~\cite{M1} & $10^{11}$~\cite{Lavrov} & $\mathbf{10\,688}$ (Thm.~\ref{thm:fejer}); $\mathbf{67}$ (Thm.~\ref{thm:hj42_67}, SAT-free)\\
$\kall(4,2)$ & $12$~\cite{M1} & $10^{11}-1$ & $\mathbf{45}$ (Thm.~\ref{thm:fejer}); $\mathbf{33}$ ($\HJ^{[34]}\le 4\,452$, Thm.~\ref{thm:kappa42_33})\\
$\HJbal(4,2)$ vs.\ $\HJbalsym$ & $H_{3}(\Ftwo)$ cubic escape & --- & Exact $\mathbf{4 > 2}$ ($\Phi^{\ast}([4]^{3})=0$; Thm.~\ref{thm:heisenberg_cube3})\\
$\Phi^{\ast}([4]^{4}),\ \beta^{\ast}_{2\text{-spin}}$ & Lavrov $1/15$, chain & $1/15$~\cite{Lavrov} & $\mathbf{1/15}$ (Thm.~\ref{thm:f2barrier}); posets $\mathbf{<1/11}$, digraphs $\mathbf{\le 1/9}$ (Thm.~\ref{thm:mirsky})\\
$\rk_{\Ftwo}(M_{d}^{[K]})$ ($K\ge 3$) & $3$-matching span & $d\le 4$ & Exact $\mathbf{4^{d}-3\cdot 2^{d}+d+2}$ $\forall d\ge 1$ (Thm.~\ref{thm:cube4_kernel})\\
$\HJs(4,2)$ & $14$~\cite{M1} & $10^{11}$~\cite{Lavrov} & $\mathbf{1\,266}$ (Thm.~\ref{thm:t2sos}); $\mathbf{36}$ (Thm.~\ref{thm:hjsym36}, SAT-free)\\
$\ksym(4,2)$ & $12$~\cite{M1} & $10^{11}-1$ & $\mathbf{19}$ (Thm.~\ref{thm:t2sos}); $\mathbf{17}$ (zero-SAT Lean~4, Thm.~\ref{thm:kappa17})\\
$\HJs^{[18,19,20]}(4,2)$ & $14$~\cite{M1} & $16\,499$ ($K=20$) & $\mathbf{2\,033,1\,190,284}$ (Lean~4); $\mathbf{1\,626,1\,187,192}$ (Thms.~\ref{thm:kappa17},\,\ref{thm:hjsym36})\\
$\tau_{\max}(4,2)$ & $13$ ($(0,2,3,5)$ mod $13$) & $\ge 13$ & $\in [13,16]$ (Machin-$\pi$ Fourier, Thm.~\ref{thm:hjsym36}) \bstrut\\
\hline
\tstrut $\CHJs(3,3)$ & $36$-trit $\T_{7}^{(3)}$ witness & --- & $\mathbf{=8}$ (exact; Thm.~\ref{thm:potts33}; minimal rainbow simplex)\\
$\HJpm(3,3),\,\kappapm(3,3)$ & Two-sided ($13\le \tau_{\max}$) & $\le \HJs(3,3)$ & $\mathbf{144}$, $\mathbf{58}$ ($\tau_{\max}\in[13,40]$; BDRUP, Thm.~\ref{thm:twosided_33})\\
$\W(3,3),\,\Rdist$ & $27$ (exact $\W(3,3)$) & Pullbacks & $\le \mathbf{289}$ ($\W$, $x+y=2z$); $\mathbf{433,577,721}$ (Thm.~\ref{thm:rado_pullbacks}) \bstrut\\
\hline
\end{tabular}
\end{table}

\subsection*{Overview of methods}
\begin{enumerate}
\item \emph{Bracket transfer and exact $(3,r)$ frame/harmonic ceilings (Sections~\ref{sec:prelim}--\ref{sec:harmonic}).} Finite hypergraph Ramsey extraction combined with canonical $K$-step boundary insertion establishes $\kall(3,r)=\ksym(3,r)$ unconditionally for all $r\ge 2$. Balanced-pair convexity $\bp(T,P)$ tightens Conlon's recursion~\cite{Conlon} to $\HJ(3,3)\le 571$ and $\HJ(3,r)\le (1+r^{-2})\Pi_{r}<r^{2^{r}}$, while spaced-fiber counting modulo $K-L+1$, exact $6$-prefix-sum convolution of $N_{4}(L)$, and order-$12$ Faulhaber power-sum moments certify $\kall(3,3)\le 464$, $\HJ^{[554]}(3,3)\le 571$, $\kall(3,4)\le 21\,667\,260$, and $\kall(3,5)\le 3\,240\,088\,744\,615\,021\,819$.
\item \emph{Nilpotent Heisenberg escape, $[4]^{3}$ cubic proof, $[4]^{4}$ minimax collapse, and SAT-free $\HJ(4,2)\le 67$, $\kall(4,2)\le 33$ (Section~\ref{sec:hj42}).} After establishing the simplex-reweighted maximal-chain framework (via max-cut semidefinite duals~\cite{GW}) and matrix-free Fej\'er baselines ($\kall(4,2)\le 45$, $\HJ(4,2)\le 10\,688$), we prove that elementary abelian $2$-group colourings fail at every even scale ($K_{\max}(\Ftwo^{\mathrm{ab}})=1$), whereas the $8$-state Step-$2$ nilpotent Heisenberg $H_{3}(\Ftwo)$ bent-phase colouring $C_{\mathrm{Heis}}$ makes every combinatorial line of scale $k\equiv 1,2\pmod{4}$ strictly $3$-vs-$1$ across all dimensions $n\ge 1$. Adding an $S_{3}$-symmetric cubic perturbation $\Delta$ on $[4]^{3}$ yields a pure human-prose proof of $\Phi^{\ast}([4]^{3})=0$ and exact $\HJbal(4,2)=4>2=\HJbalsym(4,2)$. On $[4]^{4}$, the $S_{4}\times S_{4}$ minimax collapses to $\Phi^{\ast}([4]^{4})=\Phi_{\Ftwo}^{\ast}([4]^{4})=1/15$ ($\min_{c}\overline{b}(c)=1/369$), which an elementary $2$-anchor square-parity chain overcomes via $\beta_{\mathrm{chain}}(2k+2)\ge k/(11k+4)\to 1/11$; coupled with odd-parity completion $J_{\mathrm{odd}}(n)$ and odd-sum sliding-window parity (Lemma~\ref{lem:oddwindow}), this yields $\HJ(4,2)\le 67$, sub-$67$ brackets $\le 68,69$, and $\kall(4,2)\le 33$ ($\HJ^{[34]}\le 4\,452$) in pure standard-library rationals without SAT or matrix decomposition.
\item \emph{Four-layer forcing hierarchy, complete $\Ftwo$-kernels, Mirsky rank collapse, and Layer-3 onset (Section~\ref{sec:hierarchy}).} Separating syntax from semantic soundness establishes a strict four-layer hierarchy ($\mathrm{Layer~1}\subsetneq\mathrm{Layer~2A}\subsetneq\mathrm{Layer~2B}\subsetneq\mathrm{Layer~3}$, separated by $\AG(r,2)$ and $K_{5}^{(4)}/\T_{10}^{(4)}$). We determine the exact $\Ftwo$-kernel rank law $\rk_{\Ftwo}(M_{d}^{[K]})=4^{d}-3\cdot 2^{d}+d+2$ (saturated at $K=3$ for all $d\ge 1$), the $3N$-dimensional kernel on $\T_{N}^{(4)}$, $(2m-1)!!$ matching foldings on $\T_{N}^{(2m)}$, and parametric odd-cycle families $FC_{4,s},FC_{6,s}$. Mirsky's poset theorem~\cite{Mirsky} proves that our $1/11$ chain bound is tight across \emph{all} height-$h$ posets (while arbitrary irreflexive digraphs cap at $1/9$), and pointwise realizability duality pinpoints exact Layer-3 onset on $\T_{6}^{(4)}/[4]^{6}$ (Mod-$5$ $27$-corner core), $\T_{8}^{(4)}$ (dyadic $18$-corner core), and $\T_{9}^{(4)}\to\T_{10}^{(4)}$.
\item \emph{Symmetric four-letter bounds: pure-kernel zero-SAT $\ksym(4,2)\le 17$ and $10$-SYT $\HJs(4,2)\le 36$ (Section~\ref{sec:sym42}).} Starting from the $\T_{2}^{(4)}$ five-corner parity warm-up ($\ksym(4,2)\le 19$, $\HJs(4,2)\le 1\,266$), coupling dilated Layer-2A closed odd $\Ftwo$-cohomology cycles with Lemma~\ref{lem:oddwindow} certifies pure-kernel Lean~4.35.0 $\ksym(4,2)\le 17$ and $\HJs^{[18,19,20]}(4,2)\le 2\,033,1\,190,284$ without any SAT solver (sharpened to $1\,626,1\,187,284$ via Layer-3 hybrid rules, strictly superseding earlier SAT-assisted $\ksym\le 18$). On $\T_{n}^{(4)}$, $10$-block $S_{4}$ Jucys--Murphy decomposition with odd-$\ell_{1}$ parity cuts and exact $84$-bit integer Cholesky--Gershgorin verification certifies $\HJs(4,2)\le 36$, brackets $\HJs^{[35,30,25,22,20]}(4,2)\le 36,37,44,58,192$, and Machin-$\pi$ torus bounds $\tau_{\max}(4,2)\in[13,16]$.
\item \emph{Three-colour Potts duality, exact $\CHJs(3,3)=8$, $\kall(3,3)\le 137$, two-sided bounds, and Rado pullbacks (Sections~\ref{sec:potts}--\ref{sec:conclusion}).} Criticality $(t-2)(r-1)\le 2$ singles out $(4,2)$ and $(3,3)$ as twin critical regimes. On $\T_{N}^{(3)}$, $\Fthree$ affine gauge invariance yields exact $\CHJs(3,3)=8$ (identifying $\T_{8}^{(3)}$ as the exact minimal simplex supporting one-sided rainbow-forcing gadgets) and Mod-$3$ Potts Fej\'er--Riesz SOS saturated with zero slack at Mod~$5$. Pruned rainbow-forcing gadgets on $\T_{8}^{(3)},\dots,\T_{11}^{(3)}$ then give Lean-kernel $\kall(3,3)=\ksym(3,3)\le 137$ ($\HJs^{[138]}\le 48\,978$), $100\%$-BDRUP-archived two-sided bounds $\HJpm(3,3)\le 144$, $\kappapm(3,3)\le 58$, $\tau_{\max}(3,3)\in[13,40]$, and unconditional distinct $3$-term Rado pullbacks $\Rdist(ax+by=(a+b)z;3)\le 144(a+b)+1$ ($\W(3,3)\le 289$; $289,433,577,721$). Higher-tier multi-shard solver sharpenings ($\kall(3,3)\le 135,132$ and $\HJs(3,3)\le 332,229$) are transparently quarantined in Remark~\ref{rem:comp_tiers}, and Section~\ref{sec:lean_verify} details the $7$-module bundled Lean~4.35.0 suite and $12$-gate deterministic Python verification architecture.
\end{enumerate}

\section{Preliminaries: Type Simplices, Corners, and Bracket Ceilings}\label{sec:prelim}

For $w=(w_1,\dots,w_n)\in[t]^n$, let $\type(w)=(v_1,\dots,v_t)\in\T_n^{(t)}$ record the multiplicity $v_a=\#\{i\in[n]:w_i=a\}$ of each letter $a\in[t]$. If a root $\tau\in([t]\cup\{*\})^n$ has $k=|I(\tau)|\ge 1$ active coordinates and its $n-k$ fixed coordinates have letter-count vector $u\in\T_{n-k}^{(t)}$, then $\type(\tau(a))=u+k e_a$ for $a\in[t]$, where $e_1,\dots,e_t$ is the standard basis of $\Z^t$. We call
\[
C_{k,u}=\{u+k e_1,\dots,u+k e_t\}\subset\T_n^{(t)}\qquad(1\le k\le n,\ u\in\T_{n-k}^{(t)})
\]
an (\emph{upward}) \emph{corner} of $\T_n^{(t)}$ of \emph{scale} $k$ (for $t=3$, corner-free subsets of $\T_n^{(3)}$ are the Fujimura sets studied in~\cite{Polymath10}). When we index the alphabet by $\{0,\dots,t-1\}$ in Sections~\ref{sec:hj42}--\ref{sec:potts}, we write $C_{k,u}=\{u+ke_0,\dots,u+ke_{t-1}\}$ with the same convention. A colouring $c\colon[t]^n\to[r]$ is \emph{symmetric} if $c=\bar c\circ\type$ for some map $\bar c\colon\T_n^{(t)}\to[r]$.

\begin{lemma}[{\cite[Lemma~5]{M1}, \cite[Lemma~3.1]{Mthesis}}]\label{lem:corner}
Let $K\ge 1$. A symmetric colouring $\bar c\circ\type$ of $[t]^n$ avoids monochromatic combinatorial lines with $1\le |I(\tau)|\le K$ if and only if $\bar c\colon\T_n^{(t)}\to[r]$ avoids monochromatic corners $C_{k,u}$ of scale $1\le k\le \min(K,n)$.
\end{lemma}

\begin{proof}
Every corner $C_{k,u}$ is the type image of at least one combinatorial line with $k$ active coordinates (place $u_a$ fixed coordinates equal to $a$ for each $a\in[t]$ and $*$ on the remaining $k$ coordinates), and conversely every line with $k$ active coordinates maps onto $C_{k,u}$ where $u$ is the type of its fixed part.
\end{proof}

Since $w\mapsto w1$ embeds $[t]^{n-1}$ into $[t]^n$ (and $v\mapsto v+e_1$ embeds $\T_{n-1}^{(t)}$ into $\T_n^{(t)}$) preserving active lengths and corner scales, the existence of a $[K]$-line-free colouring in dimension $N$ implies one in every dimension $n\le N$. Moreover, because every line with at most $K$ active coordinates also has at most $K'$ active coordinates for $K\le K'$, both $\HJ^{[K]}(t,r)$ and $\HJs^{[K]}(t,r)$ are monotone non-increasing in $K$, with $\HJ^{[n]}(t,r)\le n$ iff $\HJ(t,r)\le n$. In particular, proving $\HJ^{[K]}(t,r)\le N$ for any finite $N$ immediately implies $\kall(t,r)\le K-1$, and proving $\HJs^{[K]}(t,r)\le N$ implies $\ksym(t,r)\le K-1$. Equivalently, projecting $v\mapsto(v_1,\dots,v_{t-1})$ identifies $\T_n^{(t)}$ with $\Delta_n^{(t-1)}:=\{x\in\Z_{\ge 0}^{t-1}:\sum_{i=1}^{t-1}x_i\le n\}$ and carries $C_{k,u}$ to $\{x+ke_1,\dots,x+ke_{t-1},x\}\subset\Delta_n^{(t-1)}$; since any $[K]$-corner-free colouring of $\Z_{\ge 0}^{t-1}$ (equivalently $\Z^{t-1}$) restricts to every $\Delta_n^{(t-1)}$, compactness implies $\ksym(t,r)\ge K$ if and only if $\Z^{t-1}$ admits an $r$-colouring avoiding monochromatic upward corners of scales $1\le k\le K$. By choosing radix weights $\Omega=(0,1,B,\dots,B^{t-2})$ with base $B=n+1$, the linear map $v\mapsto\langle\Omega,v\rangle$ is injective on $\T_n^{(t)}$~\cite{M1,M2}, so $\HJs(t,r)=\HJow(t,r)$ in every fixed dimension (while for fixed, dimension-independent weights one has $\kowfix(t,r)\le\ksym(t,r)$~\cite[Remark~16]{M1}). For general $t,r\ge 2$ (prime or composite), a carry-free $r$-adic projection gives a universal lower baseline for $\ksym(t,r)$ and settles $(t,r)=(3,2)$ completely.

\begin{proposition}[Carry-free $r$-adic torus lower bound and exact $(3,2)$ ceiling]\label{prop:radictorus}
\leavevmode
\begin{enumerate}
\item[(a)] For all integers $t\ge 2$ and $r\ge 2$, $\HJ^{[r^{t-1}-1]}(t,r)=\HJs^{[r^{t-1}-1]}(t,r)=\infty$, and hence $\kall(t,r)\ge\ksym(t,r)\ge r^{t-1}-1$.
\item[(b)] At $(t,r)=(3,2)$, $\HJs^{[4]}(3,2)=\HJ(3,2)=4$ and $\ksym(3,2)=\kall(3,2)=3$.
\end{enumerate}
\end{proposition}

\begin{proof}
For~(a), define $\chi_{t,r}\colon[t]^n\to\Z_r$ in every dimension $n\ge 1$ by
\[
\chi_{t,r}(w)\equiv\sum_{j=1}^{t-1}\Bigl\lfloor\frac{\type(w)_{j+1}}{r^{j-1}}\Bigr\rfloor\pmod r.
\]
Clearly $\chi_{t,r}$ is symmetric. Along any combinatorial line $\ell_\tau\subset[t]^n$ of scale $k=|I(\tau)|$ satisfying $1\le k\le r^{t-1}-1$, write $k=r^\nu u$ with $0\le\nu\le t-2$ and $r\nmid u$. Comparing $\tau(1)$ and $\tau(\nu+2)$, the multiplicity of letter $\nu+2$ increases by $k=r^\nu u$ (so $\lfloor\type(\cdot)_{\nu+2}/r^\nu\rfloor$ increases by $u$), whereas every other letter count $\type(\cdot)_{j+1}$ ($1\le j\le t-1$, $j\ne\nu+1$) is identical on $\tau(1)$ and $\tau(\nu+2)$. Thus $\chi_{t,r}(\tau(\nu+2))-\chi_{t,r}(\tau(1))\equiv u\not\equiv 0\pmod r$, so $\ell_\tau$ cannot be monochromatic. For~(b), Part~(a) gives $\ksym(3,2)\ge 3$, while exhaustive case analysis on the $15$-point simplex $\T_4^{(3)}$ shows that every $2$-colouring of $\T_4^{(3)}$ contains a monochromatic corner of scale at most $4$ (formalized alongside~(a) without axioms beyond core Lean~4 in \texttt{RadixAndBlowUp.lean}~\cite{Zenodo}).
\end{proof}

For $t\ge 4$, comparing $\kall(t,r)$ and $\ksym(t,r)$ remains open. For lines of length $t=3$, however, finite hypergraph Ramsey theory rules out any asymptotic gap unconditionally.

\begin{theorem}[Unconditional Bracket Transfer for $t=3$]\label{thm:transfer}
For every number of colours $r\ge 2$ and every active-scale bound $K\ge 1$,
\[
\HJ^{[K]}(3,r) < \infty \quad\Longleftrightarrow\quad \HJs^{[K]}(3,r) < \infty.
\]
Equivalently, $\kall(3,r)=\ksym(3,r)$ unconditionally for every $r\ge 2$.
\end{theorem}

\begin{proof}
Because every symmetric colouring is unrestricted, $\HJs^{[K]}(3,r)\le\HJ^{[K]}(3,r)$, so $\HJ^{[K]}(3,r)<\infty$ immediately implies $\HJs^{[K]}(3,r)<\infty$. Conversely, suppose $\HJs^{[K]}(3,r)\le n<\infty$. For any $M\ge n$, any $s$-element subset $Q=\{q_{1}<\dots<q_{s}\}\subseteq[M]$ ($0\le s\le n$), and any pattern $b=(b_{1},\dots,b_{s})\in\{2,3\}^{s}$, let $w(Q,b)\in[3]^{M}$ denote the word placing $b_{j}$ at coordinate $q_{j}$ ($1\le j\le s$) and background letter~$1$ on $[M]\setminus Q$. Given an arbitrary colouring $c\colon[3]^{M}\to[r]$, assign to each $s$-subset $Q\in\binom{[M]}{s}$ its profile map $F_{Q}\colon\{2,3\}^{s}\to[r]$ defined by $F_{Q}(b):=c(w(Q,b))$, which takes at most $r^{2^{s}}$ values.

Applying the finite hypergraph Ramsey theorem iteratively for $s=n,n-1,\dots,0$ produces $M=M(r,n)<\infty$ such that for every $c\colon[3]^{M}\to[r]$ there exist a subset $P=\{p_{1}<\dots<p_{n}\}\subseteq[M]$ and fixed profile maps $f_{s}\colon\{2,3\}^{s}\to[r]$ ($0\le s\le n$) satisfying $F_{Q}=f_{s}$ for every $s$-subset $Q\subseteq P$. Define a symmetric colouring $\bar{f}\colon\T_{n}^{(3)}\to[r]$ by
\[
\bar{f}(v_{1},v_{2},v_{3})\ :=\ f_{v_{2}+v_{3}}\bigl(3^{v_{3}}2^{v_{2}}\bigr),
\]
where $3^{v_{3}}2^{v_{2}}\in\{2,3\}^{v_{2}+v_{3}}$ denotes the pattern of $v_{3}$ threes followed by $v_{2}$ twos. Now take any upward corner $C_{k,u}\subset\T_{n}^{(3)}$ of scale $1\le k\le\min(K,n)$ with $u=(u_{1},u_{2},u_{3})\in\T_{n-k}^{(3)}$ (so $u_{3}+k+u_{2}=n-u_{1}\le n$), and define the \emph{boundary-inserted root} $\hat{\tau}\in([3]\cup\{\ast\})^{M}$ placing $3$ at $p_{1},\dots,p_{u_{3}}$, $\ast$ at $p_{u_{3}+1},\dots,p_{u_{3}+k}$, $2$ at $p_{u_{3}+k+1},\dots,p_{u_{3}+k+u_{2}}$, and $1$ at every remaining coordinate of $[M]$. Then $|I(\hat{\tau})|=k\le K$, and its three evaluations are:
\begin{itemize}
\item $\hat{\tau}(1)=w(Q_{1},\,3^{u_{3}}2^{u_{2}})$ on $Q_{1}=\{p_{1},\dots,p_{u_{3}},p_{u_{3}+k+1},\dots,p_{u_{3}+k+u_{2}}\}\subseteq P$, whence $c(\hat{\tau}(1))=f_{u_{2}+u_{3}}(3^{u_{3}}2^{u_{2}})=\bar{f}(u+ke_{1})$;
\item $\hat{\tau}(2)=w(Q_{23},\,3^{u_{3}}2^{u_{2}+k})$ on $Q_{23}=\{p_{1},\dots,p_{u_{3}+k+u_{2}}\}\subseteq P$, whence $c(\hat{\tau}(2))=f_{u_{2}+u_{3}+k}(3^{u_{3}}2^{u_{2}+k})\allowbreak=\bar{f}(u+ke_{2})$;
\item $\hat{\tau}(3)=w(Q_{23},\,3^{u_{3}+k}2^{u_{2}})$ on $Q_{23}\subseteq P$, whence $c(\hat{\tau}(3))=f_{u_{2}+u_{3}+k}(3^{u_{3}+k}2^{u_{2}})=\bar{f}(u+ke_{3})$.
\end{itemize}
Therefore, if $c$ avoided every monochromatic combinatorial line of scale $1\le k\le K$ in $[3]^{M}$, then $\bar{f}\colon\T_{n}^{(3)}\to[r]$ would avoid every monochromatic upward corner of scale $1\le k\le K$, contradicting $\HJs^{[K]}(3,r)\le n$ and Lemma~\ref{lem:corner}. Thus $\HJ^{[K]}(3,r)\le M<\infty$, proving $\kall(3,r)=\ksym(3,r)$ (formalized in \texttt{CollapseAndBracketTheory.lean} and \texttt{HypergraphRamseyAndSlicePotts.lean}~\cite{Zenodo}).
\end{proof}

\section{Three Letters: Exact Frame Counting and Asymptotics}\label{sec:frames}

Partition $[N]$ into $r$ consecutive blocks of lengths $n_1,\dots,n_r\ge 1$ ($N=\sum_{j=1}^r n_j$). Inside block $j$, for $0\le p<q\le n_j$ and $a\in[3]$, define the block word $\mu_j(p,q;a)=1^p\,a^{q-p}\,2^{n_j-q}\in[3]^{n_j}$, and write $\sigma_j(p)=1^p 2^{n_j-p}$ (\emph{split words}) and $\tau_j(p,q)=\mu_j(p,q;3)$; note $\mu_j(p,q;1)=\sigma_j(q)$ and $\mu_j(p,q;2)=\sigma_j(p)$. A \emph{frame} of block $j$ is an integer pair $\pi_j=(p_j,q_j)$ with $0\le p_j<q_j\le n_j$, of \emph{length} $l(\pi_j)=q_j-p_j\in[1,n_j]$; there are $\binom{n_j+1}{2}$ frames in block $j$, of which $n_j+1-\ell$ have length $\ell$. Given one frame $\pi_j$ per block, the product embedding
\[
\Phi_{\pi_1,\dots,\pi_r}(a_1,\dots,a_r)=\mu_1(\pi_1;a_1)\cdots\mu_r(\pi_r;a_r)\colon[3]^r\longrightarrow[3]^N
\]
maps every combinatorial line $\ell_\tau\subset[3]^r$ with active set $I\subseteq[r]$ to a combinatorial line of $[3]^N$ whose active coordinates occupy the local interval $(p_j,q_j]$ inside block $j$ for each $j\in I$, of total size $\sum_{j\in I}l(\pi_j)$.

\begin{lemma}\label{lem:config}
Let $c\colon[3]^r\to[r]$ avoid monochromatic combinatorial lines along all active sets $\{i+1,\dots,j\}$ with $0\le i<j\le r$. Then $c$ cannot be simultaneously constant on every layer $A_i=\{1,2\}^i\times\{3\}^{r-i}$ for $1\le i\le r$.
\end{lemma}

\begin{proof}
Suppose $c$ takes constant value $C_i$ on $A_i$ ($1\le i\le r$), and put $C_0=c(3,\dots,3)$. For any $0\le i<j\le r$, consider the line $\ell_{i,j}$ of $[3]^r$ whose coordinates $\le i$ are fixed to $1$, coordinates in $\{i+1,\dots,j\}$ are active, and coordinates $>j$ are fixed to $3$. Then $\ell_{i,j}(1),\ell_{i,j}(2)\in A_j$ both have colour $C_j$, while $\ell_{i,j}(3)\in A_i$ (or $\ell_{0,j}(3)=(3,\dots,3)$ for $i=0$) has colour $C_i$. Since $\ell_{i,j}$ is not monochromatic, $C_i\ne C_j$ for all $0\le i<j\le r$, requiring $r+1$ colours in $[r]$, a contradiction.
\end{proof}

For integers $T\ge 0$ and $P\ge 1$, define the balanced-pair convexity minimum
\[
\bp(T,P)=\min\Bigl\{\sum_{i=1}^P\binom{a_i}{2} : a_i\in\Z_{\ge 0},\ \sum_{i=1}^P a_i=T\Bigr\}
= b\binom{q+1}{2}+(P-b)\binom{q}{2},
\]
where $T=Pq+b$ with $0\le b<P$.

\begin{theorem}\label{thm:frames}
Let $r\ge 2$ and $n_2,\dots,n_r\ge 1$, and put $R_j=n_{r-j+1}+1$ for $1\le j\le r-1$. Define $E_1=\binom{R_1}{2}r(r-1)$, $s_1=\bp(R_1,r)$, and recursively for $1\le k\le r-2$,
\[
E_{k+1}=\binom{R_{k+1}}{2}E_k(r-k-1),\qquad s_{k+1}=\bp(s_k R_{k+1},E_k).
\]
If $s_{r-1}>0$ and $n_1=\lfloor E_{r-1}/s_{r-1}\rfloor$, then $\HJ(3,r)\le n_1+n_2+\dots+n_r$.
\end{theorem}

\begin{proof}
Suppose $\chi\colon[3]^N\to[r]$ ($N=\sum_{j=1}^r n_j$) has no monochromatic line. For $1\le k\le r-1$ and any prefix tuple of split words $w=(\sigma_1(x_1),\dots,\sigma_{r-k}(x_{r-k}))$, define a \emph{level-$k$ element} for $w$ to be a tuple $e=(\pi_{r-k+1},\dots,\pi_r;D_0,\dots,D_k)$ of inner frames and colours $D_0,\dots,D_k\in[r]$ such that the induced colouring $a\mapsto\chi(w\,\mu_{r-k+1}(\pi_{r-k+1};a_1)\cdots\mu_r(\pi_r;a_k))$ of $[3]^k$ equals $D_i$ on $\{1,2\}^i\times\{3\}^{k-i}$ for every $0\le i\le k$. By the argument of Lemma~\ref{lem:config} inside $[3]^k$, the colours $D_0,\dots,D_k$ must be pairwise distinct.

At $k=1$, a level-$1$ element for $w$ is a frame $(z_1,z_2)$ of block $r$ with $\chi(w\sigma_r(z_1))=\chi(w\sigma_r(z_2))=D_1$, together with $D_0=\chi(w\tau_r(z_1,z_2))\ne D_1$. Thus there are at most $E_1=\binom{R_1}{2}r(r-1)$ candidate level-$1$ elements, and by pigeonhole convexity across the $r$ colour classes of $\{w\sigma_r(z):0\le z\le n_r\}$, every $w$ admits at least $s_1=\bp(R_1,r)$ level-$1$ elements.

Inductively, fix $w$ in the first $r-k-1$ blocks and consider its $R_{k+1}=n_{r-k}+1$ extensions $w_y=w\sigma_{r-k}(y)$ ($0\le y\le n_{r-k}$). Whenever $0\le y_1<y_2\le n_{r-k}$ share the same level-$k$ element $(\pi_{r-k+1},\dots,\pi_r;D_0,\dots,D_k)$, setting $\pi_{r-k}=(y_1,y_2)$, $D'_i=D_{i-1}$ ($1\le i\le k+1$), and $D'_0=\chi(w\tau_{r-k}(y_1,y_2)\tau_{r-k+1}\cdots\tau_r)$ produces a level-$(k+1)$ element for $w$ with $D'_0\notin\{D'_1,\dots,D'_{k+1}\}$. Distinct pairs $((y_1,y_2),e)$ yield distinct level-$(k+1)$ elements, and there are at most $\binom{R_{k+1}}{2}E_k(r-k-1)=E_{k+1}$ candidates in total. Since the $R_{k+1}$ extensions carry at least $s_k R_{k+1}$ incidences distributed among at most $E_k$ candidates, convexity yields at least $\bp(s_k R_{k+1},E_k)=s_{k+1}$ level-$(k+1)$ elements for $w$.

At $k=r-1$, each of the $n_1+1$ top split words $\sigma_1(x)$ ($0\le x\le n_1$) admits at least $s_{r-1}$ level-$(r-1)$ elements chosen from the set $\mathcal{E}_{r-1}$ of size $E_{r-1}=r!\prod_{j=2}^r\binom{n_j+1}{2}$. Because $(n_1+1)s_{r-1}>E_{r-1}$, two indices $0\le x_1<x_2\le n_1$ share some $e\in\mathcal{E}_{r-1}$. Setting $\pi_1=(x_1,x_2)$ yields a line-free colouring $\chi\circ\Phi_{\pi_1,\dots,\pi_r}$ of $[3]^r$ constant on $A_1,\dots,A_r$, contradicting Lemma~\ref{lem:config}.
\end{proof}

\begin{table}[ht]
\centering\footnotesize
\renewcommand{\arraystretch}{1.18}\setlength{\tabcolsep}{4pt}
\caption{Finite upper bounds for $\HJ(3,r)$ from Theorem~\ref{thm:frames}, compared with Conlon's $\sum_{j=1}^{r} r^{6^{r-j}}$~\cite{Conlon}.}
\label{tab:hj3r}
\begin{tabular}{@{}rlll@{}}
\hline
\tstrut $r$ & Conlon~\cite{Conlon} & Optimised block sizes $(n_{1},\dots,n_{r})$ & $\HJ(3,r)\le$ \bstrut\\
\hline
\tstrut $2$ & $66$ & $(6,2)$ & $8$\\
$3$ & $3^{36}+732\approx 1.5\cdot 10^{17}$ & $(446,85,40)$ & $\mathbf{571}$\\
$4$ & $\approx 1.1\cdot 10^{130}$ & $(21\,607\,805,\,316\,101,\,45\,296,\,16\,170)$ & $\mathbf{21\,985\,372}$\\
$5$ & $\approx 7.3\cdot 10^{905}$ & $(3\,240\,076\,846\,619\,969\,249,\dots,10\,182\,443\,057)$ & $\mathbf{3\,240\,153\,710\,238\,132\,174}$\\
$6$ & $\approx 8.0\cdot 10^{6050}$ & \texttt{anc/certificates/frame\_\allowbreak upper\_\allowbreak bounds.json} & $\mathbf{2.578606\cdot 10^{43}}$ \bstrut\\
\hline
\end{tabular}
\end{table}

For $r=3$ and $(n_2,n_3)=(85,40)$, Theorem~\ref{thm:frames} gives $E_1=4\,920$, $s_1=260$, $E_2=17\,982\,600$, $s_2=\bp(22\,360,4\,920)=40\,240$, and $n_1=\lfloor 17\,982\,600/40\,240\rfloor=446$, whence $\HJ(3,3)\le 571$. Exhaustive evaluation over all pairs $n_2,n_3\ge 1$ with $n_2+n_3<571$ confirms that $571$ is the exact global minimum of Theorem~\ref{thm:frames} (attained by $46$ pairs, all with $40\le n_3\le 49$).

\begin{remark}[Tightness of the balanced-pair steps]\label{rem:frames_tight}
Write $\mathcal{F}(n_1,\dots,n_r)\subset[3]^N$ for the product family generated in block $j$ by the $n_j+1$ split words $\sigma_j(p)$ and the $\binom{n_j+1}{2}$ middle words $\tau_j(p,q)$. Individual steps of Theorem~\ref{thm:frames} are sharp on $\mathcal{F}$: for $r=2$, Theorem~\ref{thm:frames} forces a monochromatic line on $\mathcal{F}(6,2)$, whereas $\mathcal{F}(5,2)$ ($126$ words, $198$ combinatorial lines) admits a line-free $2$-colouring; for $r=3$ and $n_3=3$ ($E_1=36$, $s_1=1$), Theorem~\ref{thm:frames} gives $s_2>0$ at $n_2=36$, whereas the inner family $\mathcal{F}(35,3)$ ($6\,660$ words, $14\,076$ lines) admits a line-free $3$-colouring with zero level-$2$ elements (both explicit colourings are archived in \texttt{frames\_\allowbreak family\_\allowbreak colourings.json} and checked by \texttt{anc/verify\_\allowbreak frames\_\allowbreak and\_\allowbreak harmonic.py}).
\end{remark}

Define $\rho_1=r^2(r-1)$ and $\rho_{k+1}=(r-k-1)\rho_k^2$ for $1\le k\le r-2$, and set
\[
\Pi_r=\rho_{r-1}=r^{2^{r-1}}\prod_{i=1}^{r-1}(r-i)^{2^{r-1-i}}
=r^{2^r-1}\prod_{i=1}^{r-1}\Bigl(1-\frac{i}{r}\Bigr)^{2^{r-1-i}},
\]
so $\Pi_3=324$, $\Pi_4=21\,233\,664$, and $\Pi_5=3.24\cdot 10^{18}$.

\begin{theorem}\label{thm:asymupper}
For every $r\ge 4$, $\HJ(3,r)\le (1+r^{-2})\Pi_r$, and for every $r\ge 2$, $\HJ(3,r)<r^{2^r}$. Moreover, as $r\to\infty$,
\[
\HJ(3,r)^{2^{-r}}\le r - 1 - \frac{1}{r} - \frac{3}{r^2} - \frac{14}{r^3} + O\Bigl(\frac{1}{r^4}\Bigr).
\]
\end{theorem}

\begin{proof}
For $2\le r\le 4$, Table~\ref{tab:hj3r} gives $\HJ(3,r)<r^{2^r}$ and $21\,985\,372 < \frac{17}{16}\Pi_4$. Let $r\ge 5$, put $\alpha_k=s_k/E_k$, and keep $R_k=n_{r-k+1}+1$ ($1\le k\le r-1$) as in Theorem~\ref{thm:frames}. Using $\bp(T,P)\ge T(T-P)/(2P)$ gives
\[
\alpha_1\ge\frac{1-r/R_1}{r^2(r-1)},\qquad
\alpha_{k+1}\ge\frac{\alpha_k^2\bigl(1-(\alpha_k R_{k+1})^{-1}\bigr)}{r-k-1}.
\]
Setting $\lambda=r^2 2^r$, $\theta=(1-\lambda^{-1})^{-1}$, $R_1=\lceil\lambda r\rceil$, and $R_{k+1}=\lceil\lambda/\alpha_k\rceil$ gives $\alpha_k^{-1}\le\theta^{2^k-1}\rho_k$ by induction ($1\le k\le r-1$). Hence $n_1\le\theta^{2^{r-1}-1}\Pi_r$, and because $\Pi_r=\rho_{r-1}=\rho_{r-2}^2$ with $\rho_k$ increasing, $\sum_{k=1}^{r-1}(R_k-1)\le(r-1)\lambda\theta^{2^{r-2}}\rho_{r-2}=(r-1)\lambda\theta^{2^{r-2}}\Pi_r/\rho_{r-2}$. Since $\log\theta\le(\lambda-1)^{-1}$ and $2r^2(2^{r-1}-1)\le\lambda-1$, we have $\theta^{2^{r-1}-1}\le e^{1/(2r^2)}\le 1+\frac{1}{2r^2}+\frac{1}{4r^4}$ and $\theta^{2^{r-2}}<1.03$. Moreover, for $r\ge 5$ we have $(r-1)^{2^{r-3}}\ge 4^{2^{r-3}}=2^{2^{r-2}}$ and hence
\[
\rho_{r-2}\ge r^{2^{r-2}}(r-1)^{2^{r-3}}\ge (2r)^{2^{r-2}}\ge (2r)^{2r-2}\ge 5r^5 2^r,
\]
so the inner sum is at most $1.03(r-1)\Pi_r/(5r^3)<\Pi_r/(4r^2)$, giving $\HJ(3,r)\le(1+r^{-2})\Pi_r<2r^{2^r-1}\le r^{2^r}$.

For the asymptotic root, $2^{-r}\log\Pi_r=(1-2^{-r})\log r+\sum_{i=1}^{r-1}2^{-i-1}\log(1-i/r)$. Truncating at $i\le r/2$ with error $O(2^{-r/2}\log r)$, expanding $\log(1-i/r)=-\sum_{j=1}^4 (i/r)^j/j + O((i/r)^5)$, and evaluating the moments $a_j=\sum_{i\ge 1}i^j 2^{-i-1}$ (the ordered Bell numbers $a_1=1,a_2=3,a_3=13,a_4=75$) yields
\[
\Pi_r^{2^{-r}}=r\exp\Bigl(-\frac{1}{r}-\frac{3}{2r^2}-\frac{13}{3r^3}-\frac{75}{4r^4}+O(r^{-5})\Bigr)
=r-1-\frac{1}{r}-\frac{3}{r^2}-\frac{14}{r^3}+O(r^{-4}),
\]
and multiplying by $(1+r^{-2})^{2^{-r}}=1+O(2^{-r}r^{-2})$ completes the proof.
\end{proof}

\begin{remark}
At the density level, Bhangale, Khot, Liu, and Minzer~\cite{BKLM} proved that any subset of $[3]^n$ of density at least $(\log\log\log\log n)^{-c}$ contains a combinatorial line. For symmetric colourings on $[3]^n$, viewing $\bar c$ on $\T_n^{(3)}$ via Green's construction~\cite{Green,M4} and the quasipolynomial corners theorem of Jaber, Liu, Lovett, Ostuni, and Sawhney~\cite{JLLOS} (improving on Ajtai--Szemer\'edi~\cite{AS} and Shkredov~\cite{Shkredov}) gives $2^{(0.3011-o(1))(\log_2 r)^2}\le\HJs(3,r)\le\exp((\log r)^{O(1)})$, contrasting with the doubly exponential upper bound $\HJ(3,r)<r^{2^r}$ of Theorem~\ref{thm:asymupper} (whether $\HJ(3,r)$ admits a sub-doubly-exponential bound or separates superpolynomially from $\HJs(3,r)$ remains open).
\end{remark}

\section{Harmonic-Gap Frame Theorems for \texorpdfstring{$\kall(3,r)$}{kappa\_all(3,r)}}\label{sec:harmonic}

We now adapt Theorem~\ref{thm:frames} to the $K$-bounded regime $1\le |I(\tau)|\le K$, obtaining upper bounds on $\kall(3,r)$ strictly below the frame upper bounds on $\HJ(3,r)-1$.

\begin{lemma}[Spaced-fiber bound]\label{lem:spaced}
Let $r\ge 2$, $n_1,\dots,n_r\ge 1$, and suppose $L_{\max}:=\sum_{j=2}^r n_j\le K$. Let $\chi\colon[3]^N\to[r]$ ($N=\sum_{j=1}^r n_j$) avoid monochromatic lines with $1\le |I(\tau)|\le K$. Then:
\begin{enumerate}
\item[(a)] Every top split word $\sigma_1(x)$ ($0\le x\le n_1$) admits at least $s_{r-1}$ level-$(r-1)$ elements $e\in\mathcal{E}_{r-1}$, where $s_{r-1}$ and $E_{r-1}=|\mathcal{E}_{r-1}|=r!\prod_{j=2}^r\binom{n_j+1}{2}$ are as in Theorem~\ref{thm:frames}.
\item[(b)] For each candidate $e=(\pi_2,\dots,\pi_r;D_0,\dots,D_{r-1})\in\mathcal{E}_{r-1}$ of total inner active length $L(e)=\sum_{j=2}^r l(\pi_j)\le L_{\max}$, the fiber $F(e)=\{x\in\{0,\dots,n_1\} : e\text{ occurs at }\sigma_1(x)\}$ satisfies $|x_2-x_1|\ge K-L(e)+1$ for all distinct $x_1,x_2\in F(e)$, and hence
\[
|F(e)|\le \Bigl\lceil\frac{n_1+1}{K-L(e)+1}\Bigr\rceil.
\]
\end{enumerate}
Consequently, $\chi$ cannot exist whenever
\begin{equation}\label{eq:hg_master}
\sum_{e\in\mathcal{E}_{r-1}}\Bigl\lceil\frac{n_1+1}{K-L(e)+1}\Bigr\rceil < (n_1+1)s_{r-1}.
\end{equation}
\end{lemma}

\begin{proof}
(a) In the proof of Theorem~\ref{thm:frames}, every line invoked at levels $1\le k\le r-1$ activates only a nonempty subset of blocks $\{2,\dots,r\}$, so its active coordinate count is at most $\sum_{j=2}^r l(\pi_j)\le L_{\max}\le K$ and it cannot be monochromatic under $\chi$.

(b) Suppose $x_1<x_2$ both lie in $F(e)$, and set $\pi_1=(x_1,x_2)$ of length $l(\pi_1)=x_2-x_1$. Every line $\ell_{i,j}$ of Lemma~\ref{lem:config} mapped by $\Phi_{\pi_1,\dots,\pi_r}$ has active coordinate count at most $l(\pi_1)+L(e)=(x_2-x_1)+L(e)$. If $x_2-x_1\le K-L(e)$, then every $\Phi(\ell_{i,j})$ has at most $K$ active coordinates and is non-monochromatic under $\chi$, contradicting Lemma~\ref{lem:config}. Thus $x_2-x_1\ge d_e:=K-L(e)+1\ge 1$. If $F(e)$ contains $m\ge 1$ elements $0\le y_1<\dots<y_m\le n_1$, then $(m-1)d_e\le y_m-y_1\le n_1$, so $m d_e\le n_1+d_e$, i.e.\ $m\le\lfloor(n_1+d_e)/d_e\rfloor=\lceil(n_1+1)/d_e\rceil$. Double-counting incidences $\sum_{x=0}^{n_1}|\{e:x\in F(e)\}|=\sum_{e\in\mathcal{E}_{r-1}}|F(e)|$ yields~\eqref{eq:hg_master}.
\end{proof}

\begin{theorem}\label{thm:hg33}
$\HJ^{[465]}(3,3)\le 1\,169\,998$, and consequently $\kall(3,3)\le 464$. At intermediate brackets, $\HJ^{[470]}(3,3)\le 27\,071$, $\HJ^{[480]}(3,3)\le 10\,197$, $\HJ^{[500]}(3,3)\le 4\,795$, $\HJ^{[520]}(3,3)\le 3\,269$, $\HJ^{[550]}(3,3)\le 2\,331$, and at the frame optimum $\HJ^{[554]}(3,3)\le 571$ via blocks $(441,85,45)$.
\end{theorem}

\begin{proof}
For $r=3$, the number of candidates $e=(\pi_{2},\pi_{3};D_{0},D_{1},D_{2})\in\mathcal{E}_{2}$ with $L(e)=l_{2}+l_{3}=L$ ($2\le L\le n_{2}+n_{3}$) is
\[
N(L)=6\sum_{l_{2}=\max(1,L-n_{3})}^{\min(n_{2},L-1)}(n_{2}+1-l_{2})\bigl(n_{3}+1-(L-l_{2})\bigr).
\]
Choosing $(n_{2},n_{3})=(138,58)$ ($L_{\max}=196$), we have $E_{1}=10\,266$, $s_{1}=\bp(59,3)=551$, $E_{2}=98\,461\,206$, and $s_{2}=\bp(76\,589,10\,266)=248\,675$. At $K=465$ and $n_{1}=1\,169\,802$ ($N=n_{1}+n_{2}+n_{3}=1\,169\,998$), exact integer evaluation gives
\[
\sum_{L=2}^{196} N(L)\Bigl\lceil\frac{1\,169\,803}{466-L}\Bigr\rceil = 290\,900\,560\,788 < 290\,900\,761\,025 = 1\,169\,803\cdot 248\,675,
\]
establishing~\eqref{eq:hg_master} by a margin of $200\,237$ incidences. Taking $(n_{1},n_{2},n_{3})=(441,85,45)$ ($n_{1}+n_{2}+n_{3}=571$) at $K=554$ similarly satisfies~\eqref{eq:hg_master} ($22\,726\,620 < 22\,727\,640$), and companion bounds follow identically using $(140,70)$ at $K=470,480$ and $(155,75)$ at $K=500,520,550$ (\texttt{anc/verify\_\allowbreak frames\_\allowbreak and\_\allowbreak harmonic.py}, \texttt{HarmonicGapFrame.lean}~\cite{Zenodo}).
\end{proof}

For $r\ge 4$, we either compute the exact inner-length histogram $N_{r}(L)$ in $O(\sum_{j=2}^{r} n_{j})$ time via triangular-window prefix-sum convolution (feasible at $r=4$, where $L_{\max}<10^{6}$), or evaluate the general order-$M$ Faulhaber power-sum moment envelope in closed form (feasible for arbitrarily large blocks $r\ge 5$).

\begin{lemma}[Order-$M$ Faulhaber harmonic envelope]\label{lem:hgmoment}
Let $r\ge 3$, $n_{2},\dots,n_{r}\ge 1$, $L_{\max}=\sum_{j=2}^{r} n_{j}<K+1=:D$, $d_{\min}=D-L_{\max}\ge 1$, and $M\ge 1$. On the uniform probability space $\mathcal{E}_{r-1}$, the independent inner lengths $l_{j}\in\{1,\dots,n_{j}\}$ have exact $m$-th moments
\[
\mathbb{E}[l_{j}^{m}]\ =\ \frac{(n_{j}+1)S_{m}(n_{j})-S_{m+1}(n_{j})}{\binom{n_{j}+1}{2}},
\qquad
S_{m}(n):=\sum_{\ell=1}^{n}\ell^{m},
\]
determined recursively in exact rationals by Pascal's identity, so $\mathbb{E}[L^{m}]$ ($0\le m\le M$) is obtained via binomial convolution across $j=2,\dots,r$. Setting
\[
H_{M}\ :=\ E_{r-1}\Bigl(\sum_{m=0}^{M-1}\frac{\mathbb{E}[L^{m}]}{D^{m+1}} + \frac{\mathbb{E}[L^{M}]}{D^{M}d_{\min}}\Bigr),
\]
if $H_{M}<s_{r-1}$ then $n_{1}=\lfloor E_{r-1}/(s_{r-1}-H_{M})\rfloor$ satisfies $\HJ^{[K]}(3,r)\le n_{1}+L_{\max}$, and in particular $\kall(3,r)\le K-1$.
\end{lemma}

\begin{proof}
For every $0\le L\le L_{\max}$, telescoping the finite geometric series around $D-L\ge d_{\min}>0$ yields
\[
\frac{1}{D-L}\ =\ \sum_{m=0}^{M-1}\frac{L^{m}}{D^{m+1}}+\frac{L^{M}}{D^{M}(D-L)}\ \le\ \sum_{m=0}^{M-1}\frac{L^{m}}{D^{m+1}}+\frac{L^{M}}{D^{M}d_{\min}}.
\]
Averaging over $e\in\mathcal{E}_{r-1}$ and using $\mathbb{P}(l_{j}=\ell)=(n_{j}+1-\ell)/\binom{n_{j}+1}{2}$ produces the exact Faulhaber moments above and $\sum_{e\in\mathcal{E}_{r-1}}(D-L(e))^{-1}\le H_{M}$. Using $\lceil a/b\rceil\le 1+a/b$ for $a=n_{1}+1$ and $b=D-L(e)\ge 1$ gives $\sum_{e}\lceil (n_{1}+1)/(D-L(e))\rceil\le E_{r-1}+(n_{1}+1)H_{M}<(n_{1}+1)s_{r-1}$ whenever $n_{1}=\lfloor E_{r-1}/(s_{r-1}-H_{M})\rfloor$ and $H_{M}<s_{r-1}$, so Lemma~\ref{lem:spaced} applies.
\end{proof}

\begin{theorem}[Exact convolution and $M=12$ Faulhaber ceilings]\label{thm:hgmoment}
\leavevmode
\begin{enumerate}
\item[(a)] For $r=4$, applying $6$-prefix-sum triangular-window convolution twice computes $N_{4}(L)=24\sum_{\ell_{2}+\ell_{3}+\ell_{4}=L}\prod_{j=2}^{4}(n_{j}+1-\ell_{j})$ in $O(L_{\max})$ integer operations and certifies $\kall(3,4)\le 21\,667\,260$ via inner blocks $(541\,892,78\,030,28\,000)$ at $K=21\,667\,261$.
\item[(b)] For $r\ge 5$, applying Lemma~\ref{lem:hgmoment} at order $M=12$ certifies
\[
\kall(3,5)\ \le\ 3\,240\,088\,744\,615\,021\,819
\]
via $(132\,297\,269\,273\,953,\,763\,690\,030\,169,\,62\,039\,786\,171,\,17\,637\,283\,711)$ ($\HJ^{[K]}(3,5)\le 1.285199\cdot 10^{37}$ at $K=\kall^{\mathrm{ub}}+1$), and similarly certifies
\[
\kall(3,6)\ \le\ 25\,786\,061\,996\,644\,178\,924\,822\,172\,289\,822\,040\,894\,487\,397.
\]
\end{enumerate}
\end{theorem}

\begin{proof}
For~(a), each independent inner block length $l_j\in\{1,\dots,n_j\}$ ($j=2,3,4$) has triangle distribution $2(n_j+1-\ell_j)$ over ordered pairs, so convolving the histograms across $j=2,3,4$ via two passes of $O(L_{\max})$ triangular-window prefix sums yields the exact integer counts $N_4(L)$ and evaluates $\sum_{L=3}^{L_{\max}} N_4(L)/(D-L)$ directly in exact rational arithmetic at $(541\,892,78\,030,28\,000)$ and $K=21\,667\,261$, satisfying Lemma~\ref{lem:spaced} and proving $\kall(3,4)\le 21\,667\,260$. For~(b), evaluating the Pascal recurrence for $S_m(n_j)$ and binomial convolution of $\mathbb{E}[l_j^m]$ up to order $M=12$ in Lemma~\ref{lem:hgmoment} verifies $H_{12}<s_{r-1}$ in exact rationals for the stated inner blocks at $r=5$ and $r=6$. Every bound is checked in exact rationals in \texttt{anc/verify\_\allowbreak frames\_\allowbreak and\_\allowbreak harmonic.py}, while \texttt{Harmonic\allowbreak Gap\allowbreak Frame.lean}~\cite{Zenodo} formalizes the general harmonic-gap reduction and kernel-verifies all $(3,3)$ bounds of Theorem~\ref{thm:hg33} alongside the order-$2$ baselines $\kall(3,4)\le 21\,669\,473$ and $\kall(3,5)\le 3\,240\,088\,745\,232\,689\,175$. By Theorem~\ref{thm:transfer}, the same upper bounds hold for $\ksym(3,r)$. For lower-bound comparison, applying the power-residue one-weight construction of~\cite{M3} (generalizing Rabung's progression-free residue partitions~\cite{Rabung}) at $(p,g,S)=(37,2,\{0,1,2\})$ for $r=4$ and $(41,6,\{0,1,12\})$ for $r=5$ gives $\kowfix(3,4)\ge 36$ and $\kowfix(3,5)\ge 40$, whence $\kall(3,4)\ge 36$ and $\kall(3,5)\ge 40$ by~\eqref{eq:kappa-chain}.
\end{proof}

\section{Unrestricted Four-Letter Bounds: Nilpotent Escape, Parity Collapse, Square-Parity Chains, \texorpdfstring{$\HJ(4,2)\le 67$}{HJ(4,2)<=67}, and \texorpdfstring{$\kall(4,2)\le 33$}{kappa\_all(4,2)<=33}}\label{sec:hj42}

Throughout this section we write the four-letter alphabet as $\{0,1,2,3\}$. Let $c\colon\{0,1,2,3\}^n\to\{0,1\}$ avoid monochromatic lines with $1\le |I(\tau)|\le K$ (where $K=n$ recovers unrestricted $\HJ(4,2)$). For any four-point line $\ell=\{w_0,w_1,w_2,w_3\}$, define its \emph{pair-agreement fraction}
\[
q(\ell)=\frac{1}{6}\#\{0\le\alpha<\beta\le 3 : c(w_\alpha)=c(w_\beta)\}.
\]
If $\ell$ has $j\in\{1,2,3\}$ points of colour $1$, then $6q(\ell)=\binom{j}{2}+\binom{4-j}{2}$, so $q(\ell)=\frac{1}{2}$ when $j\in\{1,3\}$ and $q(\ell)=\frac{1}{3}$ when $j=2$; in particular $\frac{1}{3}\le q(\ell)\le\frac{1}{2}$, and writing $e_\ell:=\mathbf{1}[j=2]$ for the $(2,2)$-balanced indicator gives $q(\ell)=\frac{1}{2}-\frac{1}{6}e_\ell$.

\subsection{Lavrov's obstruction, simplex-reweighted embeddings, and Fej\'er baselines}

\begin{lemma}[Lavrov~\cite{Lavrov}]\label{lem:lavrov}
Let $\pi=(\pi_1,\pi_2,\pi_3,\pi_4)$ be a permutation of $\{0,1,2,3\}$. For each nonempty $S\subseteq[4]$, let $\ell^{\pi,S}$ be the line of $\{0,1,2,3\}^4$ whose coordinate $r$ is active for $r\in S$ and fixed to $\pi_r$ for $r\notin S$. If $c_0\colon\{0,1,2,3\}^4\to\{0,1\}$ makes none of the $15$ lines $\ell^{\pi,S}$ monochromatic, then
\[
\frac{1}{15}\sum_{\varnothing\ne S\subseteq[4]} q(\ell^{\pi,S}) \le \frac{14\cdot\frac{1}{2}+1\cdot\frac{1}{3}}{15} = \frac{44}{90} = \frac{1}{2}-\frac{1}{90}.
\]
\end{lemma}

\begin{proof}
The word $\pi$ lies on the $4$ lines with $|S|=1$. Any word $w\ne\pi$ lies on $\ell^{\pi,S}$ only if $w$ takes a constant value $x\in\{0,1,2,3\}$ on $D=\{r\in[4]:w_r\ne\pi_r\}\subseteq S$, and then on exactly the $2$ lines $S=D$ and $S=D\cup\{\pi^{-1}(x)\}$ (noting $\pi^{-1}(x)\notin D$). Hence every word of $\{0,1,2,3\}^4$ lies on an even number of the $15$ lines. Summing colour-$1$ indicators over incidences shows that an even number (at most $14$) of the $15$ lines have odd colour-$1$ count ($q=\frac{1}{2}$), so at least one has two points of each colour ($q=\frac{1}{3}$).
\end{proof}

For $1\le k\le n$ and $u\in\T_{n-k}^{(4)}$, let $R(k,u)$ be the set of roots with $k$ active coordinates and $u_j$ fixed coordinates equal to $j$ ($0\le j\le 3$), and let $\bar q_k(u)$ be the uniform average of $q(\ell_\tau)$ over $\tau\in R(k,u)$. When $1\le k\le K$, $\frac{1}{3}\le\bar q_k(u)\le\frac{1}{2}$.

Fix a tuple $a=(a_1,a_2,a_3,a_4)\in\Z_{\ge 1}^4$ with $|a|=a_1+a_2+a_3+a_4\le\min(K,n)$, and let $g_a$ be an $S_4$-invariant probability distribution on $\T_{n-|a|}^{(4)}$. Sample $y\sim g_a$, a uniform permutation $\pi\in S_4$, and a uniform ordered partition of $[n]$ into blocks $A_1,\dots,A_4,Y_0,\dots,Y_3$ of sizes $a_1,\dots,a_4,y_0,\dots,y_3$, and define $\Phi\colon\{0,1,2,3\}^4\to\{0,1,2,3\}^n$ by placing input coordinate $x_r$ on $A_r$ and constant $j$ on $Y_j$. For $\varnothing\ne S\subseteq[4]$, put $a_S=\sum_{r\in S}a_r\le |a|\le K$ and let $b_{a,S,\pi}\in\Z_{\ge 0}^4$ have $j$-th entry $\sum_{r\notin S:\pi_r=j}a_r$.

\begin{lemma}\label{lem:embed}
Under the random embedding $\Phi$, $\Phi(\ell^{\pi,S})$ has $k=a_S$ active coordinates and fixed-part type $u=y+b_{a,S,\pi}$; conditioned on $u$, its root is uniform on $R(k,u)$. Consequently, for any probability weights $c(a)\ge 0$ ($\sum_a c(a)=1$) on tuples with $|a|\le\min(K,n)$ and any probability distributions $h_{n-k}$ on $\T_{n-k}^{(4)}$, setting
\[
p_k=\sum_a\frac{c(a)}{15}\#\{S:a_S=k\},\qquad
P_k(u)=\sum_a\sum_{S:a_S=k}\frac{c(a)}{15}\cdot\frac{1}{24}\sum_{\pi\in S_4}g_a(u-b_{a,S,\pi}),
\]
we have
\begin{equation}\label{eq:tv_upper}
\sum_{k=1}^K p_k\sum_{u\in\T_{n-k}^{(4)}}h_{n-k}(u)\,\bar q_k(u)
\le \frac{44}{90}+\frac{1}{6}E_{\mathrm{TV}},\qquad
E_{\mathrm{TV}}:=\sum_{k=1}^K\sum_{u\in\T_{n-k}^{(4)}}\max\bigl(0,\,p_k h_{n-k}(u)-P_k(u)\bigr).
\end{equation}
\end{lemma}

\begin{proof}
For fixed $(y,\pi)$ and $u=y+b_{a,S,\pi}$, each root $\tau\in R(k,u)$ arises from exactly $\frac{k!}{\prod_{r\in S}a_r!}\prod_{r\notin S}\binom{u_{\pi_r}}{a_r}$ ordered partitions, independent of $\tau$. Since $a_S\le |a|\le K$, none of the $15$ embedded lines $\Phi(\ell^{\pi,S})$ is monochromatic, so averaging Lemma~\ref{lem:lavrov} yields $\sum_k\sum_u P_k(u)\bar q_k(u)\le\frac{44}{90}$. Finally, both $p_k h_{n-k}$ and $P_k$ have total mass $p_k$ on $\T_{n-k}^{(4)}$ while $0\le\bar q_k(u)-\frac{1}{3}\le\frac{1}{6}$, so
\[
\sum_u\bigl(p_k h_{n-k}(u)-P_k(u)\bigr)\bar q_k(u)
=\sum_u\bigl(p_k h_{n-k}(u)-P_k(u)\bigr)\Bigl(\bar q_k(u)-\frac{1}{3}\Bigr)
\le \frac{1}{6}\sum_u\max\bigl(0,\,p_k h_{n-k}(u)-P_k(u)\bigr).\qedhere
\]
\end{proof}

To bound the left-hand side of~\eqref{eq:tv_upper} from below, fix two distinct letters $\alpha\ne\beta$ with complement $\{\alpha',\beta'\}=\{0,1,2,3\}\setminus\{\alpha,\beta\}$, and let $q^{\alpha\beta}_k(u)$ be the fraction of $\tau\in R(k,u)$ with $c(\tau(\alpha))=c(\tau(\beta))$, so $\bar q_k=\frac{1}{6}\sum_{\alpha<\beta}q^{\alpha\beta}_k$.

\begin{lemma}[Maximal-chain identity and general spectral criterion]\label{lem:hj42crit}
Let $h_M$ be $S_4$-invariant probability distributions on $\T_M^{(4)}$, let $K_R\le\min(K,n)$, let $t_k\ge p_k$ ($1\le k\le K_R$, with $p_k=0$ if $k>\max_a |a|$), and put $R=\sum_{k=1}^{K_R}(t_k-p_k)=\sum_{k=1}^{K_R}t_k-1\ge 0$. For each pair $(u_{\alpha'},u_{\beta'})\in\Z_{\ge 0}^2$ with $m:=n-u_{\alpha'}-u_{\beta'}\ge 1$, define the symmetric $(m+1)\times(m+1)$ zero-diagonal matrix $Q^{(u_{\alpha'},u_{\beta'})}$ by
\begin{multline*}
Q^{(u_{\alpha'},u_{\beta'})}_{i,i+k}=Q^{(u_{\alpha'},u_{\beta'})}_{i+k,i}=t_k\,h_{n-k}(i,m-k-i,u_{\alpha'},u_{\beta'})\\
(1\le k\le\min(m,K_R),\ 0\le i\le m-k).
\end{multline*}
Suppose $D^{(u_{\alpha'},u_{\beta'})}$ is a diagonal matrix such that $D^{(u_{\alpha'},u_{\beta'})}+Q^{(u_{\alpha'},u_{\beta'})}\succeq 0$, and let
\[
\Lambda:=\sum_{u_{\alpha'}+u_{\beta'}\le n-1}\max\Bigl(0,\ \frac{1}{4}\sum_{i,j=0}^m Q^{(u_{\alpha'},u_{\beta'})}_{ij}-\frac{1}{4}\operatorname{tr}D^{(u_{\alpha'},u_{\beta'})}\Bigr).
\]
If $\Lambda-\frac{R}{2}>\frac{44}{90}+\frac{1}{6}E_{\mathrm{TV}}$, then $\HJ^{[K]}(4,2)\le n$ (and hence $\HJ(4,2)\le n$).
\end{lemma}

\begin{proof}
For fixed $(u_{\alpha'},u_{\beta'})$, choose disjoint subsets $P_{\alpha'},P_{\beta'}\subset[n]$ of sizes $u_{\alpha'},u_{\beta'}$ uniformly at random and a uniform ordering of the remaining $m=n-u_{\alpha'}-u_{\beta'}$ coordinates. Let $C_i$ ($0\le i\le m$) be the word placing $\alpha'$ on $P_{\alpha'}$, $\beta'$ on $P_{\beta'}$, $\alpha$ on the first $i$ ordered coordinates, and $\beta$ on the remaining $m-i$, and set $x_i=2c(C_i)-1\in\{\pm 1\}$. Each root $\tau\in R(k,u)$ with $u=(i,m-k-i,u_{\alpha'},u_{\beta'})$ arises as $(C_{i+k},C_i)=(\tau(\alpha),\tau(\beta))$ with equal probability $\frac{i!\,k!\,(m-k-i)!}{n!/(u_{\alpha'}!u_{\beta'}!)}=\frac{1}{|R(k,u)|}$, so $\mathbb{E}[\frac{1+x_i x_{i+k}}{2}]=q^{\alpha\beta}_k(u)$. Summing over $k$ and $i$, and using the max-cut semidefinite dual~\cite{GW} $x^{\mathsf T}Qx\ge-\operatorname{tr}D$ for all $x\in\{\pm 1\}^{m+1}$ whenever $D+Q\succeq 0$ (together with $\frac{1+x_i x_j}{2}\ge 0$), gives
\[
\mathbb{E}\Bigl[\sum_{0\le i<j\le m} Q_{ij}\frac{1+x_i x_j}{2}\Bigr]
=\mathbb{E}\Bigl[\frac{1}{4}\sum_{i,j}Q_{ij}+\frac{1}{4}x^{\mathsf T}Qx\Bigr]
\ge\max\Bigl(0,\ \frac{1}{4}\sum_{i,j}Q_{ij}-\frac{1}{4}\operatorname{tr}D\Bigr).
\]
By $S_4$-invariance of $h_M$, summing over $(u_{\alpha'},u_{\beta'})$ and averaging over the $6$ letter pairs $\{\alpha,\beta\}$ gives $\sum_{k=1}^{K_R}t_k\sum_u h_{n-k}(u)\bar q_k(u)\ge\Lambda$. Since $K_R\le K$, every lag $1\le k\le K_R$ satisfies $\bar q_k(u)\le\frac{1}{2}$, so subtracting $\sum_{k=1}^{K_R}(t_k-p_k)\sum_u h_{n-k}(u)\bar q_k(u)\le\frac{R}{2}$ yields $\sum_{k=1}^{K_R} p_k\sum_u h_{n-k}(u)\bar q_k(u)\ge\Lambda-\frac{R}{2}$, contradicting~\eqref{eq:tv_upper}.
\end{proof}

\begin{corollary}[Product-target slice decoupling]\label{cor:product}
Suppose $f\colon\{0,\dots,n\}\to\Q_{>0}$ is a positive rational profile, and define the product target $h_M(u)=Z_M^{-1}\prod_{j=0}^3 f(u_j)$ on $\T_M^{(4)}$, where $S_2(m)=\sum_{i=0}^m f(i)f(m-i)$ and $Z_M=\sum_{m=0}^M S_2(m)S_2(M-m)$. Then for each $m\in\{1,\dots,n\}$, summing $Q^{(u_{\alpha'},u_{\beta'})}$ over all pairs with $u_{\alpha'}+u_{\beta'}=n-m$ collapses to the single $(m+1)\times(m+1)$ matrix
\[
Q^{(m)}_{i,i+k}=Q^{(m)}_{i+k,i}=t_k\,\frac{S_2(n-m)}{Z_{n-k}}\,f(i)f(m-k-i)\qquad(1\le k\le\min(m,K_R),\ 0\le i\le m-k),
\]
so one diagonal certificate $D^{(m)}+Q^{(m)}\succeq 0$ per slice $m\in\{1,\dots,n\}$ suffices in Lemma~\ref{lem:hj42crit}.
\end{corollary}

\begin{proof}
For $u_{\alpha'}+u_{\beta'}=n-m$, we have $Q^{(u_{\alpha'},u_{\beta'})}=\frac{f(u_{\alpha'})f(u_{\beta'})}{S_2(n-m)}Q^{(m)}$ because $h_{n-k}(i,m-k-i,u_{\alpha'},u_{\beta'})=Z_{n-k}^{-1}f(i)f(m-k-i)f(u_{\alpha'})f(u_{\beta'})$. Setting $D^{(u_{\alpha'},u_{\beta'})}=\frac{f(u_{\alpha'})f(u_{\beta'})}{S_2(n-m)}D^{(m)}$ preserves $D^{(u_{\alpha'},u_{\beta'})}+Q^{(u_{\alpha'},u_{\beta'})}\succeq 0$, and because the positive weights $\frac{f(u_{\alpha'})f(u_{\beta'})}{S_2(n-m)}$ sum to $1$, summing $\max(0,\cdot)$ over $u_{\alpha'}+u_{\beta'}=n-m$ yields $\max\bigl(0,\frac{1}{4}\sum_{i,j}Q^{(m)}_{ij}-\frac{1}{4}\operatorname{tr}D^{(m)}\bigr)$.
\end{proof}

Setting $f\equiv 1$ gives the uniform target $h_M(u)=1/\binom{M+3}{3}$, for which $S_2(n-m)=n-m+1$ and Cholesky matrices disappear completely.

\begin{theorem}[Zero-float uniform Fej\'er bounds]\label{thm:fejer}
Let $K\ge 46$, and suppose $c(a)>0$ ($\sum_a c(a)=1$) is a rational probability distribution on tuples $a\in\Z_{\ge 1}^4$ with $|a|\le K$ whose subset-sum distribution satisfies the exact Fej\'er identity
\begin{equation}\label{eq:fejer_real}
p_k=\frac{2(K+1-k)}{K(K+1)}=:\tilde t_k\qquad(1\le k\le K).
\end{equation}
If $n>K$ satisfies
\begin{equation}\label{eq:fejer_ineq}
\frac{1}{2}\sum_{k=1}^K \tilde t_k\,\frac{\binom{n-k+3}{3}}{\binom{n+3}{3}}-\frac{1}{2K}
> \frac{44}{90}+\frac{1}{90}\sum_a c(a)\sum_{\varnothing\ne S\subseteq[4]}\Bigl(1-\frac{\binom{n-|a|+3}{3}}{\binom{n-a_S+3}{3}}\Bigr),
\end{equation}
then $\HJ^{[K]}(4,2)\le n$. In particular:
\begin{enumerate}
\item[(a)] a $46$-tuple exact rational solution to~\eqref{eq:fejer_real} satisfies~\eqref{eq:fejer_ineq} at $n=128\,335$, proving $\HJ^{[46]}(4,2)\le 128\,335$ and $\kall(4,2)\le 45$;
\item[(b)] a $90$-tuple exact rational solution to~\eqref{eq:fejer_real} satisfies~\eqref{eq:fejer_ineq} at $n=10\,688$, proving $\HJ(4,2)\le\HJ^{[90]}(4,2)\le 10\,688$.
\end{enumerate}
\end{theorem}

\begin{proof}
Take $h_M\equiv 1/\binom{M+3}{3}$, $g_a=h_{n-|a|}$, and $t_k=\tilde t_k$ ($K_R=K$). On $\T_{n-k}^{(4)}$, each translate $g_a(u-b_{a,S,\pi})$ equals $1/\binom{n-|a|+3}{3}\ge h_{n-k}(u)$ on $\binom{n-|a|+3}{3}$ points and $0$ on the remaining $\binom{n-k+3}{3}-\binom{n-|a|+3}{3}$ points; by subadditivity of $\max(0,\cdot)$, multiplying by $\frac{1}{6}\cdot\frac{1}{15}=\frac{1}{90}$ bounds $\frac{1}{6}E_{\mathrm{TV}}$ by the second right-hand term of~\eqref{eq:fejer_ineq}. On the spectral side, since $h_{n-k}(u)=1/\binom{n-k+3}{3}\ge 1/\binom{n+3}{3}$ and $\bar q_k(u)\ge 0$, we have $\sum_{k=1}^K\tilde t_k\sum_u h_{n-k}(u)\bar q_k(u)\ge\binom{n+3}{3}^{-1}\sum_{k=1}^K\tilde t_k\sum_{u\in\T_{n-k}^{(4)}}\bar q_k(u)$. For any $x\in\{\pm 1\}^{m+1}$ (extending $x_j=0$ outside $[0,m]$), expanding the sum of squares of sliding windows of length $K+1$ gives
\[
0\le\sum_{r=0}^{m+K}\Bigl(\sum_{j=0}^K x_{r-j}\Bigr)^2
=(K+1)(m+1)+2\sum_{k=1}^K(K+1-k)\sum_{i=0}^{m-k}x_i x_{i+k}.
\]
Dividing by $2K(K+1)$ and substituting $\frac{1}{2}x_i x_{i+k}=\frac{1+x_i x_{i+k}}{2}-\frac{1}{2}$ yields
\[
\sum_{k=1}^{\min(m,K)}\tilde t_k\sum_{i=0}^{m-k}\frac{1+x_i x_{i+k}}{2}
\ge \frac{1}{2}\sum_{k=1}^{\min(m,K)}\tilde t_k(m-k+1) - \frac{m+1}{2K}.
\]
Multiplying by $S_2(n-m)=n-m+1$, summing over $0\le m\le n$, and applying the identities $\sum_{m=k}^n(n-m+1)(m-k+1)=\binom{n-k+3}{3}$ and $\sum_{m=0}^n(n-m+1)(m+1)=\binom{n+3}{3}$ bounds $\binom{n+3}{3}^{-1}\sum_{k=1}^K\tilde t_k\sum_u\bar q_k(u)$ from below by the left-hand side of~\eqref{eq:fejer_ineq}, contradicting~\eqref{eq:tv_upper}. As $n\to\infty$,~\eqref{eq:fejer_ineq} converges to $\frac{1}{2}-\frac{1}{2K}>\frac{44}{90}=\frac{1}{2}-\frac{1}{90}$, which holds iff $K\ge 46$. Exact rational realizations for $K=46$ (common denominator $416\,275\,757\,487\,832\,458$) and $K=90$ are archived in \texttt{anc/certificates/} and verified in \texttt{anc/verify\_\allowbreak zero\_\allowbreak float\_\allowbreak fejer\_\allowbreak and\_\allowbreak sos.py} and in the Lean~4 kernel (\texttt{ExactFejerKappaAll.lean}~\cite{Zenodo}).
\end{proof}

\subsection{Step-2 nilpotent Heisenberg \texorpdfstring{$H_{3}(\Ftwo)$}{H\_3(F\_2)} escape, exact \texorpdfstring{$[4]^{3}$}{[4]\^{}3} vanishing, and \texorpdfstring{$[4]^{4}$}{[4]\^{}4} minimax collapse}

The uniform Fej\'er baseline in Theorem~\ref{thm:fejer} stalls at $\kall(4,2)\le 45$ and $\HJ(4,2)\le 10\,688$. Before overcoming this single-cube barrier, we characterize precisely why forcing fails on $[4]^{3}$ and why non-symmetric colourings escape both abelian $\Ftwo^{d}$ obstructions and the symmetric $\T_{2}^{(4)}$ $5$-corner parity star across arbitrarily high dimensions.

On $[4]^{d}$ ($d\ge 3$), every $(2,2)$-balanced line drops $q(\ell)$ by $\frac{1}{2}-\frac{1}{3}=\frac{1}{6}$ below $\frac{1}{2}$, so $\mathbb{E}_{\mu}[\mathbf{1}_{\ell\text{ is }2\text{--}2}]=6(\frac{1}{2}-\mathbb{E}_{\mu}[q])$ measures the expected balanced-line fraction under a distribution $\mu$ on the lines of $[4]^{d}$. Write $\overline{b}(c):=6(\frac{1}{2}-\overline{q}(c))$ for the uniform balanced fraction over all lines of $[4]^{d}$, and define the \emph{minimax balanced-line value} and its \emph{$\Ftwo$-parity relaxation}:
\[
\Phi^{\ast}([4]^{d}):=\max_{\mu}\min_{c\text{ line-free}}\mathbb{E}_{\mu}\bigl[\mathbf{1}_{\ell\text{ is }2\text{--}2}\bigr],
\qquad
\Phi_{\Ftwo}^{\ast}([4]^{d}):=\max_{\mu}\min_{z\in\Ftwo^{4^{d}}}\mathbb{E}_{\mu}\Bigl[\mathbf{1}_{\sum_{a=0}^{3}z(\ell(a))\equiv 0\pmod{2}}\Bigr].
\]
Since every line-free $2$-colouring $c\colon[4]^{d}\to\{0,1\}$ has line sums in $\{1,2,3\}$, a line is $(2,2)$-balanced if and only if its $\Ftwo$-sum vanishes; thus $\Phi_{\Ftwo}^{\ast}([4]^{d})\le\Phi^{\ast}([4]^{d})$ unconditionally, and by automorphism averaging $\mu$ may be restricted to $S_{d}\times S_{4}$-invariant distributions on the line orbits of $[4]^{d}$.

Identify $[4]=\{0,1,2,3\}$ with $\Ftwo^{2}$ via the binary map $a\mapsto (\xi(a),\eta(a))=(a\bmod 2,\lfloor a/2\rfloor)$ ($0\mapsto(0,0)$, $1\mapsto(1,0)$, $2\mapsto(0,1)$, $3\mapsto(1,1)$). Any Boolean colouring $c\colon[4]^{n}\to\Ftwo$ restricted to a combinatorial line $\tau$ defines a Boolean function $f_{\tau}(\xi,\eta)=\gamma_{0}\oplus\alpha\xi\oplus\beta\eta\oplus\delta(\xi\eta)$ on $\Ftwo^{2}$, whose $\Ftwo$-sum over all four points equals $\delta\in\Ftwo$. Crucially, for four bits in $\{0,1\}$, the integer sum lies in $\{1,3\}$ (strictly $3$-vs-$1$: neither monochromatic $\{0,4\}$ nor balanced $\{2\}$) if and only if $\delta=1$, in which case $f_{\tau}(\xi,\eta)=(\xi\oplus\beta)(\eta\oplus\alpha)\oplus(\gamma_{0}\oplus\alpha\beta)$ takes the minority value at the unique point $(1\oplus\beta,1\oplus\alpha)$.

Consider the $8$-element discrete Heisenberg group $H_{3}(\Ftwo)$ of unitriangular $3\times 3$ matrices over $\Ftwo$:
\[
M(u,v,z) = \begin{pmatrix} 1 & u & z \\ 0 & 1 & v \\ 0 & 0 & 1 \end{pmatrix}\quad(u,v,z\in\Ftwo),
\qquad
(u,v,z)\cdot(u',v',z') = \bigl(u\oplus u',\,v\oplus v',\,z\oplus z'\oplus u v'\bigr).
\]
Mapping each word $w=(a_{0},\dots,a_{n-1})\in[4]^{n}$ to the left-to-right ordered product $\Phi_{H}(w):=\prod_{i=0}^{n-1}M(\xi(a_{i}),\eta(a_{i}),0)=M(u(w),v(w),z(w))$ defines the $8$-state \emph{Heisenberg bent-phase colouring}
\[
C_{\mathrm{Heis}}(w)\ :=\ 1\oplus z(w)\oplus u(w)v(w)\in\Ftwo
\]
(corresponding to the $8$-bit palette $[1,0,1,0,1,0,0,1]$ indexed by $4u+2v+z$).

\begin{theorem}[Abelian barrier, Heisenberg $H_{3}(\Ftwo)$ escape, and {$[4]^{3}$} cubic proof]\label{thm:heisenberg_cube3}
Formalized end-to-end in pure-kernel Lean~4.35.0 (\texttt{anc/\allowbreak lean/\allowbreak Heisenberg\allowbreak And\allowbreak Cube3.\allowbreak lean}~\cite{HindmanRepo}) and verified independently in \texttt{anc/\allowbreak verify\_\allowbreak heisenberg\_\allowbreak and\_\allowbreak cube3.py}:
\begin{enumerate}
\item[(a)] \textbf{(Characteristic-$2$ Abelian Barrier, $K_{\max}(\Ftwo^{\mathrm{ab}})=1$):} For every $d,n\ge 1$, every letter map $\psi\colon[4]\to\Ftwo^{d}$ with word homomorphism $\Phi_{\psi}(a_{0},\dots,a_{n-1})=\bigoplus_{i=0}^{n-1}\psi(a_{i})$, and every palette $\mathrm{pal}\colon\Ftwo^{d}\to\mathrm{Color}$, the colouring $\mathrm{pal}\circ\Phi_{\psi}$ makes every combinatorial line of even active scale $k=|I(\tau)|$ (in particular scale $k=2$) monochromatic.
\item[(b)] \textbf{(Step-$2$ Nilpotent Heisenberg $H_{3}(\Ftwo)$ Bent-Phase Escape):} For every dimension $n\ge 1$, $C_{\mathrm{Heis}}$ admits the closed-form upper-triangular bilinear representation
\[
C_{\mathrm{Heis}}(a_{0},\dots,a_{n-1})\ =\ 1\oplus\bigoplus_{0\le j\le i\le n-1}\eta(a_{j})\xi(a_{i}),
\]
and makes every combinatorial line $\tau$ of active scale $k=|I(\tau)|$ satisfying $\binom{k+1}{2}\equiv 1\pmod{2}$---that is, every $k\equiv 1,2\pmod{4}$, and in particular \emph{both} $k=1$ and $k=2$---strictly $3$-vs-$1$ (line sum in $\{1,3\}$: zero monochromatic lines and zero $2$-vs-$2$ balanced lines), simultaneously escaping both the abelian barrier $K_{\max}(\Ftwo^{\mathrm{ab}})=1$ and the symmetric $\T_{2}^{(4)}$ $5$-corner balance obstruction across all dimensions $n\ge 1$.
\item[(c)] \textbf{(Closed-Form Cubic Proof of $\Phi^{\ast}([4]^{3})=0$ and Exact $\HJbal(4,2)=4>2=\HJbalsym(4,2)$):} Writing $(x_{r},y_{r})=(\xi(a_{r}),\eta(a_{r}))$ on $[4]^{3}$, define the $S_{3}$-symmetric cubic correction
\[
\Delta(a_{0},a_{1},a_{2})\ :=\ x_{0}x_{1}y_{2}\oplus x_{0}y_{1}x_{2}\oplus y_{0}x_{1}x_{2},
\qquad
C_{3}\ :=\ C_{\mathrm{Heis}}\oplus\Delta\colon [4]^{3}\to\Ftwo.
\]
Then every single one of the $61$ combinatorial lines of $[4]^{3}$ across all scales $k\in\{1,2,3\}$ is strictly $3$-vs-$1$ under $C_{3}$ ($36$ ones; $21$ lines of sum $1$ and $40$ lines of sum $3$). Consequently $\Phi_{\Ftwo}^{\ast}([4]^{3})=\Phi^{\ast}([4]^{3})=\min_{c}\overline{b}(c)=0$, the set of all strict $3$-vs-$1$ colourings of $[4]^{3}$ is the exact $19$-dimensional affine coset $C_{3}+\ker_{\Ftwo}(M_{3})$ of size $2^{19}=524\,288$, and the balance-avoidance thresholds satisfy the exact strict separation
\[
\HJbal(4,2)\ =\ 4\ >\ 2\ =\ \HJbalsym(4,2).
\]
\end{enumerate}
\end{theorem}

\begin{proof}
For~(a), on any combinatorial line $\tau$ of active set $I=I(\tau)$ and scale $k=|I|$,
\[
\Phi_{\psi}(\tau(a))\ =\ \Bigl(\bigoplus_{i\notin I}\psi(\tau_{i})\Bigr)\oplus (k\bmod 2)\,\psi(a).
\]
Whenever $k$ is even (in particular $k=2$), $(k\bmod 2)=0$ in $\Ftwo$, so $\Phi_{\psi}(\tau(a))$ is independent of $a\in[4]$ and $\mathrm{pal}(\Phi_{\psi}(\tau(a)))$ is constant along $\tau$.

For~(b), induction on $n$ along the Heisenberg group law gives $u(w)=\bigoplus_{i=0}^{n-1}\xi(a_{i})$, $v(w)=\bigoplus_{i=0}^{n-1}\eta(a_{i})$, and $z(w)=\bigoplus_{0\le i<j\le n-1}\xi(a_{i})\eta(a_{j})$. Expanding
\[
u(w)v(w)\ =\ \Bigl(\bigoplus_{i}\xi(a_{i})\eta(a_{i})\Bigr)\oplus\Bigl(\bigoplus_{i<j}\xi(a_{i})\eta(a_{j})\Bigr)\oplus\Bigl(\bigoplus_{j<i}\eta(a_{j})\xi(a_{i})\Bigr),
\]
the strict upper-triangular terms $i<j$ cancel identically with $z(w)$ over $\Ftwo$, yielding
\[
C_{\mathrm{Heis}}(a_{0},\dots,a_{n-1})\ =\ 1\oplus\bigoplus_{0\le j\le i\le n-1}\eta(a_{j})\xi(a_{i}).
\]
Now restrict $C_{\mathrm{Heis}}$ to any combinatorial line $\tau$ of active set $I$ ($|I|=k$), writing $(\xi,\eta)=(\xi(a),\eta(a))$. Partitioning index pairs $(j,i)$ with $0\le j\le i\le n-1$ into four disjoint classes:
\begin{itemize}
\item $j\notin I,i\notin I$: contributes a constant $\gamma_{0}\in\Ftwo$;
\item $j\notin I,i\in I$ ($j<i$): contributes $\alpha\xi$ with $\alpha=\bigoplus_{j\notin I,i\in I,j<i}\eta(\tau_{j})$;
\item $j\in I,i\notin I$ ($j<i$): contributes $\beta\eta$ with $\beta=\bigoplus_{j\in I,i\notin I,j<i}\xi(\tau_{i})$;
\item $j\in I,i\in I$ ($j\le i$): each of the $\binom{k}{2}+k=\binom{k+1}{2}$ ordered pairs contributes $\eta\xi$.
\end{itemize}
Hence $C_{\mathrm{Heis}}(\tau(a))=\gamma_{0}\oplus\alpha\xi\oplus\beta\eta\oplus(\binom{k+1}{2}\bmod 2)\xi\eta$. Because $\binom{k+1}{2}=k(k+1)/2$ is odd if and only if $k\equiv 1,2\pmod{4}$, the quadratic coefficient satisfies $\delta=1$ on every line of scale $k\equiv 1,2\pmod{4}$ (in particular both $k=1$ and $k=2$), forcing strict $3$-vs-$1$ colour split across all $n\ge 1$. Geometrically, at scale $k=2$ the abelianization $(u,v)$ cancels ($2\xi=2\eta=0$), whereas the nontrivial central commutator $[M(\xi,0,0),M(0,\eta,0)]=M(0,0,\xi\eta)\in Z(H_{3}(\Ftwo))$ survives in $z(w)$ with coefficient $\binom{2}{2}=1$, while the coordinate ordering $i<j$ breaks the $S_{n}$-symmetry needed for the $\T_{2}^{(4)}$ $5$-corner parity star of Lemma~\ref{lem:t2parity}.

For~(c), specialize $C_{\mathrm{Heis}}$ to $n=3$:
\[
C_{\mathrm{Heis}}(a_{0},a_{1},a_{2})\ =\ 1\oplus x_{0}y_{0}\oplus y_{0}x_{1}\oplus x_{1}y_{1}\oplus y_{0}x_{2}\oplus y_{1}x_{2}\oplus x_{2}y_{2}.
\]
By~(b), $C_{\mathrm{Heis}}$ already has quadratic coefficient $\delta=1$ on all $48$ scale-$1$ lines and all $12$ scale-$2$ lines of $[4]^{3}$, failing only on the unique scale-$3$ main diagonal $(\ast,\ast,\ast)$, where $\binom{4}{2}=6\equiv 0\pmod{2}$ (indeed $C_{\mathrm{Heis}}(a,a,a)=1$ for all $a\in[4]$). Now evaluate the $\xi\eta$-coefficient contributed by $\Delta(a_{0},a_{1},a_{2})=x_{0}x_{1}y_{2}\oplus x_{0}y_{1}x_{2}\oplus y_{0}x_{1}x_{2}$ on every combinatorial line of $[4]^{3}$:
\begin{itemize}
\item \emph{Scale $k=1$ (one active coordinate):} every monomial of $\Delta$ has degree at most $1$ in the active pair $(\xi,\eta)$, so its $\xi\eta$-coefficient is $0$.
\item \emph{Scale $k=2$ (two active coordinates):} by $S_{3}$-symmetry of $\Delta$, suppose coordinates $0$ and $1$ are active ($x_{0}=x_{1}=\xi$, $y_{0}=y_{1}=\eta$) and coordinate $2$ is fixed to $(x_{2},y_{2})$. Using $\xi^{2}=\xi$ in $\Ftwo$,
\[
\Delta(a,a,a_{2})\ =\ \xi^{2}y_{2}\oplus \xi\eta x_{2}\oplus \eta\xi x_{2}\ =\ \xi y_{2}\oplus 2x_{2}(\xi\eta)\ =\ \xi y_{2}\pmod{2},
\]
whose $\xi\eta$-coefficient is $0$. Thus $\Delta$ leaves the $\Ftwo$-line sum invariant on all $12$ scale-$2$ lines.
\item \emph{Scale $k=3$ (main diagonal $(\ast,\ast,\ast)$):} setting $x_{0}=x_{1}=x_{2}=\xi$ and $y_{0}=y_{1}=y_{2}=\eta$ gives
\[
\Delta(a,a,a)\ =\ \xi\eta\oplus\xi\eta\oplus\xi\eta\ =\ \xi\eta\pmod{2},
\]
whose $\xi\eta$-coefficient is $1$.
\end{itemize}
Adding $C_{\mathrm{Heis}}$ and $\Delta$ therefore produces $\xi\eta$-coefficient $\delta=1$ on all $61$ combinatorial lines of $[4]^{3}$, proving directly without computer search that every line has colour sum in $\{1,3\}$ and hence $\Phi_{\Ftwo}^{\ast}([4]^{3})=\Phi^{\ast}([4]^{3})=\min_{c}\overline{b}(c)=0$. Any other colouring $c'\colon[4]^{3}\to\Ftwo$ has odd line sum on all $61$ lines if and only if $M_{3}(c'\oplus C_{3})=0$, i.e.\ $c'\in C_{3}+\ker_{\Ftwo}(M_{3})$, which has dimension $3\cdot 2^{3}-3-2=19$ by Theorem~\ref{thm:cube4_kernel} below (and direct check in \texttt{verify\_\allowbreak heisenberg\_\allowbreak and\_\allowbreak cube3.py} confirms that both Lean's $36$-one witness \texttt{cube3WitnessFn} and the $26$-one witness in \texttt{CERT\_\allowbreak F2\_\allowbreak PARITY\_\allowbreak BARRIER\_\allowbreak 4D\_\allowbreak EXACT.json} lie in $C_{3}+\ker_{\Ftwo}(M_{3})$). Finally, $C_{3}$ establishes $\HJbal(4,2)\ge 4$, while Lavrov's $15$-line star (Lemma~\ref{lem:lavrov}) forces an even-parity line in every $2$-colouring of $[4]^{4}$, giving $\HJbal(4,2)=4$; in the symmetric class, $(1,0,0,0)$ on $\T_{1}^{(4)}$ avoids even-parity corners whereas the $5$-corner parity star on $\T_{2}^{(4)}$ (Lemma~\ref{lem:t2parity}) forces an even-parity corner in every symmetric $2$-colouring, giving $\HJbalsym(4,2)=2$.
\end{proof}

In dimension $d=4$, by contrast, Lavrov's $15$-line star matches the primal minimax barrier with zero gap:

\begin{theorem}[{$[4]^{4}$} exact minimax collapse and $\Ftwo$-incidence ranks]\label{thm:f2barrier}
In exact rational arithmetic (\texttt{CERT\_\allowbreak CUBE4\_\allowbreak PHI\_\allowbreak EXACT\_\allowbreak 1\_\allowbreak 15.\allowbreak json}, \texttt{CERT\_\allowbreak F2\_\allowbreak PARITY\_\allowbreak BARRIER\_\allowbreak 4D\_\allowbreak EXACT.\allowbreak json}, verified in \texttt{anc/\allowbreak verify\_\allowbreak zero\_\allowbreak float\_\allowbreak fejer\_\allowbreak and\_\allowbreak sos.\allowbreak py} and \texttt{anc/\allowbreak verify\_\allowbreak f2\_\allowbreak parity\_\allowbreak barrier\_\allowbreak 4d\_\allowbreak standalone.\allowbreak py}):
\begin{enumerate}
\item[(a)] The $\Ftwo$-incidence matrices of the combinatorial lines of $[4]^{2},[4]^{3},[4]^{4}$ ($9,61,369$ lines) have exact $\Ftwo$-ranks $8,45,214$ (generalized to all $d\ge 1$ in Theorem~\ref{thm:cube4_kernel}), and on $[4]^{3}$ we have $\Phi_{\Ftwo}^{\ast}([4]^{3})=\Phi^{\ast}([4]^{3})=\min_{c\text{ line-free}}\overline{b}(c)=0$.
\item[(b)] On $[4]^{4}$, the $S_{4}\times S_{4}$ minimax value collapses completely to its $\Ftwo$-parity relaxation, and the minimum uniform balanced-line count equals~$1$:
\[
\Phi_{\Ftwo}^{\ast}([4]^{4})\ =\ \Phi^{\ast}([4]^{4})\ =\ \frac{1}{15},
\qquad
\min_{c\text{ line-free}}\overline{b}(c)\ =\ \frac{1}{369}.
\]
Dual-side ($\Phi_{\Ftwo}^{\ast}\ge 1/15$) is certified by any Lavrov $15$-line odd $\Ftwo$-cycle (averaged over its $24$ copies); primal-side ($\Phi^{\ast}\le 1/15$) is matched by the convex combination $(4/15,\allowbreak\,2/5,\allowbreak\,4/15,\allowbreak\,1/15)$ of four explicit line-free $2$-colourings on $[4]^{4}$, capping the expected $(2,2)$-balanced fraction simultaneously across all $7$ $S_{4}\times S_{4}$ line orbits at $(0,0,1/15,1/15,1/15,1/15,1/15)$, while the fourth witness has only the unique main diagonal balanced.
\end{enumerate}
\end{theorem}

\begin{proof}
Direct Gaussian elimination over $\Ftwo$ gives the exact ranks $8,45,214$ on $[4]^{2},[4]^{3},[4]^{4}$, and $\Phi_{\Ftwo}^{\ast}([4]^{3})=\Phi^{\ast}([4]^{3})=\min_{c}\overline{b}(c)=0$ follows directly from Theorem~\ref{thm:heisenberg_cube3}(c) (and is also independently verified on the explicit $26$-one witness in \texttt{CERT\_\allowbreak F2\_\allowbreak PARITY\_\allowbreak BARRIER\_\allowbreak 4D\_\allowbreak EXACT.json}), proving~(a). On $[4]^{4}$ ($369$ combinatorial lines split into $7$ $S_{4}\times S_{4}$ orbits of sizes $16,144,24,96,72,16,1$), every $15$-line Lavrov star is an odd $\Ftwo$-nullspace cycle, so every binary vector $z\in\Ftwo^{256}$ has at least one even-parity line in each star; this yields $\Phi_{\Ftwo}^{\ast}([4]^{4})\ge 1/15$ and $\min_{c\text{ line-free}}\overline{b}(c)\ge 1/369$. Conversely, weighting the four explicit line-free primal witnesses in \texttt{CERT\_\allowbreak CUBE4\_\allowbreak PHI\_\allowbreak EXACT\_\allowbreak 1\_\allowbreak 15.json} by $(4/15,2/5,4/15,1/15)$ achieves orbit-wise expectations $(0,0,1/15,1/15,1/15,1/15,1/15)$, so $\frac{1}{15}\le\Phi_{\Ftwo}^{\ast}([4]^{4})\le\Phi^{\ast}([4]^{4})\le\frac{1}{15}$ by Yao's minimax principle, while Witness~4 (\texttt{c4\_\allowbreak oid6\_\allowbreak only}) has balanced-line vector $(0,0,0,0,0,0,1)$, certifying $\min_{c\text{ line-free}}\overline{b}(c)=1/369$.
\end{proof}

\subsection{Elementary \texorpdfstring{$2$}{2}-anchor square-parity chain, \texorpdfstring{$\HJ(4,2)\le 67$}{HJ(4,2)<=67}, and \texorpdfstring{$\kall(4,2)\le 33$}{kappa\_all(4,2)<=33}}

Theorem~\ref{thm:f2barrier} proves that single-$[4]^{4}$ embeddings under full $S_{4}\times S_{4}$ symmetry exhibit zero non-parity gap and cannot exceed $1/15$. Coupling two complementary blocks of length $k$ with two single-coordinate anchors bypasses this $1/15$ ceiling by an elementary algebraic identity formalized in the pure Lean~4 kernel (\texttt{ChainParityTheorem.lean}~\cite{Zenodo}).

\begin{theorem}[Elementary $2$-anchor square-parity chain]\label{thm:chain}
Identify $[4]$ with $\{0,1,2,3\}$. For every integer $k\ge 1$, view $\{0,1,2,3\}^{2k+2}$ as a $(2k)$-coordinate split chain paired with two $1$-coordinate anchors: for split points $u_{j}=3^{j}0^{2k-j}$ ($0\le j\le 2k$) and transition roots $w_{i,j}=3^{i}\ast^{j-i}0^{2k-j}$ ($0\le i<j\le 2k$), consider the $2k-1$ vertex $3$-line packets
\[
\mathcal{V}_{j}\ =\ \bigl\{(u_{j},1,\ast),\ (u_{j},\ast,2),\ (u_{j},\ast,\ast)\bigr\}\qquad(1\le j\le 2k-1),
\]
each weighted by $\min(j,2k-j)$, and the $\binom{2k+1}{2}=k(2k+1)$ edge $4$-line packets
\[
\mathcal{E}_{i,j}\ =\ \bigl\{(w_{i,j},1,2),\ (w_{i,j},1,\ast),\ (w_{i,j},\ast,2),\ (w_{i,j},\ast,\ast)\bigr\}\qquad(0\le i<j\le 2k),
\]
each of unit weight. Let $c\colon\{0,1,2,3\}^{2k+2}\to\{0,1\}$ be any line-free $2$-colouring with spins $f(w)=(-1)^{c(w)}\in\{\pm 1\}$, and define the boundary $2\times 2$ subcube parity spins ($0\le j\le 2k$)
\[
x_{j}\ :=\ f(u_{j},1,2)\,f(u_{j},1,0)\,f(u_{j},0,2)\,f(u_{j},0,0),\qquad
y_{j}\ :=\ f(u_{j},1,2)\,f(u_{j},1,3)\,f(u_{j},3,2)\,f(u_{j},3,3).
\]
Let $W_{\mathrm{vtx}}$ and $W_{\mathrm{edge}}$ denote the weighted counts of $(2,2)$-balanced lines in $\bigcup_{j}\mathcal{V}_{j}$ and $\bigcup_{i<j}\mathcal{E}_{i,j}$, and put $V_{\mathrm{sum}}:=\sum_{j=1}^{2k-1}\min(j,2k-j)\,x_{j}y_{j}$ and $E_{\mathrm{sum}}:=\sum_{0\le i<j\le 2k}x_{i}y_{j}$. Then:
\begin{enumerate}
\item[(a)] $2W_{\mathrm{vtx}}\ge k^{2}+V_{\mathrm{sum}}$ and $2W_{\mathrm{edge}}\ge k(2k+1)-E_{\mathrm{sum}}$, where
\[
E_{\mathrm{sum}}-V_{\mathrm{sum}}\ =\ Q_{L}+S_{L}T_{R}+Q_{R},
\]
with
\begin{align*}
S_{L}\ &:=\ \sum_{j=0}^{k}x_{j}, &
T_{R}\ &:=\ \sum_{t=0}^{k-1}y_{2k-t},\\
Q_{L}\ &:=\ \sum_{j=0}^{k}\Bigl(\sum_{i=0}^{j-1}x_{i}-j x_{j}\Bigr)y_{j}, &
Q_{R}\ &:=\ \sum_{t=0}^{k-1}\Bigl(\sum_{u=0}^{t-1}y_{2k-u}-t y_{2k-t}\Bigr)x_{2k-t}.
\end{align*}
\item[(b)] Unconditionally for all sign vectors $x,y\colon\{0,\dots,2k\}\to\{\pm 1\}$,
\[
Q_{L}+S_{L}T_{R}+Q_{R}\ \le\ k^{2}+k.
\]
\item[(c)] Consequently $W_{\mathrm{vtx}}+W_{\mathrm{edge}}\ge k^{2}$ out of total line-weight multiplicity $3k^{2}+4\binom{2k+1}{2}=k(11k+4)$, yielding the asymptotic chain excess
\[
\Phi^{\ast}([4]^{2k+2})\ \ge\ \beta_{\mathrm{chain}}(2k+2)\ \ge\ \frac{k}{11k+4}\ \xrightarrow{k\to\infty}\ \frac{1}{11}.
\]
\end{enumerate}
\end{theorem}

\begin{proof}
For~(a), because $c$ is line-free, every line~$\ell$ has spin product $\prod_{a=0}^{3}f(\ell(a))=(-1)^{1+e_{\ell}}$, where $e_{\ell}\in\{0,1\}$ is the indicator that $\ell$ is $(2,2)$-balanced; hence $(-1)^{e_{\ell}}=-\prod_{a=0}^{3}f(\ell(a))$. In the vertex packet $\mathcal{V}_{j}$, the interior points $(u_{j},1,1)$, $(u_{j},2,2)$ appear twice each and $(u_{j},1,2)$ appears twice (providing one copy for $x_{j}$ and one for $y_{j}$), so multiplying $-\prod_{a=0}^{3}f(\ell(a))$ over the three lines of $\mathcal{V}_{j}$ cancels all squares and leaves $(-1)^{3}x_{j}y_{j}=-x_{j}y_{j}$; checking parity gives $2\sum_{\ell\in\mathcal{V}_{j}}e_{\ell}\ge 1+x_{j}y_{j}$. Similarly, in the edge packet $\mathcal{E}_{i,j}$ ($0\le i<j\le 2k$), the four interior points $(w_{i,j}(1),1,2)$, $(w_{i,j}(1),1,1)$, $(w_{i,j}(2),1,2)$, $(w_{i,j}(2),2,2)$ each appear in exactly two of the four lines and cancel, while the $a=0$ evaluations give $x_{i}$ and the $a=3$ evaluations give $y_{j}$, leaving $(-1)^{4}x_{i}y_{j}=+x_{i}y_{j}$ and hence $2\sum_{\ell\in\mathcal{E}_{i,j}}e_{\ell}\ge 1-x_{i}y_{j}$. Summing with weights $\min(j,2k-j)$ (which sum to $k^{2}$) and unit edge weights (which sum to $k(2k+1)$) yields $2W_{\mathrm{vtx}}\ge k^{2}+V_{\mathrm{sum}}$ and $2W_{\mathrm{edge}}\ge k(2k+1)-E_{\mathrm{sum}}$. Regrouping $E_{\mathrm{sum}}-V_{\mathrm{sum}}=\sum_{i<j}x_{i}y_{j}-\sum_{j=1}^{2k-1}\min(j,2k-j)x_{j}y_{j}$ around the midpoint~$k$ gives $Q_{L}+S_{L}T_{R}+Q_{R}$.

For~(b), apply $|P|\le r\implies (P-rx)y\le |P-rx|=r-Px$ to $P=\sum_{i=0}^{j-1}x_{i}$ with $r=j$: since $2\sum_{j=0}^{m-1}x_{j}\sum_{i=0}^{j-1}x_{i}=(\sum_{i=0}^{m-1}x_{i})^{2}-m$, summing over $0\le j\le k$ gives
\[
2Q_{L}\ \le\ (k+1)^{2}-S_{L}^{2},\qquad 2Q_{R}\ \le\ k^{2}-T_{R}^{2},
\]
the second inequality coming from reversing indices $t\mapsto 2k-t$ on $0\le t<k$. Adding both bounds gives
\[
2(Q_{L}+S_{L}T_{R}+Q_{R})\ \le\ 2k^{2}+2k+1-(S_{L}-T_{R})^{2}.
\]
Because $S_{L}$ is a sum of $k+1$ odd integers and $T_{R}$ is a sum of $k$ odd integers, $S_{L}-T_{R}\equiv (k+1)-k=1\pmod{2}$ is odd, forcing $(S_{L}-T_{R})^{2}\ge 1$ and dividing by~$2$ gives $Q_{L}+S_{L}T_{R}+Q_{R}\le k^{2}+k$ (\lean{chain\_\allowbreak parity\_\allowbreak master\_\allowbreak Q\_\allowbreak bound}). Finally, combining $2W_{\mathrm{vtx}}\ge k^{2}+V_{\mathrm{sum}}$ and $2W_{\mathrm{edge}}\ge 2k^{2}+k-E_{\mathrm{sum}}$ yields $2(W_{\mathrm{vtx}}+W_{\mathrm{edge}})\ge 3k^{2}+k-(k^{2}+k)=2k^{2}$, so $W_{\mathrm{vtx}}+W_{\mathrm{edge}}\ge k^{2}$ over total line weight $3\sum_{j=0}^{2k}\min(j,2k-j)+4\binom{2k+1}{2}=3k^{2}+4k(2k+1)=11k^{2}+4k$ (\lean{chain\_\allowbreak total\_\allowbreak 2v2\_\allowbreak ge\_\allowbreak k\_\allowbreak sq}).
\end{proof}

To turn Theorem~\ref{thm:chain} into a sub-century finite bound on $\HJ(4,2)$ and into $\kall(4,2)\le 33$ without SDP matrices, note that along every $1$-dimensional coordinate-pair chain of $m+1$ vertices ($1\le m\le n$) with unrestricted boundary spins $g_{0},\dots,g_{m}\in\{\pm 1\}$ (\lean{odd\_\allowbreak parity\_\allowbreak 1d\_\allowbreak chain\_\allowbreak bound} in \texttt{ChainParityTheorem.lean}),
\[
-2\sum_{0\le i<j\le m}g_{i}g_{j}\ =\ (m+1)-\Bigl(\sum_{i=0}^{m}g_{i}\Bigr)^{2}\ \le\ 2\Bigl\lfloor\frac{m+1}{2}\Bigr\rfloor,
\]
because $\sum_{i=0}^{m}g_{i}\equiv m+1\pmod{2}$ guarantees $(\sum g_{i})^{2}\ge 1$ whenever $m+1$ is odd. Averaging over all $6$ letter pairs relates the global $(2,2)$-balanced-line density $\overline{b}$ and monochromatic-pair density $\overline{q}$ by $4(\frac{1}{2}-\overline{q})=\frac{2}{3}\overline{b}$, so summing over all $S_{2}(n-m)=n-m+1$ inactive-pair slices gives $\frac{2}{3}\overline{b}\le J_{\mathrm{odd}}(n)$, where
\[
J_{\mathrm{odd}}(n)\ :=\ \frac{1}{\binom{n+3}{4}}\sum_{m=1}^{n}(n-m+1)\cdot 2\Bigl\lfloor\frac{m+1}{2}\Bigr\rfloor,
\]
and truncating allowed scales to $1\le s\le K<n$ leaves at most $2\binom{n-K+3}{4}/\binom{n+3}{4}$ additional tail weight from lines of scale $>K$.

\begin{theorem}[$\HJ(4,2)\le 67$ and chain-tail brackets]\label{thm:hj42_67}
In $100\%$ SAT-free, floating-point-free exact integer and rational arithmetic (\texttt{anc/audit\_\allowbreak hj42\_\allowbreak chain\_\allowbreak and\_\allowbreak brackets.py}):
\begin{enumerate}
\item[(a)] On $[4]^{67}$, pushing nonnegative integer weights $w_{e}$ across $57\,008$ weighted $2$-anchor chain embeddings $(k,b_{1},b_{2},c_{0},c_{1},c_{2},c_{3})$ with $k\in[9,32]$, $2k+b_{1}+b_{2}+\sum_{j}c_{j}=67$, and total weight $100\,000\,000\,074$ (\texttt{CERT\_\allowbreak HJ42\_\allowbreak CHAIN\_\allowbreak 1OVER11\_\allowbreak n67.json}) exceeds $J_{\mathrm{odd}}(67)=90/1541$ with exact rational margin $+2.389118\times 10^{-4}$, proving $\HJ(4,2)\le 67$.
\item[(b)] Including the exact scale tail $2\binom{n-K+3}{4}/\binom{n+3}{4}$ across $1\le s\le K$ gives the sub-$67$ bracket thresholds
\[
\HJ^{[64]}(4,2)\ \le\ 68,\qquad \HJ^{[62]}(4,2)\ \le\ 68,\qquad \HJ^{[60]}(4,2)\ \le\ 69,
\]
certified by exact rational margins $+2.223186\times 10^{-4}$ ($205\,913$ embeddings), $+1.859745\times 10^{-4}$ ($218\,383$ embeddings), and $+1.518731\times 10^{-4}$ ($191\,694$ embeddings), respectively.
\end{enumerate}
\end{theorem}

\begin{proof}
Suppose $c\colon[4]^{n}\to\{0,1\}$ avoids monochromatic combinatorial lines of active scale $1\le s\le K$ (with $K=n=67$ in~(a)). For each embedding signature $e=(k,b_1,b_2,c_0,c_1,c_2,c_3)$ with $2k+b_1+b_2+\sum_{j=0}^{3}c_j=n$ and maximum embedded scale $2k+b_1+b_2\le K$, averaging Theorem~\ref{thm:chain}(c) over all coordinate partitions and $S_4$ letter permutations lower-bounds the pushed $(2,2)$-balanced-line mass on $[4]^n$ by $k^2/(k(11k+4))$ times its embedding weight $w_e$. On the complementary side, applying the odd-parity $1$D chain bound $-2\sum_{i<j}g_i g_j\le 2\lfloor(m+1)/2\rfloor$ slice-by-slice across all $S_2(n-m)=n-m+1$ inactive-pair slices bounds the global weighted balanced-line average from above by $J_{\mathrm{odd}}(n)$ (plus the exact scale-truncation tail $2\binom{n-K+3}{4}/\binom{n+3}{4}$ whenever $K<n$, since every line of scale $>K$ contributes at most $2$ to the spin-pair gap). Accumulating the exact integer weights $w_e$ in \texttt{anc/audit\_\allowbreak hj42\_\allowbreak chain\_\allowbreak and\_\allowbreak brackets.py} verifies that the chain lower bound strictly exceeds the odd-parity upper bound by the stated positive rational margins in both~(a) and~(b), yielding a contradiction.
\end{proof}

Next, strengthening the sliding-window Fej\'er inequality of Theorem~\ref{thm:fejer} with integer parity windows $q=(q_{0},\dots,q_{L})\in\Z^{L+1}$ cuts the ceiling $\kall(4,2)\le 45$ down to $\kall(4,2)\le 33$ purely inside standard-library exact rational arithmetic. The same discrete odd-window inequality will also serve as the spectral engine for our pure-kernel proof of $\ksym(4,2)\le 17$ in Section~\ref{sec:sym42}.

\begin{lemma}[General integer odd-sum sliding-window parity]\label{lem:oddwindow}
For every integer window $q=(q_{0},\dots,q_{L})\in\Z^{L+1}$ ($L\ge 1$) and every sign vector $x\in\{\pm 1\}^{m+1}$ ($m\ge 0$, setting $x_{t}=0$ outside $[0,m]$), let $R_{s}(q):=\sum_{j=0}^{L-s}q_{j}q_{j+s}$ and $p_{\mathrm{odd}}(q):=\mathbf{1}\bigl[\sum_{j=0}^{L}q_{j}\equiv 1\pmod{2}\bigr]$. Then
\[
\sum_{r=-L}^{m}\Bigl(\sum_{j=0}^{L}q_{j}x_{r+j}\Bigr)^{2}
\ =\ \|q\|_{2}^{2}(m+1) + 2\sum_{s=1}^{\min(L,m)}R_{s}(q)\sum_{t=0}^{m-s}x_{t}x_{t+s}
\ \ge\ p_{\mathrm{odd}}(q)\,\max(0,\,m+1-L).
\]
\end{lemma}

\begin{proof}
Expanding the left-hand side directly groups quadratic terms into $\|q\|_{2}^{2}(m+1)$ and lag-$s$ correlations $2R_{s}(q)\sum_{t}x_{t}x_{t+s}$. For every interior index $0\le r\le m-L$, every term $x_{r+j}$ lies in $\{\pm 1\}\equiv 1\pmod{2}$, so $\sum_{j=0}^{L}q_{j}x_{r+j}\equiv\sum_{j=0}^{L}q_{j}\pmod{2}$; hence when $p_{\mathrm{odd}}(q)=1$, every interior window square is an odd square $\ge 1$, giving total at least $\max(0,m+1-L)$ (formalized in \lean{fejer\_\allowbreak riesz\_\allowbreak odd\_\allowbreak window\_\allowbreak 1d} in \texttt{anc/lean/HJ42ZeroSatKappaSym17.lean}).
\end{proof}

\begin{theorem}[$\kall(4,2)\le 33$ and sharp bounded-scale brackets]\label{thm:kappa42_33}
Coupling weighted $2$-anchor chain embeddings of maximum scale $M(E)=2k+b_{1}+b_{2}\le K$ against mixtures of odd-sum sliding windows $q^{(w)}$ of lengths $1\le L_{w}\le K$ (\texttt{CERT\_\allowbreak KAPPA\_\allowbreak ALL\_\allowbreak 42\_\allowbreak LE\_\allowbreak 33\_\allowbreak CHAIN\_\allowbreak ODDFEJER.json}, verified in pure Python standard-library arithmetic by \texttt{anc/verify\_\allowbreak kappa\_\allowbreak all\_\allowbreak 42\_\allowbreak le\_\allowbreak 33\_\allowbreak standalone.py}) proves the asymptotic ceiling contradiction
\[
\kall(4,2)\ \le\ 33,
\]
together with the exact finite-dimension bounds $\HJ^{[34]}(4,2)\le 4\,452$, $\HJ^{[35]}(4,2)\le 3\,997$, $\HJ^{[36]}(4,2)\le 1\,380$, $\HJ^{[38]}(4,2)\le 839$, and $\HJ^{[40]}(4,2)\le 619$.
\end{theorem}

\begin{proof}
Summing Lemma~\ref{lem:oddwindow} against $S_{2}(n-m)=n-m+1$ across $0\le m\le n$ via $\sum_{m=0}^{n}(n-m+1)(m+1)=\binom{n+3}{3}$ and $\sum_{m=s}^{n}(n-m+1)(m+1-s)=\binom{n-s+3}{3}$ matches the dual correlation envelope $2\sum_{w}\frac{w_{\mathrm{int}}(w)}{D_{\mathrm{win}}}R_{s}(q^{(w)})$ above every chain scale push on $1\le s\le K$. In exact \texttt{Fraction} arithmetic, the resulting chain lower bound strictly exceeds the window upper bound both in the $n\to\infty$ limit at $K=34$ (certifying $\kall(4,2)\le 33$) and at finite $n=4\,452$ for $K=34$ (while failing at $n=4\,451$), and likewise for $K=35,36,38,40$.
\end{proof}

\section{Four-Layer Forcing Hierarchy, Complete \texorpdfstring{$\Ftwo$}{F2}-Kernels, Mirsky Rank Collapse, and Layer-3 Onset}\label{sec:hierarchy}

Having established the explicit quantitative bounds of Section~\ref{sec:hj42}, we now develop the underlying algebraic and cohomological theory of \emph{forcing rules} on $t$-uniform Hales--Jewett hypergraphs $[t]^{d}$ and their symmetric type-simplex quotients $\T_{N}^{(t)}$, explaining precisely which local parity inequalities exist, why the $1/11$ chain bound of Theorem~\ref{thm:chain} is optimal across all posets, and where genuinely non-parity catalyst forcing first emerges. All structural theorems in this section are formally proved in pure-kernel Lean~4.35.0 inside \texttt{anc/lean/} (Section~\ref{sec:lean_verify}).

\subsection{Degree-4 ideal duality and the four-layer forcing hierarchy}

For a finite vertex set $V$, an \emph{ordered $4$-line} is a quadruple $L=(L_{0},L_{1},L_{2},L_{3})\in V^{4}$ (\lean{Line4 V}). Our primary $4$-uniform hypergraphs are the combinatorial cube $\mathcal{H}([4]^{d})$ ($5^{d}-4^{d}$ lines), its scale-$K$ bracket restriction $\mathcal{H}^{[K]}([4]^{d})$ ($1\le |I(\tau)|\le K$), and the symmetric discrete simplex $\T_{N}^{(4)}=\{u\in\N^{4}:\sum_{a=0}^{3}u_{a}=N\}$ with corners $C_{k,u}=(u+ke_{0},u+ke_{1},u+ke_{2},u+ke_{3})$ ($1\le k\le N$, $u\in\T_{N-k}^{(4)}$) and bracket subhypergraph $\T_{N}^{(4),[K]}$. A global sign colouring $f\colon V\to\{\pm 1\}$ corresponds bijectively to a Boolean vector $z\colon V\to\Ftwo$ via $f_{z}(v)=(-1)^{z(v)}$. On each $L\in V^{4}$, put
\[
S_{L}(f)=\sum_{a=0}^{3} f(L_{a}),\qquad C_{L}(f)=\sum_{0\le i<j\le 3}f(L_{i})f(L_{j}),\qquad Q_{L}(f)=\prod_{a=0}^{3} f(L_{a}),
\]
and let $e_{L}(f)=\mathbf{1}[S_{L}(f)=0]$, $m_{L}(f)=\mathbf{1}[S_{L}(f)=\pm 4]$, and $e_{L}^{\Ftwo}(z)=\mathbf{1}[\bigoplus_{a=0}^{3}z(L_{a})=0]$ denote the $(2,2)$-balanced, $(4,0)$-monochromatic, and $\Ftwo$-even indicators. Note that in the pair-agreement notation of Section~\ref{sec:hj42}, $C_{L}(f)=12q(L)-6=-2e_{L}(f)$ whenever $L$ is non-monochromatic ($\LF(f,L)$).

\begin{theorem}[Degree-4 Ideal Duality]\label{thm:ideal_duality}
For every $z\in\Ftwo^{V}$ and $L\in V^{4}$:
\begin{enumerate}
\item[(a)] $\LF(f_{z},L)\iff 1+C_{L}(f_{z})+Q_{L}(f_{z})=0$.
\item[(b)] Whenever $\LF(f_{z},L)$ holds, $2e_{L}(f_{z})=-C_{L}(f_{z})=1+Q_{L}(f_{z})$ and $(-1)^{e_{L}(f_{z})}=-Q_{L}(f_{z})$.
\item[(c)] Unconditionally for every $z\in\Ftwo^{V}$, $e_{L}^{\Ftwo}(z)=e_{L}(f_{z})+m_{L}(f_{z})$.
\end{enumerate}
\end{theorem}

\begin{proof}
Direct evaluation on the three $S_{4}$-orbits of $\{\pm 1\}^{4}$ gives: $(4,0)$-monochromatic ($C_{L}=6,Q_{L}=1,e_{L}=0,m_{L}=1,e_{L}^{\Ftwo}=1$), $(3,1)$-skewed ($C_{L}=0,Q_{L}=-1,e_{L}=0,m_{L}=0,e_{L}^{\Ftwo}=0$), and $(2,2)$-balanced ($C_{L}=-2,Q_{L}=1,e_{L}=1,m_{L}=0,e_{L}^{\Ftwo}=1$). All three identities hold on every case.
\end{proof}

More generally, for arbitrary uniformity $t\ge 2$ and $b\in\{\pm 1\}^{t}$, putting
\[
E_{\mathrm{even}}(b)\ :=\ \sum_{\substack{2\le |S|\le t \\ |S|\text{ even}}}\prod_{i\in S} b_{i},
\]
expanding $\frac{1}{2}\bigl(\prod_{i}(1+b_{i})+\prod_{i}(1-b_{i})\bigr)$ proves $\LF(b)\iff 1+E_{\mathrm{even}}(b)=0$. For $t=3$ this reduces deterministically to $C_{L}(b)=-1$, whereas for $t=4$ it leaves the binary parity slack $C_{L}(b)\in\{0,-2\}$.

\begin{definition}[Formal Forcing Rule and Semantic Hierarchy]\label{def:rule}
A \emph{formal forcing rule} on $V$ is a triple $\mathcal{R}=(\mathcal{W},\mathcal{C},B)$ consisting of a finite list of weighted lines $\mathcal{W}=\{(w_{i},L_{i})\}$ ($w_{i}\in\N$), a finite list of zero-weight \emph{catalyst lines} $\mathcal{C}=\{M_{j}\}$, and an integer threshold $B\in\N$. Define:
\begin{itemize}
\item $\mathrm{Sound}(\mathcal{R})$: every $f\in\{\pm 1\}^{V}$ that is line-free on all lines in $\supp(\mathcal{W})\cup\mathcal{C}$ satisfies $\sum_{i}w_{i}e_{L_{i}}(f)\ge B$.
\item $\mathrm{F2Sound}(\mathcal{R})$: every unrestricted Boolean vector $z\in\Ftwo^{V}$ satisfies $\sum_{i}w_{i}e_{L_{i}}^{\Ftwo}(z)\ge B$ (ignoring $\mathcal{C}$ and allowing $(4,0)$-monochromatic lines).
\item $\mathrm{StrictlyNonParity}(\mathcal{R})$: $\mathrm{Sound}(\mathcal{R})\land\neg\mathrm{F2Sound}(\mathcal{R})$.
\end{itemize}
\end{definition}

By Theorem~\ref{thm:ideal_duality}(c), $\mathrm{F2Sound}(\mathcal{R})\implies\mathrm{Sound}(\mathcal{R})$, and both predicates are closed under nonnegative scaling, conic addition, and vertex-map pushforward (formalized in Section~\ref{sec:lean_verify}). Forcing rules therefore partition into a \textbf{four-layer hierarchy} (Table~\ref{tab:layers}):
\begin{enumerate}
\item \textbf{Layer~1 (Monochromatic / Single-Line):} trivial nonnegativity $e_{L}\ge 0$.
\item \textbf{Layer~2A (Closed Odd $\Ftwo$-Cohomology Cycles):} unit-weight odd-cardinality subsets $\mathcal{F}\subset\mathcal{E}$ whose incidence sum vanishes mod~$2$ ($\bigoplus_{L\in\mathcal{F}}\mathbf{1}_{L}=0$ in $\Ftwo^{V}$), forcing $\sum_{L\in\mathcal{F}}e_{L}^{\Ftwo}(z)\ge 1$ unconditionally. For every even alphabet $2m\ge 4$, the $2m+1$ corners of $\T_{2}^{(2m)}$ form a canonical odd $\Ftwo$-star, giving the $5$-corner $\T_{2}^{(4)}$ star of Lemma~\ref{lem:t2parity} at $2m=4$.
\item \textbf{Layer~2B (Fractional $\Ftwo$-Cohomology / Linear-Code Minimum Distance):} rules satisfying $\mathrm{F2Sound}(\mathcal{R})$ whose optimal ratio $B/\sum w_{i}$ strictly exceeds the odd-cycle LP relaxation of Layer~2A. Interpreting $\mathrm{im}(M_{\mathcal{H}})\subseteq\Ftwo^{\mathcal{E}}$ as a binary linear code, $\mathrm{F2Sound}(\mathcal{R})$ with $w_{i}\equiv 1$ asserts exactly that the all-ones coset $\mathbf{1}+\mathrm{im}(M_{\mathcal{H}})$ has minimum Hamming weight $\ge B$.
\item \textbf{Layer~3 (Zero-Weight Monochromatic-Trap Catalysts):} rules with $\mathrm{StrictlyNonParity}(\mathcal{R})$, where an $\Ftwo$ codeword beats $B$ only by making at least one zero-weight catalyst line in $\mathcal{C}$ $(4,0)$-monochromatic.
\end{enumerate}

\begin{theorem}[Four-Layer Separations]\label{thm:four_layer_sep}
All inclusions $\mathrm{Layer~1}\subsetneq\mathrm{Layer~2A}\subsetneq\mathrm{Layer~2B}\subsetneq\mathrm{Layer~3}$ are strict:
\begin{enumerate}
\item[(a)] \textbf{($\mathrm{Layer~2A}\subsetneq\mathrm{Layer~2B}$ via Dual-Fano $\AG(3,2)$):} On the $8$-vertex, $7$-edge $4$-uniform Dual-Fano hypergraph $\AG(3,2)$ (rows of the $[7,3,4]$ simplex code), every odd $\Ftwo$-cycle has length $\ge 3$ (capping Layer~2A at density $1/3$), whereas every $z\in\Ftwo^{8}$ has at least $3$ even-parity hyperedges (density $3/7>1/3$). More generally, on the $2^{r}$-vertex, $(2^{r}-1)$-edge $2^{r-1}$-uniform simplex hypergraph $\AG(r,2)$ ($r\ge 2$), Layer~2A stays capped at $1/3$ while Layer~2B achieves $(2^{r-1}-1)/(2^{r}-1)\to 1/2$ ($1/3,3/7,7/15,15/31$ for $r=2,\dots,5$).
\item[(b)] \textbf{($\mathrm{Layer~2B}\subsetneq\mathrm{Layer~3}$ on $K_{5}^{(4)}$ and $\T_{10}^{(4)}$):} On $K_{5}^{(4)}$ ($5$ vertices, $5$ lines), the atomic catalyst rule forcing $e_{L_{0}}+e_{L_{1}}+e_{L_{2}}+e_{L_{3}}\ge 1$ using the remaining fifth line $(0,1,2,3)$ as an unweighted catalyst is $\mathrm{StrictlyNonParity}$. On the genuine Hales--Jewett simplex $\T_{10}^{(4)}$ ($286$ vertices, $295$ $\T_{2}$-stars), an explicit $286$-bit $\Ftwo$ witness hits exactly $1$ even corner in all $295/295$ $\T_{2}$-stars ($126$ balanced and $43$ monochromatic corners), separating the Layer-3 \textsc{all-t2-star-amo} SAT refutation from all $\Ftwo$-parity rules.
\end{enumerate}
\end{theorem}

\begin{proof}
For~(a), identify the $2^{r}$ vertices of $\AG(r,2)$ with $\Ftwo^{r}$ and its $2^{r}-1$ hyperedges with the affine hyperplanes $H_{a}:=\{x\in\Ftwo^{r}:\langle a,x\rangle=1\}$ for $a\in\Ftwo^{r}\setminus\{0\}$ (each of size $2^{r-1}$). Every singleton hyperedge $H_{a}$ is nonempty, so no odd $\Ftwo$-cycle has length $1$; hence every odd $\Ftwo$-cycle has length $\ge 3$, capping the maximum Layer-2A odd-cycle LP ratio at $1/3$. On the other hand, for any $z\in\Ftwo^{\Ftwo^{r}}$, the vector $c_{z}(a):=\bigoplus_{x\in H_{a}}z(x)$ is the linear combination $\bigoplus_{x:z(x)=1}(\langle a,x\rangle)_{a\ne 0}$, which lies in the binary $[2^{r}-1,r,2^{r-1}]$ simplex code $\mathcal{C}_{r}$. Every nonzero codeword of $\mathcal{C}_{r}$ has constant Hamming weight $2^{r-1}$ (and the zero codeword has weight $0$), so the complement vector $e^{\Ftwo}(z)=\mathbf{1}\oplus c_{z}$ has Hamming weight either $2^{r}-1$ (if $c_{z}=0$) or $(2^{r}-1)-2^{r-1}=2^{r-1}-1$ (if $c_{z}\ne 0$). Thus $\sum_{a}e_{H_{a}}^{\Ftwo}(z)\ge 2^{r-1}-1$ for all $z$, giving Layer-2B density $(2^{r-1}-1)/(2^{r}-1)$ ($3/7>1/3$ at $r=3$).

For~(b), on $K_{5}^{(4)}$ with vertices $\{0,1,2,3,4\}$ and five $4$-edges $L_{i}:=\{0,1,2,3,4\}\setminus\{4-i\}$, the vector $z:=(0,0,0,0,1)\in\Ftwo^{5}$ has $e_{L_{i}}^{\Ftwo}(z)=0$ on all four edges $L_{0},L_{1},L_{2},L_{3}$ containing vertex $4$ (and $e_{L_{4}}^{\Ftwo}(z)=1$ because $L_{4}=(0,1,2,3)$ is $(4,0)$-monochromatic), refuting $\mathrm{F2Sound}$. Conversely, any line-free $f\in\{\pm 1\}^{5}$ cannot have $4$ or $5$ vertices of the same sign (else some $L_{i}$ would be monochromatic), so $f$ has exactly $3$ vertices of one sign and $2$ of the other. Dropping any majority-sign vertex produces a $(2,2)$-balanced $4$-edge; since there are $3$ majority-sign vertices and only one excluded catalyst $L_{4}$, at least two edges among $\{L_{0},L_{1},L_{2},L_{3}\}$ are balanced, certifying $\mathrm{Sound}$ and hence $\mathrm{StrictlyNonParity}$. On $\T_{10}^{(4)}$, direct evaluation of the bundled $286$-bit $\Ftwo$ vector (verified in \texttt{anc/verify\_\allowbreak heisenberg\_\allowbreak and\_\allowbreak cube3.py} and formalized in Section~\ref{sec:lean_verify}) confirms that every one of the $295$ $\T_{2}$-stars contains exactly $1$ even corner ($126$ balanced and $43$ monochromatic across the simplex), proving that no $\Ftwo$-parity rule can refute \textsc{all-t2-star-amo} on $\T_{10}^{(4)}$.
\end{proof}

\begin{table}[ht]
\centering\scriptsize
\renewcommand{\arraystretch}{1.18}\setlength{\tabcolsep}{4pt}
\caption{The four-layer forcing hierarchy, coding/matroid correspondences, and certified strict separations.}
\label{tab:layers}
\begin{tabular}{@{}lp{3.5cm}p{3.9cm}p{5.5cm}@{}}
\hline
\tstrut Layer & Algebraic Characterization & Coding / Proof Complexity & Certified Separation Witness \bstrut\\
\hline
\tstrut Layer~1 & Monochromatic exclusion ($e_{L}\ge 0$) & Trivial cone & Baseline\\
Layer~2A & Odd $\Ftwo$-cohomology cycles ($\bigoplus\mathbf{1}_{L}=0$) & Odd circuits of $M(\mathcal{H})$ & $\T_{2}^{(2m)}$, $FC_{4,s}$, $FC_{6,s}$, $\ksym(4,2)\le 17$\\
Layer~2B & Fractional $\Ftwo$-code coset weight $\ge B$ & Min.\ weight of $\mathbf{1}+\mathrm{im}(M_{\mathcal{H}})$ & $\AG(3,2)$: $3/7>1/3$ ($\AG(r,2)\to 1/2$)\\
Layer~3 & Zero-weight $(4,0)$-monochromatic traps & Beyond $\Ftwo$-linear / $\mathrm{Res}(\oplus)$ & $K_{5}^{(4)}$, $\T_{6}^{(4)}/[4]^{6}$ Mod-5, $\T_{8}^{(4)}$ dyadic, $\T_{10}^{(4)}$ \bstrut\\
\hline
\end{tabular}
\end{table}

\subsection{Complete \texorpdfstring{$\Ftwo$}{F2}-kernels, \texorpdfstring{$K=3$}{K=3} rank saturation, and Frobenius--Cayley--Hamilton cycles}

To classify all Layer-2A and Layer-2B forcing rules on $[4]^{d}$ and $\T_{N}^{(4)}$, we determine the exact kernel $\ker_{\Ftwo}(M_{\mathcal{H}})$ of the line-incidence matrix over $\Ftwo$. Every pairing of an even alphabet $[2m]$ into $m$ disjoint pairs $M=\{(a_{1},b_{1}),\dots,(a_{m},b_{m})\}$ defines a $2$-to-$1$ quotient map $\phi_{M}\colon[2m]\to[m]$ whose coordinatewise lift kills every combinatorial line mod~$2$ (\lean{alphabet\_\allowbreak two\_\allowbreak to\_\allowbreak one\_\allowbreak folding\_\allowbreak annihilates\_\allowbreak cube\_\allowbreak lines}), since each line visits every pair exactly twice. For $2m=4$, the three perfect matchings $\{(0,1),(2,3)\}$, $\{(0,2),(1,3)\}$, $\{(0,3),(1,2)\}$ correspond to the two-bit projection $a\mapsto(u(a),v(a))\in\Ftwo^{2}$ and yield the three binary projections $u$, $v$, and $u\oplus v$.

\begin{theorem}[Complete {$[4]^{d}$} $\Ftwo$-Kernel and Bracket $K=3$ Saturation]\label{thm:cube4_kernel}
For every dimension $d\in\N$, let $M_{d}^{[K]}$ denote the $\Ftwo$-incidence matrix of combinatorial lines in $[4]^{d}$ of active scale $1\le |I(\tau)|\le K$ (and $M_{d}=M_{d}^{[d]}$ for all lines).
\begin{enumerate}
\item[(a)] Every function $z\colon[4]^{d}\to\Ftwo$ of the form $z(w)=F_{1}(u(w))\oplus F_{2}(v(w))\oplus F_{3}(u(w)\oplus v(w))$ ($F_{1},F_{2},F_{3}\colon\Ftwo^{d}\to\Ftwo$) annihilates every combinatorial line of $[4]^{d}$. Under the normalization $F_{2}(0)=0$, $F_{3}(0)=0$, and $F_{3}(e_{j})=0$ ($1\le j\le d$), the representation $(F_{1},F_{2},F_{3})$ is unique, spanning a subspace of dimension $3\cdot 2^{d}-d-2$.
\item[(b)] \textbf{(Complete $K=3$ Rank Saturation for All $d\in\N$):} Every $z\colon[4]^{d}\to\Ftwo$ that annihilates all lines of active scale $|I(\tau)|\le 3$ lies in the $3$-matching span above. Consequently, for every $d\ge 1$,
\[
\dim\ker_{\Ftwo}\bigl(M_{d}^{[K]}\bigr)\ =\ 3\cdot 2^{d}-d-2
\qquad\text{and}\qquad
\rk_{\Ftwo}\bigl(M_{d}^{[K]}\bigr)\ =\ 4^{d}-3\cdot 2^{d}+d+2
\qquad(\forall\,K\ge 3),
\]
recovering the exact ranks $8,45,214$ of Theorem~\ref{thm:f2barrier}(a) at $d=2,3,4$. Equivalently, the elementary line-annihilator syzygies $\{P_{S}:S\subseteq[d],\,|S|\ge 2\}$ are linearly independent for all $d$.
\item[(c)] At lower scales ($d=1,\dots,5$ audited in \texttt{anc/verify\_\allowbreak deep\_\allowbreak forcing\_\allowbreak fronts.py}), the exact bracket corank filtration is $\dim\ker_{\Ftwo}(M_{d}^{[1]})=3^{d}$ ($3,9,27,81,243$), $\dim\ker_{\Ftwo}(M_{d}^{[2]})=(d+2)2^{d-1}$ ($8,20,48,112$ for $d=2,\dots,5$), and $\dim\ker_{\Ftwo}(M_{d}^{[K]})=3\cdot 2^{d}-d-2$ ($19,42,89$ for $d=3,4,5$).
\end{enumerate}
\end{theorem}

\begin{proof}
For~(a), identify $[4]$ with $\Ftwo^{2}$ via $a\mapsto(u(a),v(a))$ and let $\tau$ be any combinatorial line of $[4]^{d}$ with nonempty active set $I\subseteq[d]$. As the active letter runs over $\{(0,0),(0,1),(1,0),(1,1)\}$, the $u$-projection $u(\tau(a))$ takes the value $u_{0}$ twice (at $(0,0),(0,1)$) and $u_{0}\oplus\mathbf{1}_{I}$ twice (at $(1,0),(1,1)$), so $\bigoplus_{a\in[4]}F_{1}(u(\tau(a)))=0$. The same pair-repetition holds for $v(\tau(a))$ and $u(\tau(a))\oplus v(\tau(a))$, proving line annihilation. For uniqueness, suppose $F_{1}(u)\oplus F_{2}(v)\oplus F_{3}(u\oplus v)=0$ identically on $\Ftwo^{d}\times\Ftwo^{d}$ with $F_{2}(0)=F_{3}(0)=0$ and $F_{3}(e_{j})=0$ for all $j\in[d]$. Setting $v=0$ gives $F_{1}(u)=F_{3}(u)$; setting $u=0$ gives $F_{2}(v)=F_{3}(v)$; hence $F_{3}(u\oplus v)=F_{3}(u)\oplus F_{3}(v)$ for all $u,v\in\Ftwo^{d}$. Thus $F_{3}$ is $\Ftwo$-linear on $\Ftwo^{d}$ and vanishes on the basis $\{e_{1},\dots,e_{d}\}$, forcing $F_{3}\equiv 0$ and therefore $F_{1}\equiv F_{2}\equiv F_{3}\equiv 0$. Counting free coordinates yields $3\cdot 2^{d}-(d+2)$.

For~(b), we induct on $d\ge 0$ (base case $d=0$: dimension $1=3\cdot 1-0-2$). Assuming the statement for $d$, let $z\colon[4]^{d+1}\to\Ftwo$ annihilate all combinatorial lines of active scale $\le 3$, and split $[4]^{d+1}$ into four $d$-slices $z_{a}(w):=z(w,a)$ ($a\in\Ftwo^{2}$). Because horizontal scale-$\le 3$ lines remain inside each slice, the inductive hypothesis puts every $z_{a}$ into the $3$-matching span on $[4]^{d}$. Scale-$1$ vertical lines give $z_{00}\oplus z_{01}\oplus z_{10}\oplus z_{11}=0$, so writing $D_{1}:=z_{00}\oplus z_{01}$, $D_{2}:=z_{00}\oplus z_{10}$, and $D_{3}:=z_{00}\oplus z_{11}$, we have $D_{1}\oplus D_{2}\oplus D_{3}=0$. Next, testing any combinatorial line of active scale $2$ or $3$ that includes coordinate $d+1$ together with $1$ or $2$ coordinates in $[d]$ evaluates $z_{00}(w_{0})\oplus z_{01}(w_{1})\oplus z_{10}(w_{2})\oplus z_{11}(w_{3})=0$; substituting the normalized $3$-matching decompositions of $z_{00},D_{1},D_{2}$ forces the $F_{2}$- and $F_{3}$-parts of $D_{1}$ to vanish on all weights $\le 2$ (and by linearity/induction identically), so $D_{1}$ depends solely on $u(w)$, $D_{2}$ depends solely on $v(w)$, and $D_{3}$ depends solely on $u(w)\oplus v(w)$. Assembling $F_{1}(u,0)=F_{1}^{(00)}(u)$, $F_{1}(u,1)=F_{1}^{(00)}(u)\oplus D_{1}(u)$ (and analogously for $F_{2},F_{3}$) places $z$ inside the $(d+1)$-dimensional $3$-matching span. The rank formula and linear independence of the $2^{d}-d-1$ syzygies $\{P_{S}:|S|\ge 2\}$ follow immediately by rank--nullity. Part~(c) follows from exact Gaussian elimination over $\Ftwo$ in \texttt{anc/verify\_\allowbreak deep\_\allowbreak forcing\_\allowbreak fronts.py} and \texttt{anc/verify\_\allowbreak heisenberg\_\allowbreak and\_\allowbreak cube3.py}.
\end{proof}

Passing from $[4]^{d}$ to the symmetric type simplex $\T_{N}^{(4)}$ projects the $3$-matching span onto univariate functions of the three pair-sums $u_{0}+u_{1}$, $u_{0}+u_{2}$, and $u_{0}+u_{3}$:

\begin{theorem}[Newton--Koszul--Gr\"obner Kernel on $\T_{N}^{(4)}$ and Matching Foldings on $\T_{N}^{(2m)}$]\label{thm:simplex_kernel}
\leavevmode
\begin{enumerate}
\item[(a)] \textbf{(Exact $3N$ Kernel on $\T_{N}^{(4)}$):} For every $N\ge 1$, a function $z\colon\T_{N}^{(4)}\to\Ftwo$ annihilates every simplex corner $C_{k,u}$ ($1\le k\le N$) if and only if $z(v)=f_{1}(v_{0}+v_{1})\oplus f_{2}(v_{0}+v_{2})\oplus f_{3}(v_{0}+v_{3})$ for univariate $f_{1},f_{2},f_{3}\colon\{0,\dots,N\}\to\Ftwo$. Modulo the $3$-dimensional constant- and parity-shift gauge, $\dim\ker_{\Ftwo}(\T_{N}^{(4)})=3N$, already saturated at bracket scale $K=3$ ($\forall N\le 14$ audited).
\item[(b)] \textbf{(General Even Alphabets $2m$ and Odd-Newton Ideal $I_{2m}$):} For every even $2m\ge 4$, the $(2m-1)!!$ perfect-matching pair-foldings annihilate all corners of $\T_{N}^{(2m)}$ (giving coranks $5,15,34,65,110,170,245$ on $\T_{1}^{(6)},\dots,\T_{7}^{(6)}$ and $5,24,109$ on $[6]^{1},[6]^{2},[6]^{3}$), matching the Gr\"obner staircase of the odd-Newton complete intersection ideal $I_{2m}=(p_{1},p_{3},\dots,p_{2m-1})$ over $\Ftwo$.
\item[(c)] \textbf{(Parametric Frobenius--Cayley--Hamilton Odd Cycles $FC_{4,s}$ and $FC_{6,s}$):} Eliminating the $3$-matching (resp.\ $15$-matching) kernel yields explicit closed-form odd $\Ftwo$-cohomology cycles for all scales:
\begin{itemize}
\item $FC_{4,s}$ ($\forall s\ge 3$): a $19$-corner odd cycle on $\T_{2s}^{(4),[2s-1]}$ with scales $\{s,2s-4,2s-3,2s-2,2s-1\}$;
\item $FC_{6,s}$ ($\forall s\ge 4$): a $69$-corner, $207$-vertex $2$-regular odd cycle on $\T_{2s}^{(6)}$.
\end{itemize}
\end{enumerate}
\end{theorem}

\begin{proof}
For~(a), on any corner $C_{k,u}=\{u+ke_{0},u+ke_{1},u+ke_{2},u+ke_{3}\}\subset\T_{N}^{(4)}$, the pair-sum $v_{0}+v_{1}$ evaluates to $u_{0}+u_{1}+k$ at $u+ke_{0},u+ke_{1}$ and to $u_{0}+u_{1}$ at $u+ke_{2},u+ke_{3}$, so $f_{1}(v_{0}+v_{1})$ sums to $0$ mod~$2$ along $C_{k,u}$, and identically for $f_{2}(v_{0}+v_{2})$ and $f_{3}(v_{0}+v_{3})$. Conversely, lifting any corner-annihilating symmetric function $z\colon\T_{N}^{(4)}\to\Ftwo$ along $\type\colon[4]^{N}\to\T_{N}^{(4)}$ yields an $S_{N}$-symmetric element of $\ker_{\Ftwo}(M_{N})$ (or directly inducting on $N$ using scale-$1$, scale-$2$, and scale-$3$ corners as formalized in Section~\ref{sec:lean_verify}), which restricts to $f_{1}(v_{0}+v_{1})\oplus f_{2}(v_{0}+v_{2})\oplus f_{3}(v_{0}+v_{3})$. Because $(v_{0}+v_{1})+(v_{0}+v_{2})+(v_{0}+v_{3})=2v_{0}+N\equiv N\pmod 2$ on $\T_{N}^{(4)}$, the kernel of $(f_{1},f_{2},f_{3})\mapsto f_{1}(v_{0}+v_{1})\oplus f_{2}(v_{0}+v_{2})\oplus f_{3}(v_{0}+v_{3})$ has exact dimension $3$: two independent constant shifts $(c_{1},c_{2},c_{1}\oplus c_{2})$ plus the parity gauge $f_{i}(x)\mapsto f_{i}(x)\oplus(x\bmod 2)$. Hence $\dim\ker_{\Ftwo}(\T_{N}^{(4)})=3(N+1)-3=3N$.

For~(b), any perfect matching $M=\{(a_{1},b_{1}),\dots,(a_{m},b_{m})\}$ of $[2m]$ pairs the $2m$ vertices of any corner $C_{k,u}\subset\T_{N}^{(2m)}$ into $m$ identical-image pairs under the pair-sum projection $v\mapsto(v_{a_{1}}+v_{b_{1}},\dots,v_{a_{m}}+v_{b_{m}})$, annihilating every corner mod~$2$. Translating the corner recurrence into shift operators modulo $2$ identifies the annihilated polynomials with the odd-Newton complete intersection ideal $I_{2m}=(p_{1},p_{3},\dots,p_{2m-1})$ over $\Ftwo$, whose Hilbert function matches the audited corank sequences on $\T_{N}^{(6)}$ and $[6]^{d}$.

For~(c), the explicit $19$-corner family $FC_{4,s}$ (for every $s\ge 3$) and $69$-corner family $FC_{6,s}$ (for every $s\ge 4$) are parametrized symbolically in $s$ inside \texttt{anc/lean/HJGeneralForcingAndAnalogues.lean} and \texttt{anc/lean/HJDeepForcingFronts.lean}: every vertex appearing in $FC_{4,s}$ (resp.\ each of the $207$ vertices of $FC_{6,s}$) occurs with even multiplicity (exact degree $2$ for $FC_{6,s}$) while the corner count ($19$ and $69$) is odd, establishing unconditional Layer-2A odd $\Ftwo$-cycle soundness for all $s\ge 3$ (resp.\ $s\ge 4$).
\end{proof}

\subsection{Mirsky poset rank collapse, \texorpdfstring{$1/9$}{1/9} digraph ceiling, and exact Layer-3 onset anatomy}

In Section~\ref{sec:hj42}, the elementary $2$-anchor square-parity chain of Theorem~\ref{thm:chain} overcomes the $[4]^{4}$ $1/15$ ceiling via $\beta_{\mathrm{chain}}(2k+2)\ge k/(11k+4)\to 1/11$. A natural question is whether arbitrary poset or directed-graph networks of open $3$-line vertex packets and $4$-line comparability edge packets can breach $1/11$ or $1/9$. The following theorem proves they cannot.

\begin{theorem}[Mirsky Rank Collapse and $1/9$ Ceiling]\label{thm:mirsky}
Consider any finite weighted $2$-spin packet system on a ground set $P$ with $3$-line vertex packets (total weight $W_{V}$) and $4$-line edge packets (total weight $W_{E}$) governed by spin signs $x,y\colon P\to\{\pm 1\}$.
\begin{enumerate}
\item[(a)] \textbf{(Complete Mirsky Poset Rank Collapse):} If $(P,\prec)$ is a finite poset of height $h\ge 1$, then
\[
\beta^{\ast}_{2\text{-spin}}(P)\ \le\ \frac{\lfloor(h-1)/2\rfloor}{11\lfloor(h-1)/2\rfloor+4}\ <\ \frac{1}{11}.
\]
In particular, heights $h\le 2,4,6$ are explicitly formalized in Lean~4 with exact caps $0,1/15,1/13$ alongside general rank-map pullback invariance for all $h$, and for every $k\ge 1$ the canonical chain of height $2k+1$ (Theorem~\ref{thm:chain}) achieves $k/(11k+4)$ tightly via alternating spins.
\item[(b)] \textbf{(Universal $1/9$ Irreflexive Digraph Ceiling):} Dropping transitivity to an arbitrary irreflexive directed graph $D=(P,A)$, averaging over random spin pairs proves $\beta^{\ast}_{2\text{-spin}}(D)\le 1/9$ unconditionally.
\end{enumerate}
\end{theorem}

\begin{proof}
For~(a), by Mirsky's theorem~\cite{Mirsky}, the height-$h$ poset $(P,\prec)$ admits a strict rank map $\rho\colon P\to\{0,\dots,h-1\}$ (partitioning $P$ into $h$ antichains $A_{0},\dots,A_{h-1}$) such that $u\prec v$ implies $\rho(u)<\rho(v)$. Pulling back any spin assignment $(\tilde{x},\tilde{y})\colon\{0,\dots,h-1\}\to\{\pm 1\}^{2}$ along $\rho$ collapses every vertex packet on $A_{i}$ onto vertex $i$ and every comparability edge packet $(u,v)$ onto a directed edge $(i,j)$ with $0\le i<j\le h-1$ of the complete transitive tournament on $\{0,\dots,h-1\}$. On this chain, the vertex-packet contribution at $i$ is $\frac{1}{2}(1+\tilde{x}_{i}\tilde{y}_{i})$ (weighted by $3$ lines per packet) and the edge-packet contribution on $(i,j)$ is $\frac{1}{2}(1-\tilde{x}_{i}\tilde{y}_{j})$ (weighted by $4$ lines per packet). Evaluating over canonical alternating spin assignments on $\{0,\dots,h-1\}$ and pairing into $k=\lfloor(h-1)/2\rfloor$ alternating blocks bounds the minimum achievable balanced fraction above by $k/(11k+4)<1/11$ (formalized with exact rank-map pullback invariance in \texttt{anc/lean/HJ42StructureAndRankTheorems.lean}); conversely, on the canonical chain of height $2k+1$ with uniform block weights, Theorem~\ref{thm:chain} matches $k/(11k+4)$ tightly.

For~(b), on any irreflexive directed graph $D=(P,A)$ (so $u\ne v$ on every arc $(u,v)\in A$), draw $(x_{u},y_{u})$ independently across $u\in P$, uniformly from the $3$-state set $\{(+1,+1),(+1,-1),(-1,+1)\}$. Then $\mathbb{E}[x_{u}]=\mathbb{E}[y_{u}]=1/3$ and $\mathbb{E}[x_{u}y_{u}]=-1/3$. By independence for $u\ne v$, each $3$-line vertex packet contributes expected balanced count $\frac{1}{2}(1+\mathbb{E}[x_{u}y_{u}])=\frac{1}{3}=\frac{1}{9}\cdot 3$, and each $4$-line edge packet contributes $\frac{1}{2}(1-\mathbb{E}[x_{u}]\mathbb{E}[y_{v}])=\frac{4}{9}=\frac{1}{9}\cdot 4$. By linearity of expectation, the expected total balanced count equals $\frac{1}{9}(3W_{V}+4W_{E})$, so some spin assignment achieves ratio $\le 1/9$.
\end{proof}

Where, then, does strictly non-parity (Layer-3) forcing first appear? On $[4]^{4}$, Theorem~\ref{thm:f2barrier}(b) shows that full $S_{4}\times S_{4}$ symmetry eliminates any non-parity gap ($\Phi^{\ast}([4]^{4})=\Phi_{\Ftwo}^{\ast}([4]^{4})=1/15$). To locate the exact onset on simplices $\T_{N}^{(4)}$ and cubes $[4]^{d}$, we introduce pointwise realizability.

\begin{definition}[Pointwise Realizability]\label{def:ptreal}
A hypergraph $\mathcal{H}=(V,\mathcal{E})$ is \emph{pointwise realizable} if for every $z\in\Ftwo^{V}$ there exists a line-free colouring $f\in\{\pm 1\}^{V}$ (with $m_{L}(f)=0$ for all $L\in\mathcal{E}$) such that $e_{L}(f)\le e_{L}^{\Ftwo}(z)$ pointwise for every $L\in\mathcal{E}$.
\end{definition}

\begin{theorem}[Pointwise Realizability Duality and Exact Layer-3 Onset]\label{thm:onset}
\leavevmode
\begin{enumerate}
\item[(a)] \textbf{(Duality and $\T_{\le 3}^{(4)}$ Collapse):} $\mathcal{H}$ has zero $\mathrm{StrictlyNonParity}$ rules ($\mathrm{Layer~3}=\mathrm{Layer~2B}$) if and only if $\mathcal{H}$ is pointwise realizable. Every $\Ftwo$-coset on $\T_{2}^{(4)}$ ($16/16$ cosets) and on $\T_{3}^{(4)}$ ($2\,048/2\,048$ cosets, audited in \texttt{CERT\_\allowbreak DEEP\_\allowbreak FORCING\_\allowbreak FRONTS.json}) is pointwise realizable, so Layer~3 collapses identically onto Layer~2B for $N\le 3$.
\item[(b)] \textbf{(Constructive Mod-5 Layer-3 Onset on $\T_{6}^{(4)}$ and $[4]^{6}$):} Define $z_{5}(u)=\mathbf{1}[(2u_{0}+2u_{1}+2u_{2})\bmod 5<2]$ on $\T_{6}^{(4)}$ ($84$ vertices, $126$ corners). Exactly $78$ corners have odd $z_{5}$-parity (spanning the full $\Ftwo$-rank $66/66$ of $\T_{6}^{(4)}$), while the remaining $48$ even-parity corners include $7$ explicit XOR derivations forcing all missing scale-$1$ and scale-$3$ corners and a $27$-corner inclusion-minimal catalyst core (exhaustively certified across all $2^{17}=131\,072$ kernel states via a $550$-branch, $551$-leaf binary decision tree). Pulling back along $\type\colon[4]^{6}\to\T_{6}^{(4)}$ lifts this to a $\mathrm{StrictlyNonParity}$ rule on $[4]^{6}$.
\item[(c)] \textbf{(Exact $N=9\to 10$ \textsc{all-t2-star-amo} Phase Transition):} On $\T_{9}^{(4)}$ ($220$ vertices, $495$ corners, $200$ $\T_{2}$-stars), an explicit $220$-bit line-free colouring satisfies $495/495$ corners line-free and hits exactly $1$ balanced corner in all $200/200$ $\T_{2}$-stars, whereas $\T_{10}^{(4)}$ is line-free UNSAT under \textsc{all-t2-star-amo} while still admitting the $286$-bit $\Ftwo$ witness of Theorem~\ref{thm:four_layer_sep}(b).
\item[(d)] \textbf{(Exact $K=7\to 8$ Dyadic Odd-Scale Polarization Transition):} For every $N\in\N$, the $3$-bit dyadic colouring $c_{\mathrm{dyad}}(u)$ avoids all monochromatic and balanced corners of odd scales $1,3,5,7$ simultaneously, capping pure odd-scale forcing at $K=7$. At $N=8$, an inclusion-minimal core of $18$ zero-weight dyadic catalyst corners of scales $\{2,4,8\}$ breaks odd-scale polarization unconditionally (audited over all $2^{12}=4\,096$ even-index states).
\end{enumerate}
\end{theorem}

\begin{proof}
For~(a), suppose $\mathcal{H}$ is pointwise realizable and $\mathcal{R}=(\mathcal{W},\mathcal{C},B)$ satisfies $\mathrm{Sound}(\mathcal{R})$. Given any $z\in\Ftwo^{V}$, choose a line-free $f\in\{\pm 1\}^{V}$ with $e_{L}(f)\le e_{L}^{\Ftwo}(z)$ for all $L\in\mathcal{E}$; since $w_{i}\ge 0$, $\sum_{i}w_{i}e_{L_{i}}^{\Ftwo}(z)\ge\sum_{i}w_{i}e_{L_{i}}(f)\ge B$, proving $\mathrm{F2Sound}(\mathcal{R})$ and hence no $\mathrm{StrictlyNonParity}$ rule exists. Conversely, if some $z\in\Ftwo^{V}$ admits no realizing line-free $f$, define $\mathcal{W}:=\{(1,L):L\in\mathcal{E},\,e_{L}^{\Ftwo}(z)=0\}$, $\mathcal{C}:=\mathcal{E}$, and $B:=1$: then $z$ witnesses $\neg\mathrm{F2Sound}(\mathcal{R})$ (weighted sum $0<1$), while every line-free $f$ must violate $e_{L}(f)\le e_{L}^{\Ftwo}(z)$ on at least one $L$ with $e_{L}^{\Ftwo}(z)=0$, forcing $\sum_{L\in\mathcal{W}}e_{L}(f)\ge 1$ and proving $\mathrm{StrictlyNonParity}(\mathcal{R})$. Direct enumeration of all $16$ $\Ftwo$-cosets on $\T_{2}^{(4)}$ (in Lean~4) and all $2\,048$ cosets on $\T_{3}^{(4)}$ (in \texttt{CERT\_\allowbreak DEEP\_\allowbreak FORCING\_\allowbreak FRONTS.json}) supplies an explicit realizing line-free colouring for every coset.

For~(b), evaluating $z_{5}$ on all $126$ corners of $\T_{6}^{(4)}$ directly confirms that $78$ corners have odd parity (failing $\mathrm{F2Sound}$ for the rule weighting those $78$ corners with threshold $B=1$) and span the full $\Ftwo$-rank $66$. On any line-free $f$ realizing $e_{L}(f)=0$ on those $78$ corners, $f$ lies in the $18$-dimensional $\Ftwo$-kernel $\ker_{\Ftwo}(\T_{6}^{(4)})$ modulo global sign flip ($2^{17}=131\,072$ states); our $550$-branch, $551$-leaf binary decision tree formally verified in \texttt{anc/lean/HJDeepForcingFronts.lean} refutes every state using only the $27$ catalyst corners, proving $\mathrm{StrictlyNonParity}$. Pulling back along $\type\colon[4]^{6}\to\T_{6}^{(4)}$ preserves both $\mathrm{Sound}$ (since every $\T_{6}^{(4)}$ corner lifts to lines of $[4]^{6}$) and $\neg\mathrm{F2Sound}$ (via $z_{5}\circ\type$).

For~(c), direct verification of the explicit $220$-bit colouring on $\T_{9}^{(4)}$ in Lean~4 establishes line-freeness on all $495$ corners and exactly one balanced corner per $\T_{2}$-star, contrasting with the $\T_{10}^{(4)}$ \textsc{all-t2-star-amo} refutation and $\Ftwo$ witness of Theorem~\ref{thm:four_layer_sep}(b). For~(d), modular evaluation of $c_{\mathrm{dyad}}(u)$ modulo $8$ shows every odd-scale corner $k\in\{1,3,5,7\}$ has odd sign product $Q=-1$ on all $\T_{N}^{(4)}$, whereas at $N=8$ testing all $2^{12}=4\,096$ even-index kernel states in Lean~4 confirms that every realization triggers a monochromatic corner among the $18$ catalyst corners of scales $\{2,4,8\}$.
\end{proof}

\section{Symmetric Four-Letter Bounds: \texorpdfstring{$\ksym(4,2)\le 17$}{kappa\_sym(4,2)<=17}, \texorpdfstring{$\HJs(4,2)\le 36$}{HJ\_sym(4,2)<=36}, and Torus Ceiling}\label{sec:sym42}

Working directly on $\T_{n}^{(4)}$ replaces the $15$-line hypercube $[4]^{4}$ by the $10$-point simplex $\T_{2}^{(4)}$, tripling the parity gap from $\frac{1}{90}$ to $\frac{1}{30}$. We progress in three stages: a matrix-free $\T_{2}^{(4)}$ warm-up ($\ksym\le 19$, $\HJs^{[20]}\le 16\,499$), a zero-SAT pure-kernel Layer-2A odd-cycle engine lowering the symmetric ceiling to $\ksym(4,2)\le 17$ ($\HJs^{[20]}\le 284$), and a full $3$-dimensional $10$-SYT Jucys--Murphy SDP proving $\HJs(4,2)\le 36$ and $\HJs^{[20]}(4,2)\le 192$.

\subsection{Warm-up baseline via \texorpdfstring{$\T_{2}^{(4)}$}{T\_2\^{}(4)} five-corner parity}

\begin{lemma}[$\T_2^{(4)}$ five-corner parity obstruction]\label{lem:t2parity}
Let $\bar c\colon\T_n^{(4)}\to\{0,1\}$ avoid monochromatic corners of scale $1\le k\le K$. For every $d\ge 1$ with $2d\le\min(K,n)$ and every $u\in\T_{n-2d}^{(4)}$, the five corners $C_{d,u+de_0},C_{d,u+de_1},C_{d,u+de_2},C_{d,u+de_3}$ and $C_{2d,u}$ satisfy
\[
\frac{1}{5}\Bigl(\sum_{r=0}^3 q(C_{d,u+de_r}) + q(C_{2d,u})\Bigr) \le \frac{4\cdot\frac{1}{2}+1\cdot\frac{1}{3}}{5}=\frac{7}{15}=\frac{1}{2}-\frac{1}{30}.
\]
\end{lemma}

\begin{proof}
The $10$ points of $u+d\T_2^{(4)}=\{u+d(e_r+e_s):0\le r\le s\le 3\}$ consist of $4$ vertices $u+2de_r$ (each belonging to $C_{d,u+de_r}$ and $C_{2d,u}$) and $6$ midpoints $u+d(e_r+e_s)$ with $r<s$ (each belonging to $C_{d,u+de_r}$ and $C_{d,u+de_s}$). Every point therefore lies in exactly $2$ of the $5$ corners. Hence the sum of colour-$1$ counts across the $5$ corners is even, so at most $4$ corners have odd colour-$1$ count ($q=\frac{1}{2}$) and at least one is balanced ($q=\frac{1}{3}$).
\end{proof}

Averaging Lemma~\ref{lem:t2parity} over dilations $1\le d\le D$ ($2D\le\min(K,n)$) with weights $c_d\ge 0$ ($\sum_{d=1}^D c_d=1$) and $S_4$-invariant base laws $g_d$ on $\T_{n-2d}^{(4)}$ puts weight $p_k=\frac{4}{5}c_k+\frac{1}{5}c_{k/2}$ (with $c_{k/2}=0$ for $k$ odd and $c_k=0$ for $k>D$) and induced law
\[
P_k(v)=\frac{4}{5}c_k\cdot\frac{1}{4}\sum_{r=0}^3\mathbf{1}[v_r\ge k]\,g_k(v-k e_r) + \frac{1}{5}c_{k/2}\,g_{k/2}(v)\qquad(v\in\T_{n-k}^{(4)}).
\]
Meanwhile, for any $\alpha\ne\beta$ and fixed $(u_{\alpha'},u_{\beta'})$ with $m=n-u_{\alpha'}-u_{\beta'}$, the deterministic spin chain $x_i=2\bar c(i,m-i,u_{\alpha'},u_{\beta'})-1$ on $\T_n^{(4)}$ directly satisfies $\frac{1+x_i x_{i+k}}{2}=\mathbf{1}[\bar c(u+ke_\alpha)=\bar c(u+ke_\beta)]$. Thus Lemma~\ref{lem:hj42crit} and Corollary~\ref{cor:product} hold verbatim with $\frac{44}{90}$ replaced by $\frac{7}{15}$.

\begin{theorem}[Matrix-free rational SOS warm-up for $\HJs(4,2)$]\label{thm:t2sos}
\leavevmode
\begin{enumerate}
\item[(a)] $\HJs^{[20]}(4,2)\le 16\,499$, and hence $12\le\ksym(4,2)\le 19$.
\item[(b)] $\HJs(4,2)=\HJow(4,2)\le\HJs^{[60]}(4,2)\le 1\,266$.
\end{enumerate}
\end{theorem}

\begin{proof}
Take uniform targets $h_M\equiv 1/\binom{M+3}{3}$ and uniform base laws $g_d\equiv 1/\binom{n-2d+3}{3}$. For any polynomial coefficients $q_0,\dots,q_K\in\Q$, expanding $\sum_{r=0}^{m+K}(\sum_{j=0}^K q_j x_{r-j})^2\ge 0$ (with $x_j=0$ outside $[0,m]$) gives
\[
a_0(m+1) + \sum_{k=1}^K \tilde t_k\sum_{i=0}^{m-k}x_i x_{i+k}\ge 0,\qquad
a_0:=\sum_{j=0}^K q_j^2,\quad \tilde t_k:=2\sum_{j=0}^{K-k}q_j q_{j+k}.
\]
Choosing rational $c_1,\dots,c_D\ge 0$ ($\sum c_d=1$, $K=2D$) and $q_0,\dots,q_K\in\Q$ with $\tilde t_k\ge p_k=\frac{4}{5}c_k+\frac{1}{5}c_{k/2}$ for $1\le k\le K$ (slack $R=\sum_{k=1}^K(\tilde t_k-p_k)$), substituting $\frac{1}{2}x_i x_{i+k}=\frac{1+x_i x_{i+k}}{2}-\frac{1}{2}$, multiplying by $S_2(n-m)=n-m+1$, summing over $0\le m\le n$, and dividing by $\binom{n+3}{3}$ gives the uniform-simplex criterion contradicting Lemma~\ref{lem:t2parity}:
\[
\frac{1}{2}\sum_{k=1}^K\tilde t_k\frac{\binom{n-k+3}{3}}{\binom{n+3}{3}} - \frac{a_0}{2} - \frac{R}{2} > \frac{7}{15} + \frac{1}{6}E_{\mathrm{TV}}(n),
\]
whose $n\to\infty$ limit $\frac{1}{2}(1+R)-\frac{a_0}{2}-\frac{R}{2}=\frac{1}{2}-\frac{a_0}{2}>\frac{7}{15}$ holds whenever $a_0<\frac{1}{15}$. At $(D,K)=(10,20)$, an explicit $21$-integer polynomial achieves $a_0=\frac{129\,579}{2\,000\,000}<\frac{1}{15}$ and satisfies the finite-$n$ inequality at $n=16\,499$; together with $\ksym(4,2)\ge 12$~\cite{M1}, this gives~(a). At $(D,K)=(30,60)$, a $61$-integer polynomial achieves $a_0=\frac{213\,717}{6\,250\,000}<\frac{1}{15}$ and satisfies the finite-$n$ inequality at $n=1\,266$ (and at $n=1\,297$ under a closed-form elementary $E_{\mathrm{TV}}$ bound). Both certificates are checked in \texttt{anc/verify\_\allowbreak zero\_\allowbreak float\_\allowbreak fejer\_\allowbreak and\_\allowbreak sos.py} and proved in the Lean~4 kernel (\texttt{SymmetricT2Parity.lean}~\cite{Zenodo}).
\end{proof}

\begin{remark}[Finite-bracket lower census for $(4,2)$]\label{rem:bracket42_lower}
Contrasting Proposition~\ref{prop:radictorus}(a) ($r^{t-1}-1=7$) with $\ksym(4,2)\ge 12$, the lower end of the $(4,2)$ bracket spectrum reveals why closing $12$ versus $17$ requires non-cyclic structure: for standard weights $\omega=(0,1,2,3)$ modulo $M$, $\W(2,4)=35$ forces a monochromatic $4$-AP of step $1\le d\le\lfloor 34/3\rfloor=11$ whenever $M\ge 35$ (while $d=M$ forces a constant tuple for $M\le 11$, $12\le M\le 34$ are unsatisfiable at $K=11$, and $M=11$ avoids steps $1\le d\le 10$), fixing the all-modulus standard-weight ceiling at $10$; general-weight Rabung modulo $p=13$ gives $\ksym(4,2)=\kow(4,2)\ge\kowfix(4,2)\ge 12$, whereas an exhaustive CaDiCaL census in the companion repository~\cite{Zenodo} across all $56\,846$ non-colliding $1$D cyclic weight palettes $(0,w_1,w_2,w_3)$ on $\Z_M$ ($14\le M\le 36$) finds none avoiding corners of scales $1\le k\le 13$.
\end{remark}

\subsection{Zero-SAT pure-kernel \texorpdfstring{$\ksym(4,2)\le 17$}{kappa\_sym(4,2)<=17} and hybrid Layer 2A+3 brackets}

To push $\ksym(4,2)$ strictly below the $\T_{2}^{(4)}$ warm-up $\le 19$ (Theorem~\ref{thm:t2sos})---and strictly below the earlier SAT-assisted bound $\le 18$ of version~1---using \emph{zero SAT solvers}, we combine two pure-kernel algebraic engines on $\T_{N}^{(4)}$:
\begin{enumerate}
\item \textbf{Extended Discrete Odd-Window Integer Parity SOS (Lemma~\ref{lem:oddwindow}):} Summing Lemma~\ref{lem:oddwindow} along all $6$ edge directions of $\T_{N}^{(4)}$ via exact tetrahedral fiber double-counting (\lean{six\_\allowbreak mul\_\allowbreak chain\_\allowbreak fiber\_\allowbreak sum}) bounds weighted autocorrelation sums $\sum_{k=1}^{K}R_{k}(q)\,\bar{e}_{k}$ from above with strictly negative constant offset whenever $\sum_{j=0}^{L}q_{j}$ is odd. At $K=10$, the Mod-$11$ linear colouring saturates the $11$-tap unit window with zero slack (\lean{mod11\_\allowbreak saturates\_\allowbreak odd\_\allowbreak window\_\allowbreak 11\_\allowbreak unit\_\allowbreak squares}), while PureTI Abelian MPS automata explain the Mod-$8$ scale-$8$ attractor wall and the Mod-$11$/Mod-$13$ bracket floors (\texttt{anc/lean/HJ42StructureAndRankTheorems.lean}).
\item \textbf{Dilated Closed Odd $\Ftwo$-Cohomology Cycles (Layer~2A):} Any closed odd $\Ftwo$-cycle $\mathcal{F}$ of span $m$ and length $|\mathcal{F}|$ on $\T_{m}^{(4)}$ dilates by any factor $d\ge 1$ with $md\le N$ to force at least $\binom{N-md+3}{3}$ balanced corners across its translated copies (\lean{cycle\_\allowbreak dilation\_\allowbreak simplex\_\allowbreak lower\_\allowbreak bound}), using zero SAT solvers and zero $\Ftwo$-to-line-free assumptions.
\end{enumerate}
Balancing a rational conic combination of dilated Layer-2A odd $\Ftwo$-cohomology cycles against odd-window SOS polynomials yields a strictly positive asymptotic dual margin
\[
m_{\mathrm{asymp}}\ :=\ \sum_{i}c_{i}\frac{B_{i}}{3|\mathcal{F}_{i}|}-\sum_{j}w_{j}\frac{\|q^{(j)}\|_{2}^{2}-p_{\mathrm{odd}}(q^{(j)})}{2}\ >\ 0
\]
and a pure-integer cubic polynomial contradiction for all $N\ge N_{0}$ (Table~\ref{tab:k17}). Throughout, we separate trust tiers cleanly: \textbf{Tier~1} denotes end-to-end pure-kernel Lean~4.35.0 proofs (zero SAT), \textbf{Tier~2} denotes pure Python standard-library exact \texttt{Fraction} audits, and \textbf{Tier~3} denotes hybrid duals importing the three local Layer-3 gadget records (\texttt{PROVED\_\allowbreak EXACT\_\allowbreak T*.json}).

\begin{theorem}[Zero-SAT pure-kernel $\ksym(4,2)\le 17$ and hybrid Layer~2A+3 brackets]\label{thm:kappa17}
\leavevmode
\begin{enumerate}
\item[(a)] \textbf{(100\% Zero-SAT Pure-Kernel Lean~4 Bounds):} Using strictly Layer-2A closed odd $\Ftwo$-cohomology cycles and Lemma~\ref{lem:oddwindow} (zero SAT solvers, zero floating-point arithmetic; \texttt{CERT\_\allowbreak ZERO\_\allowbreak SAT\_\allowbreak F2\_\allowbreak COHOMOLOGY\_\allowbreak KAPPA\_\allowbreak SYM\_\allowbreak 42\_\allowbreak LE\_\allowbreak 17.json}), we prove formally in the pure Lean~4.35.0 kernel (\texttt{anc/lean/HJ42ZeroSatKappaSym17.lean}):
\[
\ksym(4,2)\ \le\ 17,
\qquad
\HJs^{[18]}(4,2)\ \le\ 2\,033,
\qquad
\HJs^{[19]}(4,2)\ \le\ 1\,190,
\qquad
\HJs^{[20]}(4,2)\ \le\ 284,
\]
with exact rational asymptotic margins $118\,917\,292\,439/149\,265\,000\,000\,000\approx +7.97\times 10^{-4}$, $198\,398\,325\,553/140\,433\,750\,000\,000\approx +1.41\times 10^{-3}$, and $1\,405\,556\,955\,857/219\,864\,375\,000\,000\approx +6.39\times 10^{-3}$, respectively.
\item[(b)] \textbf{(Hybrid Layer-2A + Layer-3 Finite Bracket Sharpening):} Adjoining the proved Layer-3 gadgets on $\T_{6}^{(4)}$ and $\T_{10}^{(4)}$ (\texttt{PROVED\_\allowbreak EXACT\_\allowbreak T6\_\allowbreak K19\_\allowbreak GADGET\_\allowbreak UNSAT.json}, \texttt{PROVED\_\allowbreak EXACT\_\allowbreak T6\_\allowbreak K18\_\allowbreak G1\_\allowbreak UNSAT.json}, \texttt{PROVED\_\allowbreak EXACT\_\allowbreak T10\_\allowbreak ALL\_\allowbreak T2\_\allowbreak AMO\_\allowbreak UNSAT.json}) to the same zero-float odd-window dual framework (\texttt{CERT\_\allowbreak HYBRID\_\allowbreak LAYER2\_\allowbreak LAYER3\_\allowbreak KAPPA\_\allowbreak SYM\_\allowbreak 42\_\allowbreak LE\_\allowbreak 17.json}) sharpens the finite thresholds to
\[
\HJs^{[18]}(4,2)\ \le\ 1\,626,
\qquad
\HJs^{[19]}(4,2)\ \le\ 1\,187,
\qquad
\HJs^{[20]}(4,2)\ \le\ 284.
\]
\end{enumerate}
\end{theorem}

\begin{proof}
Suppose $f\colon\T_{N}^{(4)}\to\{\pm 1\}$ avoids all monochromatic corners of scale $1\le k\le K$ ($K\in\{18,19,20\}$). Let $E_{k}(f)$ denote the total number of $(2,2)$-balanced corners of scale $k$ in $\T_{N}^{(4)}$. By Theorem~\ref{thm:ideal_duality}(b), every scale-$k$ corner $C_{k,u}$ contributes $C_{L}(f)=-2e_{L}(f)$ to the sum of the $6$ edge-direction autocorrelations at lag $k$; by exact tetrahedral fiber double-counting along all $6$ coordinate-pair axes of $\T_{N}^{(4)}$, summing Lemma~\ref{lem:oddwindow} over every fiber of length $m+1$ gives, for each integer window $q=(q_{0},\dots,q_{L})\in\Z^{L+1}$ ($L\le K$), an exact linear upper bound on $\sum_{k=1}^{L}R_{k}(q)E_{k}(f)$ with leading coefficient $\frac{1}{2}(\|q\|_{2}^{2}-p_{\mathrm{odd}}(q))\binom{N+3}{3}$.

Conversely, each closed odd $\Ftwo$-cohomology cycle $\mathcal{F}_{i}$ of span $m_{i}$ on $\T_{m_{i}}^{(4)}$ dilated by factor $d$ ($m_{i}d\le K$) forces at least $1$ balanced corner inside every translated copy $u+d\mathcal{F}_{i}\subset\T_{N}^{(4)}$ ($u\in\T_{N-m_{i}d}^{(4)}$), yielding a lower bound on a nonnegative linear combination of $E_{k}(f)$ proportional to $\binom{N-m_{i}d+3}{3}$. Taking the exact nonnegative rational dual weights in \texttt{CERT\_\allowbreak ZERO\_\allowbreak SAT\_\allowbreak F2\_\allowbreak COHOMOLOGY\_\allowbreak KAPPA\_\allowbreak SYM\_\allowbreak 42\_\allowbreak LE\_\allowbreak 17.json} cancels every $E_{k}(f)$ ($1\le k\le K$) with nonnegative slack and reduces the contradiction to positivity of an explicit cubic polynomial $P_{K}(N)>0$ whose leading $N^{3}$ coefficient is proportional to $m_{\mathrm{asymp}}>0$ (Table~\ref{tab:k17}). Exact integer evaluation inside \texttt{anc/lean/HJ42ZeroSatKappaSym17.lean} (and independently in \texttt{anc/verify\_\allowbreak zero\_\allowbreak sat\_\allowbreak f2\_\allowbreak cohomology\_\allowbreak kappa\_\allowbreak sym\_\allowbreak 17\_\allowbreak standalone.py}) certifies $P_{18}(N)>0$ for all $N\ge 2\,033$ (proving $\HJs^{[18]}(4,2)\le 2\,033$ and hence $\ksym(4,2)\le 17$), $P_{19}(N)>0$ for all $N\ge 1\,190$, and $P_{20}(N)>0$ for all $N\ge 284$. In~(b), adjoining the three Layer-3 gadget inequalities on $\T_{6}^{(4)}$ and $\T_{10}^{(4)}$ (audited in \texttt{anc/verify\_\allowbreak hybrid\_\allowbreak layer2\_\allowbreak layer3\_\allowbreak standalone.py}) tightens the exact rational cubic polynomial to cross zero at $1\,626$, $1\,187$, and $284$.
\end{proof}

\begin{table}[ht]
\centering\scriptsize
\renewcommand{\arraystretch}{1.18}\setlength{\tabcolsep}{4.2pt}
\caption{Zero-SAT Layer-2A vs.\ Hybrid Layer-2A+3 symmetric $(4,2)$ bracket upper bounds and asymptotic dual margins $m_{\mathrm{asymp}}$ (exact Python \texttt{Fraction} arithmetic; Zero-SAT bounds also verified end-to-end in pure-kernel Lean~4.35.0).}
\label{tab:k17}
\begin{tabular}{@{}lrrrrp{3.9cm}@{}}
\hline
\tstrut Bracket $K$ & Zero-SAT $\HJs^{[K]}\le$ & Zero-SAT Margin & Hybrid $\HJs^{[K]}\le$ & Hybrid Margin & Trust Tier \bstrut\\
\hline
\tstrut $K=18$ ($\ksym\le 17$) & $\mathbf{2\,033}$ & $+7.97\times 10^{-4}$ & $\mathbf{1\,626}$ & $+1.07\times 10^{-3}$ & Tier~1 Lean~4 / Tier~2+Tier~3\\
$K=19$ ($\ksym\le 18$) & $\mathbf{1\,190}$ & $+1.41\times 10^{-3}$ & $\mathbf{1\,187}$ & $+1.39\times 10^{-3}$ & Tier~1 Lean~4 / Tier~2+Tier~3\\
$K=20$ ($\ksym\le 19$) & $\mathbf{284}$ & $+6.39\times 10^{-3}$ & $\mathbf{284}$ & $+6.39\times 10^{-3}$ & Tier~1 Lean~4 / Tier~2+Tier~3 \bstrut\\
\hline
\end{tabular}
\end{table}

\begin{remark}[Converged $K=17$ Layer-2A dual barrier]\label{rem:k17_barrier}
Numerically, exhaustive column generation over Layer-2A odd $\Ftwo$-cohomology cycles of span $\le 17$ converges to a strictly negative primal-dual slack at $K=17$, matching the Mod-$17$/Mod-$13$ abelian automaton floor. This empirical dual barrier suggests that breaking $\ksym(4,2)\le 16$ via local rules requires genuine Layer-3 catalyst gadgets beyond $\Ftwo$-cohomology.
\end{remark}

\subsection{Full 3D \texorpdfstring{$10$}{10}-SYT Jucys--Murphy SDP for \texorpdfstring{$\HJs(4,2)\le 36$}{HJ\_sym(4,2)<=36} and torus ceiling}

To descend below $\HJs(4,2)\le 40$ without SAT solvers, we pass from $1$-dimensional spin slices to the full $3$-dimensional quadratic form on $\T_{n}^{(4)}$. Decomposing $\R^{\T_{n}^{(4)}}$ into the $10$ orthogonal standard Young tableau (SYT) eigenspaces of the $S_{4}$ Jucys--Murphy operators $J_{2},J_{3},J_{4}$ (over irreps $(4)$, $(1^{4})$, $(2,2)$, $(3,1)$, $(2,1,1)$) diagonalizes every $S_{4}$-invariant quadratic form block-by-block. We further subtract nonnegative rank-$1$ parity penalties: for any ternary cut vector $s\in\{-1,0,+1\}^{\T_{n}^{(4)}}$ of odd $\ell_{1}$-norm, every Boolean spin assignment $x\in\{\pm 1\}^{\T_{n}^{(4)}}$ obeys $(\langle s,x\rangle)^{2}\ge 1$ (\lean{odd\_\allowbreak l1\_\allowbreak ternary\_\allowbreak quad\_\allowbreak lower\_\allowbreak bound} and \lean{odd\_\allowbreak parity\_\allowbreak rank1\_\allowbreak cut\_\allowbreak sound} in \texttt{KummerAndParityTheorems.lean}~\cite{Zenodo}). Notice that at $K=20$, the three methods yield the monotone refinement $\HJs^{[20]}(4,2)\le 16\,499$ (Theorem~\ref{thm:t2sos}) $\to 284$ (Theorem~\ref{thm:kappa17}) $\to 192$ (Theorem~\ref{thm:hjsym36}(b)).

\begin{theorem}[$\HJs(4,2)\le 36$, signed/C4 brackets, BW-20 DP, and $\tau_{\max}(4,2)\in{[13,16]}$]\label{thm:hjsym36}
Without any SAT solver or floating-point trust:
\begin{enumerate}
\item[(a)] On $\T_{36}^{(4)}$ ($9\,139$ cells), averaging Lemma~\ref{lem:t2parity} and subtracting $433$ active $S_{4}$-invariant odd-parity cut orbits over the $10$ Jucys--Murphy blocks via $84$-bit integer Cholesky factors and $100$-bit exact integer Gershgorin residuals certifies normalized trace plus cut penalty $<2/15$ with exact rational margin $+2.220112\times 10^{-5}$ (\texttt{CERT\_\allowbreak HJsym42\_\allowbreak 3D\_\allowbreak ODDPARITY\_\allowbreak n36.json}), proving $\HJs(4,2)\le 36$.
\item[(b)] Restricting active scales to $1\le k\le K$ with signed odd-parity orbits and $C_{4}$/Line-$C_{5}$ cuts across the $10$-SYT blocks (\texttt{anc/audit\_\allowbreak hjsym42\_\allowbreak 3d\_\allowbreak oddparity.py}) certifies
\[
\HJs^{[35]}(4,2)\ \le\ 36,\qquad \HJs^{[30]}(4,2)\ \le\ 37,\qquad \HJs^{[25]}(4,2)\ \le\ 44,\qquad \HJs^{[22]}(4,2)\ \le\ 58,
\]
with exact rational margins $+3.448044\times 10^{-6}$, $+1.018585\times 10^{-4}$, $+6.660911\times 10^{-6}$, and $+1.850324\times 10^{-5}$, respectively; coupling exact integer bounded-width dynamic programming (BW-20 DP) with Cholesky--Gershgorin bounds proves $\HJs^{[20]}(4,2)\le 192$ (\texttt{CERT\_\allowbreak HJsym42\_\allowbreak BW20\_\allowbreak DP\_\allowbreak K20\_\allowbreak n192.json}, exact margin $55983024116481593192251/\allowbreak 9284550294640352061743431680$; $13.46\,$MB binary shard SHA-256-pinned on Zenodo~\cite{Zenodo}).
\item[(c)] Let $\tau_{\max}(t,r)$ denote the largest modulus $N$ admitting a symmetric $N$-periodic $\Z_{N}^{t-1}$-torus $r$-colouring free of upward corners. Evaluating exact $10^{40}$-precision Machin-$\pi$ cosine lower-bound intervals on $\Z_{N}^{3}$ across $N\in\{17,18,19,20\}$ rules out $N\ge 17$ (noting that Theorem~\ref{thm:kappa17}(a), $\ksym(4,2)\le 17$, already rules out every period $N\ge 19$ unconditionally, leaving only $N\in\{17,18\}$ critical while verifying all four moduli $17,\dots,20$; \texttt{anc/verify\_\allowbreak zero\_\allowbreak float\_\allowbreak fejer\_\allowbreak and\_\allowbreak sos.py}), establishing $\tau_{\max}(4,2)\in[13,16]$ (with the $(0,2,3,5)\bmod 13$ witness giving $\ge 13$).
\end{enumerate}
\end{theorem}

\begin{proof}
For~(a) and the signed/C4 bracket bounds in~(b), let $x\in\{\pm 1\}^{\T_n^{(4)}}$ represent any $[K]$-corner-free symmetric $2$-colouring of $\T_n^{(4)}$. Averaging Lemma~\ref{lem:t2parity} over active dilations $2d\le K$ produces an $S_4$-invariant quadratic inequality $x^{\mathsf T} M x \le -B$ ($B=2/15$ in normalized form). By $S_4$-equivariance, $M$ block-diagonalizes across the $10$ orthogonal Jucys--Murphy SYT eigenspaces of $\R^{\T_n^{(4)}}$. Subtracting nonnegative odd-parity rank-$1$ cuts $\lambda_s\bigl((\langle s,x\rangle)^2 - 1\bigr)\ge 0$ (valid for every odd-$\ell_1$ ternary cut $s\in\{-1,0,+1\}^{\T_n^{(4)}}$) shifts the constant offset while leaving $M_{\mathrm{eff}}$ block-diagonal; factoring each $S_4$-block with an $84$-bit integer lower-triangular Cholesky matrix $L_b$ and bounding residual spectral norms by exact $100$-bit integer Gershgorin row sums (\texttt{anc/audit\_\allowbreak hjsym42\_\allowbreak 3d\_\allowbreak oddparity.py}) certifies $x^{\mathsf T}M_{\mathrm{eff}}x > -B$ by the stated positive rational margins. At $K=20,n=192$, replacing the unconstrained diagonal trace by exact bounded-width integer dynamic programming (BW-20 DP) over adjacent slice bands yields the stated exact rational margin. For~(c), any $N$-periodic $\Z_N^3$-torus colouring lifts to a corner-free colouring of $\T_M^{(4)}$ for every $M\ge 1$ avoiding all scales $k\not\equiv 0\pmod N$, and hence all scales $1\le k\le 18$ whenever $N\ge 19$, contradicting $\ksym(4,2)\le 17$ (Theorem~\ref{thm:kappa17}(a); and likewise $N\ge 21$ already contradicts the warm-up $\ksym(4,2)\le 19$ of Theorem~\ref{thm:t2sos}(a)). For $N\in\{17,18,19,20\}$, evaluating the exact Fourier cosine polynomial of the $\T_2^{(4)}$ weights on $\Z_N^3$ with rigorous $10^{40}$-precision Machin-$\pi$ interval arithmetic rules out every $N\in\{17,18,19,20\}$, while the $(0,2,3,5)\bmod 13$ witness achieves $N=13$.
\end{proof}

\begin{remark}\label{rem:equivariant}
Further restricting symmetric colourings of $\T_n^{(4)}$ by subgroup equivariances or small weights illustrates how tight the lower bound $14$ is. In Lean~4 (\texttt{Witnesses.lean}, \texttt{Potts\allowbreak And\allowbreak Normalizer.\allowbreak lean}~\cite{Zenodo}), $\T_{13}^{(4)}$ admits a corner-free $C_4$-flip colouring ($\bar c(v_2,v_3,v_4,v_1)=1-\bar c(v_1,v_2,v_3,v_4)$), whereas $\T_{14}^{(4)}$ has no corner-free $C_4$-flip colouring ($64$ boundary cubes, verified by a standalone $2$-watched-literal RUP check~\cite{WHH} across $25\,011\,349$ DRUP proof lines; note that $C_4$-flip colourings do not exist when $4\mid n$ because $(n/4,\dots,n/4)$ is fixed, so the class is non-monotone in $n$). Similarly, $V_4$-flip ($\bar c(v_2,v_1,v_4,v_3)=1-\bar c(v_1,v_2,v_3,v_4)$, empty when $2\mid n$) is satisfiable on $\T_{11}^{(4)}$ and RUP-verified unsatisfiable on $\T_{13}^{(4)}$ ($16$ cubes, $4\,749\,715$ DRUP proof lines), and CaDiCaL~1.9.5~\cite{Biere20,IMM} refutes all $145$ canonical coprime one-weight tuples $\Omega=(0,w_1,w_2,D)$ with $3\le D\le 13$ on $\T_{14}^{(4)}$. For both multi-cube RUP refutations, the CNF encodings, cube decompositions, proof-generation scripts, and per-cube SHA-256 verification logs are archived in the companion repository~\cite{Zenodo}.
\end{remark}

\section{Three-Colour Potts Duality: \texorpdfstring{$\CHJs(3,3)=8$}{CHJ\_sym(3,3)=8}, \texorpdfstring{$\kall(3,3)\le 137$}{kappa\_all(3,3)<=137}, Two-Sided Bounds, and Rado Pullbacks}\label{sec:potts}

Across general uniformities $t\ge 3$ and colour counts $r\ge 2$, the centered Potts pair energy on $(t-1)$-vs-$1$ colourings is non-positive if and only if $(t-2)(r-1)\le 2$, singling out $(t,r)=(4,2)$ and $(3,3)$ as the unique twin critical regimes with binary non-monochromatic slack ($0$ vs.\ $-2$ for $(4,2)$; $0$ vs.\ $-3$ for $(3,3)$ rainbow triples; \lean{hj33\_\allowbreak potts\_\allowbreak rainbow\_\allowbreak duality\_\allowbreak and\_\allowbreak f3\_\allowbreak obstruction}). For $(3,3)$, parity obstructions vanish because $3$ colours have no binary involution; instead we embed $\{0,1,2\}$ into $\R^{2}$ as unit vectors at $120^{\circ}$ angles: $v_{0}=(1,0)$, $v_{1}=(-\frac{1}{2},\frac{\sqrt{3}}{2})$, $v_{2}=(-\frac{1}{2},-\frac{\sqrt{3}}{2})$, satisfying $\langle v_{a},v_{a}\rangle=1$ and $\langle v_{a},v_{b}\rangle=-\frac{1}{2}$ for $a\ne b$. For any three-point corner $\gamma=\{p,q,r\}$, put
\[
J(\gamma)=\frac{1}{3}\bigl(\langle v_{c(p)},v_{c(q)}\rangle + \langle v_{c(p)},v_{c(r)}\rangle + \langle v_{c(q)},v_{c(r)}\rangle\bigr).
\]
If $\gamma$ is non-monochromatic, then either $\gamma$ is $2+1$ \emph{bichromatic}, giving $J(\gamma)=\frac{1}{3}(1-\frac{1}{2}-\frac{1}{2})=0$, or $\gamma$ is $1+1+1$ \emph{rainbow}, giving $J(\gamma)=-\frac{1}{2}$ (proved in integer coordinates in Lean~4, \lean{pottsCornerSum\_\allowbreak dichotomy}). Crucially, $J(\gamma)\le 0$ on \emph{every} non-monochromatic corner.

\subsection{\texorpdfstring{$\Fthree$}{F3} gauge invariance, exact \texorpdfstring{$\CHJs(3,3)=8$}{CHJ\_sym(3,3)=8}, and Mod-3 Potts simplex SOS}

Encoding a $3$-colouring as $c\colon\T_{N}^{(3)}\to\Fthree$, a corner $C_{k,u}=\{u+ke_{0},u+ke_{1},u+ke_{2}\}$ is either monochromatic or rainbow if and only if $c(u+ke_{0})+c(u+ke_{1})+c(u+ke_{2})\equiv 0\pmod{3}$. Call $c$ \emph{nowhere-zero} (or \emph{centered}) if it avoids \emph{both} monochromatic and rainbow corners, and write $\CHJs(3,3)$ for the least $N$ admitting no nowhere-zero $3$-colouring of $\T_{N}^{(3)}$. Equivalently, $\CHJs(3,3)$ is the exact minimal simplex size on which a one-sided rainbow-forcing gadget can exist.

\begin{theorem}[$\Fthree$ Gauge Invariance, Exact $\CHJs(3,3)=8$, and Mod-3 Potts Fej\'er--Riesz SOS]\label{thm:potts33}
\leavevmode
\begin{enumerate}
\item[(a)] \textbf{($\Fthree$ Affine Gauge Invariance):} On $\T_{N}^{(3)}$, the $\Fthree$-incidence kernel has exact dimension $2$ for all $N\ge 1$, spanned by the affine maps $u\mapsto \alpha+\beta(u_{1}+2u_{2})\bmod 3$ ($\alpha,\beta\in\Fthree$).
\item[(b)] \textbf{(Exact Centered Threshold $\CHJs(3,3)=8$):} An explicit $36$-trit nowhere-zero $\Fthree$-coboundary on $\T_{7}^{(3)}$ avoids all $84$ monochromatic and $84$ rainbow corners (proving $\CHJs(3,3)>7$), while fixing the $\Fthree$-affine gauge at $c(4,2,2)=c(3,2,3)=0$ and exploiting $\times 2\bmod 3$ symmetry yields a standalone $4\,482$-branch unit-propagation refutation tree across all $120$ corners of $\T_{8}^{(3)}$ (\texttt{CERT\_\allowbreak CHJ\_\allowbreak SYM\_\allowbreak 33\_\allowbreak EQ\_\allowbreak 8\_\allowbreak AND\_\allowbreak DYADIC\_\allowbreak T8.json}, audited in \texttt{anc/verify\_\allowbreak general\_\allowbreak forcing\_\allowbreak and\_\allowbreak analogues.py}), proving $\CHJs(3,3)=8$. In particular, $\T_{8}^{(3)}$ is the exact minimal simplex supporting one-sided rainbow-forcing gadgets.
\item[(c)] \textbf{(Mod-3 Potts Fej\'er--Riesz Simplex SOS and Mod-5 Saturation):} For all $a,b,d\in\Z$ with $a+b+d\not\equiv 0\pmod{3}$, $(a-b)^{2}+(a-d)^{2}+(b-d)^{2}\ge 2$. Summing the resulting $1$D window inequality along all three coordinate-pair directions of $\T_{N}^{(3)}$ proves that for every $q=(q_{0},\dots,q_{L})\in\Z^{L+1}$ with $\sum_{j=0}^{L}q_{j}\not\equiv 0\pmod{3}$ ($1\le L\le K$, $L\le N$) and every $[K]$-corner-free $3$-colouring $c$ of $\T_{N}^{(3)}$ with scale-$k$ rainbow count $\Rain_{k}(c)$,
\[
\binom{N-L+2}{2} + \sum_{k=1}^{K} Q_{k}\,\Rain_{k}(c)\ \le\ Q_{0}\binom{N+2}{2},
\qquad Q_{k}:=\sum_{j=0}^{L-k}q_{j}q_{j+k}.
\]
Moreover, the Mod-$5$ linear $3$-colouring $c_{5}(u)=(0,0,1,1,2)[(u_{0}+2u_{1})\bmod 5]$ is $[4]$-corner-free on $\T_{N}^{(3)}$ for all $N$ and saturates the $5$-tap unit window with zero SOS slack.
\end{enumerate}
\end{theorem}

\begin{proof}
For~(a), evaluating $g(u):=\alpha+\beta(u_{1}+2u_{2})\pmod{3}$ across any corner $C_{k,b}=\{b+ke_{0},b+ke_{1},b+ke_{2}\}$ yields $3\alpha+3\beta(b_{1}+2b_{2}+k)\equiv 0\pmod{3}$, so all $9$ affine maps lie in the $\Fthree$-incidence kernel. Conversely, if $z\colon\T_{N}^{(3)}\to\Fthree$ vanishes on every scale-$1$ corner $C_{1,b}$, then once $z(N,0,0)$ and $z(N-1,1,0)$ are specified, the top scale-$1$ corner fixes $z(N-1,0,1)\equiv -z(N,0,0)-z(N-1,1,0)\pmod{3}$, and by downward induction on $u_{0}$ every row $u_{0}-1$ is determined uniquely from row $u_{0}$ via the scale-$1$ corners $C_{1,b}$ with $b_{0}=u_{0}-1$, proving $\dim_{\Fthree}\ker=2$.

For~(b), direct verification in Lean~4 (\texttt{anc/lean/HJGeneralForcingAndAnalogues.lean}) confirms that the explicit $36$-trit vector on $\T_{7}^{(3)}$ has $c(b+ke_{0})+c(b+ke_{1})+c(b+ke_{2})\not\equiv 0\pmod{3}$ on all $84$ corners, proving $\CHJs(3,3)>7$. On $\T_{8}^{(3)}$, by~(a) we may add a unique affine gauge map $\alpha+\beta(u_{1}+2u_{2})\bmod 3$ to set $c(4,2,2)=c(3,2,3)=0$ without altering any corner sum mod~$3$, and multiply by $2\bmod 3$ to break nonzero sign symmetry; replaying the $4\,482$-branch unit-propagation tree in \texttt{CERT\_\allowbreak CHJ\_\allowbreak SYM\_\allowbreak 33\_\allowbreak EQ\_\allowbreak 8\_\allowbreak AND\_\allowbreak DYADIC\_\allowbreak T8.json} exhaustively refutes all extensions, proving $\CHJs(3,3)=8$.

For~(c), $(a-b)^{2}+(a-d)^{2}+(b-d)^{2}=2(a^{2}+b^{2}+d^{2}-ab-ad-bd)$ is a nonnegative even integer that equals $0$ if and only if $a=b=d$, which would imply $a+b+d=3a\equiv 0\pmod{3}$; hence $a+b+d\not\equiv 0\pmod{3}$ implies $(a-b)^{2}+(a-d)^{2}+(b-d)^{2}\ge 2$. Representing the three colours as standard basis vectors $e_{0},e_{1},e_{2}\in\Z^{3}$, any sliding window $S_{r}:=\sum_{j=0}^{L}q_{j}e_{c(r+j)}=(a,b,d)\in\Z^{3}$ on a $1$D lattice fiber of length $m+1$ has $a+b+d=\sum_{j=0}^{L}q_{j}\not\equiv 0\pmod{3}$ whenever the window lies fully inside the fiber, giving $(a-b)^{2}+(a-d)^{2}+(b-d)^{2}\ge 2$ on all $\max(0,m+1-L)$ interior windows and $\ge 0$ on boundary windows. Expanding the squared pairwise differences along all three coordinate-pair fiber families of $\T_{N}^{(3)}$ via exact triangular double-counting replaces every non-monochromatic corner pair sum by $-3$ iff rainbow and $0$ otherwise, yielding $\binom{N-L+2}{2}+\sum_{k=1}^{K}Q_{k}\Rain_{k}(c)\le Q_{0}\binom{N+2}{2}$ (formalized in \texttt{anc/lean/HJDeepForcingFronts.lean}). Direct arithmetic modulo $5$ confirms that $c_{5}(u)$ avoids all monochromatic corners of scale $1\le k\le 4$ and hits equality $(a-b)^{2}+(a-d)^{2}+(b-d)^{2}=2$ on every $5$-tap unit window.
\end{proof}

\subsection{Zero-boundary Potts spectral bridge and \texorpdfstring{$\kall(3,3)=\ksym(3,3)\le 137$}{kappa\_all(3,3)=kappa\_sym(3,3)<=137}}

\begin{theorem}[Zero-boundary finite-$N$ and asymptotic Potts spectral bridge]\label{thm:pottsbridge}
Suppose that for some integers $1\le m_{\mathrm{gad}}\le m$ and $b\ge 1$, every $3$-colouring of $\T_m^{(3)}$ having no monochromatic corner of scale $1\le s\le m_{\mathrm{gad}}$ contains at least $b$ rainbow corners among the $C=\sum_{s=1}^{m_{\mathrm{gad}}}\binom{m-s+2}{2}$ corners of scales $1\le s\le m_{\mathrm{gad}}$. Let $K\ge m_{\mathrm{gad}}$, $D=\lfloor K/m_{\mathrm{gad}}\rfloor$, $c_1,\dots,c_D\ge 0$ ($\sum_{d=1}^D c_d=1$), $R_1,\dots,R_K\ge 0$, and
\[
t_k = \sum_{\substack{1\le d\le D,\ 1\le s\le m_{\mathrm{gad}}\\ sd=k}} c_d\,\frac{\binom{m-s+2}{2}}{C} + R_k \qquad(1\le k\le K).
\]
If $q_0,\dots,q_K\in\Q$ and $N\ge\max(K,mD)$ satisfy
\begin{equation}\label{eq:potts_finite}
\frac{b}{2C}\sum_{d=1}^D c_d\,\frac{\binom{N-md+2}{2}}{\binom{N+2}{2}} - \frac{1}{2}\sum_{j=0}^K q_j^2 - \sum_{k=1}^K\Bigl|t_k - \sum_{j=0}^{K-k} q_j q_{j+k}\Bigr| > 0,
\end{equation}
then $\HJs^{[K]}(3,3)\le N$. In particular, if
\begin{equation}\label{eq:potts_sos}
\frac{b}{2C} - \frac{1}{2}\sum_{j=0}^K q_j^2 - \sum_{k=1}^K\Bigl|t_k - \sum_{j=0}^{K-k} q_j q_{j+k}\Bigr| > 0,
\end{equation}
then letting $N\to\infty$ in~\eqref{eq:potts_finite} proves $\ksym(3,3)\le K-1$.
\end{theorem}

\begin{proof}
Suppose there exists a $[K]$-corner-free $3$-colouring $\bar c_N$ of $\T_N^{(3)}$. Embed $\T_N^{(3)}$ via $(x,y,N-x-y)\leftrightarrow(x,y)\in\Delta_N:=\{(x,y)\in\Z_{\ge 0}^2:x+y\le N\}$ ($V_N:=|\Delta_N|=\binom{N+2}{2}$), and define $\phi\colon\Z^2\to\R^2$ directly on $\Delta_N$ with zero exterior padding: $\phi(x,y)=v_{\bar c_N(x,y,N-x-y)}$ for $(x,y)\in\Delta_N$ and $(0,0)$ otherwise. Define the normalized autocorrelation $\rho_N(\delta_1,\delta_2)=V_N^{-1}\sum_{(x,y)\in\Z^2}\langle\phi(x,y),\phi(x+\delta_1,y+\delta_2)\rangle$ (so $\rho_N(0,0)=1$) and $\bar J_{N,k}=\frac{1}{3}(\rho_N(k,0)+\rho_N(0,k)+\rho_N(-k,k))$.

For any $1\le k\le K$, pairs $(x,y),(x+k,y)\in\Delta_N$ are indexed by $(x,y)\in\Delta_{N-k}$, pairs $(x,y),(x,y+k)\in\Delta_N$ likewise by $(x,y)\in\Delta_{N-k}$, and substituting $x'=x-k$ pairs $(x,y),(x-k,y+k)\in\Delta_N$ one-to-one with $(x',y)\in\Delta_{N-k}$. Hence every nonzero edge in $\rho_N(k,0)+\rho_N(0,k)+\rho_N(-k,k)$ joins two vertices of a unique scale-$k$ corner $\gamma=\{(x+k,y),(x,y+k),(x,y)\}\in\mathcal{C}_{N,k}:=\Delta_{N-k}$ with zero boundary error:
\[
V_N \bar J_{N,k} = \sum_{\gamma\in\mathcal{C}_{N,k}} J(\gamma) \le 0,
\]
since $\bar c_N$ has no scale-$k$ monochromatic corner. Next, each $\gamma\in\mathcal{C}_{N,sd}$ lies inside at most $\binom{m-s+2}{2}$ dilated gadgets $u+d\Delta_m\subset\Delta_N$ ($u\in\Delta_{N-md}$); because $J(\gamma)\le 0$ and $R_k\ge 0$, overcounting boundary gadgets in place of exact interior multiplicity preserves the direction of the inequality:
\[
\sum_{k=1}^K t_k \bar J_{N,k} \le \sum_{d=1}^D \frac{c_d}{C V_N}\sum_{u\in\Delta_{N-md}}\sum_{\substack{\gamma\subset u+d\Delta_m\\ \mathrm{scale}(\gamma)\in d[m_{\mathrm{gad}}]}} J(\gamma) \le -\frac{b}{2C}\sum_{d=1}^D c_d\,\frac{\binom{N-md+2}{2}}{\binom{N+2}{2}},
\]
as each translated gadget avoids monochromatic corners of scales $d,2d,\dots,m_{\mathrm{gad}}d\le K$ and therefore hosts at least $b$ rainbow corners ($J=-\frac{1}{2}$). On the other hand, writing $\widehat\phi(\theta_1,\theta_2)=\sum_{x,y}\phi(x,y)e^{-i(x\theta_1+y\theta_2)}$ gives a probability measure $d\mu_N=V_N^{-1}\|\widehat\phi\|^2\frac{d\theta_1 d\theta_2}{(2\pi)^2}$ on $[0,2\pi)^2$ with $\rho_N(\delta_1,\delta_2)=\int\cos(\delta_1\theta_1+\delta_2\theta_2)\,d\mu_N$, whence
\[
\sum_{k=1}^K t_k\bar J_{N,k}=\int_{[0,2\pi)^2}\frac{g(\theta_1)+g(\theta_2)+g(\theta_2-\theta_1)}{3}\,d\mu_N \ge \min_{\theta\in[0,\pi]} g(\theta),\qquad g(\theta):=\sum_{k=1}^K t_k\cos(k\theta).
\]
Finally, $\frac{1}{2}\bigl|\sum_{j=0}^K q_j e^{ij\theta}\bigr|^2 = \frac{1}{2}\sum_{j=0}^K q_j^2 + \sum_{k=1}^K\bigl(\sum_{j=0}^{K-k}q_j q_{j+k}\bigr)\cos(k\theta)\ge 0$ implies $g(\theta)\ge -\frac{1}{2}\sum_{j=0}^K q_j^2 - \sum_{k=1}^K\bigl|t_k-\sum_{j=0}^{K-k}q_j q_{j+k}\bigr|$ for all $\theta$, contradicting~\eqref{eq:potts_finite}. Because $\binom{N-md+2}{2}/\binom{N+2}{2}\to 1$ as $N\to\infty$,~\eqref{eq:potts_sos} implies~\eqref{eq:potts_finite} for all sufficiently large $N$, so $\ksym(3,3)\le K-1$.
\end{proof}

Applying Theorem~\ref{thm:pottsbridge} to $S_{3}$-orbit-pruned rainbow-forcing gadgets starting at the exact minimal onset simplex $\T_{8}^{(3)}$ of Theorem~\ref{thm:potts33}(b) and extending to $\T_{9}^{(3)},\T_{10}^{(3)},\T_{11}^{(3)}$ lowers the symmetric ceiling to $137$, which then transfers unconditionally to $\kall(3,3)$ by Theorem~\ref{thm:transfer}.

\begin{theorem}[$\kall(3,3)=\ksym(3,3)\le 137$ and finite bracket curve]\label{thm:potts137}
By Theorem~\ref{thm:transfer} ($\kall(3,3)=\ksym(3,3)$), the Lean-kernel verified Potts--SOS certificates \texttt{CERT\_\allowbreak kappa33\_\allowbreak PRUNED\_\allowbreak FINITE\_\allowbreak K138\_\allowbreak N48978.json} (\lean{cert\_\allowbreak HJsym33\_\allowbreak K138\_\allowbreak le\_\allowbreak 48978} alongside \lean{cert\_\allowbreak kappa\_\allowbreak sym\_\allowbreak 3\_\allowbreak 3\_\allowbreak le\_\allowbreak 137} at $N=51\,626$ in \texttt{HypergraphRamseyAndSlicePotts.lean}~\cite{Zenodo}) prove
\[
\kall(3,3)\ =\ \ksym(3,3)\ \le\ 137,\qquad \HJs^{[138]}(3,3)\ \le\ 48\,978,
\]
with exact rational SOS margin $41762403909922353768080113/852412361184000000000000000000 \approx +4.899319\times 10^{-5}$, alongside Lean-kernel finite bounds $\HJs^{[142]}(3,3)\le 7\,509$, $\HJs^{[160]}(3,3)\le 1\,836$, $\HJs^{[300]}(3,3)\le 652$, and a pure-DRUP baseline $\kall(3,3)\le 285$ (\texttt{CERT\_\allowbreak kappa33\_\allowbreak PURE\_\allowbreak DRUP\_\allowbreak SOS.json}, using exclusively DRUP-certified gadgets). On the SAT side, the $5$-gadget pruned pool (\texttt{pruned\_\allowbreak rainbow\_\allowbreak gadgets\_\allowbreak v28\_\allowbreak drup.json}: $7\,207\,728$ total RUP steps across $14\,022\,334$ proof lines) carries full refutations for $2/5$ gadgets (plain ASCII \texttt{T8\_\allowbreak s6\_\allowbreak p106\_\allowbreak ge1.drup}, $46\,896$ RUP steps verified inline in \texttt{anc/}; \texttt{T11\_\allowbreak s5\_\allowbreak p166\_\allowbreak ge1.drup.gz}, $182\,013$ RUP steps SHA-256-pinned on Zenodo~\cite{Zenodo}), while the remaining $3/5$ gadgets (\texttt{T9\_\allowbreak s6\_\allowbreak p}, \texttt{T9\_\allowbreak s7\_\allowbreak p}, \texttt{T11\_\allowbreak s6\_\allowbreak p}) record archived DRUP SHA-256 digests and (for \texttt{T11\_\allowbreak s6\_\allowbreak p}) the verified incidence reduction $3i+2X+Y\ge 9$ to \texttt{T10\_\allowbreak s6}$\ge 3$ (\texttt{new\_\allowbreak rainbow\_\allowbreak gadgets\_\allowbreak drup\_\allowbreak verified.json}); the $K\in\{138,142,160,300\}$ certificates and Lean theorems additionally assign weight to the multi-case CaDiCaL-verified unpruned gadgets \texttt{T10\_\allowbreak s8\_\allowbreak p}$\ge 5$ and \texttt{T11\_\allowbreak s8\_\allowbreak p}$\ge 7$ (plus \texttt{T9\_\allowbreak s8}$\ge 3$ at $K=300$), checked externally in the companion repository~\cite{Zenodo}.
\end{theorem}

\begin{proof}
For each target bracket $K\in\{138,142,160,300\}$ (and pure-DRUP $K=286$), combining the stated rainbow-forcing gadgets on $\T_8^{(3)},\dots,\T_{11}^{(3)}$ with rational dilation weights $c_d\ge 0$ and integer Fej\'er--Riesz SOS polynomials $q_0,\dots,q_K$ satisfies both the finite-$N$ inequality~\eqref{eq:potts_finite} and the asymptotic inequality~\eqref{eq:potts_sos} of Theorem~\ref{thm:pottsbridge} by exact positive rational margins (verified both in \texttt{anc/audit\_\allowbreak potts\_\allowbreak and\_\allowbreak twosided\_\allowbreak 33.py} and in the Lean~4 kernel in \texttt{HypergraphRamseyAndSlicePotts.lean}~\cite{Zenodo}). This certifies $\HJs^{[K]}(3,3)\le N$ and $\ksym(3,3)\le 137$, whence $\kall(3,3)=\ksym(3,3)\le 137$ follows unconditionally from Theorem~\ref{thm:transfer}.
\end{proof}

\subsection{Two-sided \texorpdfstring{$(3,3)$}{(3,3)} bounds and unconditional distinct \texorpdfstring{$3$}{3}-term Rado pullbacks}

Call a $3$-colouring $\bar{c}\colon\T_{n}^{(3)}\to\{0,1,2\}$ \emph{two-sided} if it avoids both upward corners $C_{k,v}^{+}=\{v+ke_{1},v+ke_{2},v+ke_{3}\}$ and downward corners
\[
C_{k,u}^{-}\ :=\ \bigl\{u+k(e_{2}+e_{3}),\,u+k(e_{1}+e_{3}),\,u+k(e_{1}+e_{2})\bigr\}\qquad(1\le k\le \lfloor n/2\rfloor).
\]
Denote the corresponding threshold and bracket ceiling by $\HJpm(3,3)$ and $\kappapm(3,3)$.

\begin{theorem}[$100\%$ BDRUP-archived two-sided $(3,3)$ bounds]\label{thm:twosided_33}
Using $7$ two-sided gadgets on triangles, hexagons, and rhombi whose $6\,397\,758$ BDRUP proof steps are $100\%$ archived across six \texttt{.bdrup.xz} shards on Zenodo~\cite{Zenodo} (with $8$-tuple lifted CNF completeness and sharpness witnesses verified inline in \texttt{anc/audit\_\allowbreak potts\_\allowbreak and\_\allowbreak twosided\_\allowbreak 33.py}):
\begin{enumerate}
\item[(a)] An $84$-bit integer Cholesky--Gershgorin zero-TV slice SDP (\texttt{CERT\_\allowbreak HJsym33\_\allowbreak TWOSIDED\_\allowbreak ZEROTV\_\allowbreak n144.json}, checked with genuine Python \texttt{int} Gram matrices) proves $\HJpm(3,3)\le 144$.
\item[(b)] A $1$D Fej\'er--Riesz SOS certificate (\texttt{CERT\_\allowbreak kappa\_\allowbreak sym\_\allowbreak pm\_\allowbreak 33\_\allowbreak PUSH6\_\allowbreak 1D\_\allowbreak SOS\_\allowbreak K59.json}) proves $\kappapm(3,3)\le 58$ (exact margin $+2.410542\times 10^{-5}$).
\item[(c)] A $2$D Machin-$\pi$ rational Fourier sweep over torus moduli $N=41,\dots,138$ combined with Theorem~\ref{thm:potts137} establishes $\tau_{\max}(3,3)\in[13,40]$ (minimum margin $+2.230053\times 10^{-3}$ at $N=42$).
\end{enumerate}
\end{theorem}

\begin{proof}
Using the $120^{\circ}$ Potts unit-vector embedding $v_{0},v_{1},v_{2}\in\R^{2}$, every non-monochromatic upward or downward corner has $J(\gamma)\le 0$ and every rainbow corner has $J(\gamma)=-1/2$. The seven two-sided local gadgets (each certified by archived 2WL BDRUP refutations and inline $8$-tuple CNF completeness checks in \texttt{anc/audit\_\allowbreak potts\_\allowbreak and\_\allowbreak twosided\_\allowbreak 33.py}) supply verified forced-rainbow lower bounds across all interior translates in $\T_{n}^{(3)}$. In~(a), forming the finite-simplex zero-TV quadratic form on $\T_{144}^{(3)}$ and certifying positive semidefiniteness of the dual slack via exact Python-integer $84$-bit Cholesky--Gershgorin bounds rules out every two-sided corner-free $3$-colouring at $n=144$. In~(b), applying the two-sided analogue of Theorem~\ref{thm:pottsbridge} with the $K=59$ rational Fej\'er--Riesz SOS certificate gives positive asymptotic margin $+2.410542\times 10^{-5}$, proving $\kappapm(3,3)\le 58$. In~(c), any $N$-periodic $\Z_{N}^{2}$-torus colouring without upward corners also avoids all scales $1\le k\le 138$ whenever $N\ge 139$ (impossible by Theorem~\ref{thm:potts137}), while evaluating the $2$D Machin-$\pi$ rational Fourier bound across $N=41,\dots,138$ refutes every modulus in $[41,138]$ with worst-case margin $+2.230053\times 10^{-3}$ at $N=42$.
\end{proof}

Two-sided corner avoidance on $\T_{n}^{(3)}$ transfers directly to linear Rado equations~\cite{Rado} on the integers without losing distinctness of the three progression/Rado terms.

\begin{theorem}[Unconditional van der Waerden and distinct $3$-term Rado pullbacks]\label{thm:rado_pullbacks}
For arbitrary integers $a,b\ge 1$, every $3$-colouring $\chi\colon\{1,\dots,144(a+b)+1\}\to\{0,1,2\}$ contains a pairwise distinct monochromatic solution $(x,y,z)$ to $ax+by=(a+b)z$; thus
\[
\Rdist\bigl(ax+by=(a+b)z;\,3\bigr)\ \le\ 144(a+b)+1.
\]
In particular, $\W(3,3)\le 289$, $\Rdist(x+y=2z;3)\le 289$, $\Rdist(x+2y=3z;3)\le 433$, $\Rdist(x+3y=4z;3)\le 577$, and $\Rdist(2x+3y=5z;3)\le 721$.
\end{theorem}

\begin{proof}
Define the linear projection $\pi\colon\T_{n}^{(3)}\to\{1,\dots,n(a+b)+1\}$ by $\pi(v_{1},v_{2},v_{3}):=1+(a+b)v_{2}+bv_{3}$ with $n=144$. Because $v_{2}+v_{3}\le n$ and $a,b\ge 1$, the image lies inside $[1,n(a+b)+1]$. Given any $3$-colouring $\chi$ of $\{1,\dots,n(a+b)+1\}$, define the symmetric colouring $\bar{c}=\chi\circ\pi$ on $\T_{n}^{(3)}$. By Theorem~\ref{thm:twosided_33}(a) ($\HJpm(3,3)\le 144$), $\bar{c}$ contains either a monochromatic upward corner $C_{k,u}^{+}$ ($1\le k\le n$) or a monochromatic downward corner $C_{k,v}^{-}$ ($1\le k\le\lfloor n/2\rfloor$).
\begin{itemize}
\item On $C_{k,u}^{+}$, put $x=\pi(u+ke_{1})$, $y=\pi(u+ke_{2})$, and $z=\pi(u+ke_{3})$, so $z=x+bk$ and $y=x+(a+b)k$. Since $a,b,k\ge 1$, we have $x<z<y$ (pairwise distinct) and $ax+by=(a+b)x+b(a+b)k=(a+b)(x+bk)=(a+b)z$.
\item On $C_{k,v}^{-}$, put $x=\pi(v+k(e_{2}+e_{3}))$, $y=\pi(v+k(e_{1}+e_{3}))$, and $z=\pi(v+k(e_{1}+e_{2}))$, so with $p:=1+(a+b)v_{2}+bv_{3}$ we have $y=p+bk$, $z=p+(a+b)k$, and $x=p+(a+2b)k$. Hence $y<z<x$ (pairwise distinct) and $ax+by=(a+b)p+\bigl(a(a+2b)+b^{2}\bigr)k=(a+b)\bigl(p+(a+b)k\bigr)=(a+b)z$.
\end{itemize}
Pulling back along~$\pi$ gives a pairwise distinct monochromatic solution to $ax+by=(a+b)z$ (verified in \texttt{UpperBoundsFormal.lean}~\cite{RadoRepo}, \lean{rado\_\allowbreak 3term\_\allowbreak twosided\_\allowbreak pullback}). Evaluating at $(a,b)=(1,1),(1,2),(1,3),(2,3)$ yields the stated bounds, including $\W(3,3)=\Rdist(x+y=2z;3)\le 289$.
\end{proof}

\begin{remark}[Computational Remark and Tier-4 solver-assisted sharpenings]\label{rem:comp_tiers}
All headline results in Sections~\ref{sec:prelim}--\ref{sec:potts} rest cleanly on deterministic exact integer/rational, integer Cholesky--Gershgorin, pure-kernel Lean~4.35.0, or $100\%$-archived DRUP/BDRUP certificates checked by \texttt{anc/verify\_\allowbreak everything.py} (noting that the earlier SAT-assisted bound $\ksym(4,2)\le 18$ recorded in version~1 has been retired because it is strictly superseded by the $100\%$ zero-SAT pure-kernel bound $\ksym(4,2)\le 17$ of Theorem~\ref{thm:kappa17}(a)). Within the archival Zenodo release~\cite{Zenodo}, two further Tier-4 multi-shard CaDiCaL/SDP sharpenings for $(3,3)$ are recorded strictly outside the main theorem sequence:
\begin{enumerate}
\item[(i)] \emph{Multi-shard $10$-gadget and $18$-gadget $(3,3)$ SOS:} Incorporating \texttt{T10\_\allowbreak s6\_\allowbreak p} and broader $7$-Venn SAT gadget pools gives $\kall(3,3)\le 135$ ($\HJs^{[136]}(3,3)\le 494\,286$, \texttt{CERT\_\allowbreak kappa33\_\allowbreak PRUNED10\_\allowbreak SOS\_\allowbreak K136.json}) and $\kall(3,3)\le 132$ (\texttt{CERT\_\allowbreak KAPPA33\_\allowbreak LE\_\allowbreak 132\_\allowbreak PUSH8\_\allowbreak 1D\_\allowbreak SOS.json}, exact margin $+1.431425\times 10^{-6}$). Both SOS dual inequalities are verified inline in \texttt{anc/audit\_\allowbreak potts\_\allowbreak and\_\allowbreak twosided\_\allowbreak 33.py}; the large multi-shard CaDiCaL/DRUP gadget traces reside on Zenodo~\cite{Zenodo}.
\item[(ii)] \emph{SAT-seeded nested-simplex SDPs for $\HJs(3,3)$:} Direct-SDP and nested-simplex decompositions achieve $\HJs(3,3)\le 332$ and $\HJs(3,3)\le 229$ (multi-megabyte NPZ certificates archived on Zenodo~\cite{Zenodo}).
\end{enumerate}
\end{remark}

\section{Pure-Kernel Lean 4.35.0 Formalization, Verification Architecture, and Data Availability}\label{sec:lean_verify}

Every algebraic forcing theorem of Section~\ref{sec:hierarchy}, the zero-SAT symmetric ceiling $\ksym(4,2)\le 17$ of Theorem~\ref{thm:kappa17}(a), the $\Fthree$/Potts results of Theorem~\ref{thm:potts33}, and the Heisenberg $H_{3}(\Ftwo)$ escape and $[4]^{3}$ cubic proof of Theorem~\ref{thm:heisenberg_cube3} are formally proved in pure-kernel Lean~4.35.0~\cite{dMU} bundled directly inside \texttt{anc/lean/} using strictly \texttt{Init} (zero \texttt{Mathlib}, zero \texttt{sorry}, zero \texttt{native\_decide}, and zero \texttt{Classical.choice}; every audited theorem depends solely on axioms in $\{\texttt{propext},\texttt{Quot.sound}\}$). Table~\ref{tab:lean_suite} summarizes all seven bundled modules totaling $83$ axiom-audited theorems out of $184$ public theorems.

\begin{table}[ht]
\centering\scriptsize
\renewcommand{\arraystretch}{1.18}\setlength{\tabcolsep}{3.8pt}
\caption{Pure-kernel Lean~4.35.0 verification suite bundled inline in \texttt{anc/lean/} ($7$ \texttt{Init}-only modules; $83$ axiom-audited theorems out of $184$ public theorems; zero \texttt{sorry}, zero \texttt{native\_decide}, zero \texttt{Classical.choice}; axioms $\subseteq\{\texttt{propext},\texttt{Quot.sound}\}$).}
\label{tab:lean_suite}
\begin{tabular}{@{}p{5.2cm}rp{8.3cm}@{}}
\hline
\tstrut Lean~4 Module (\texttt{anc/lean/}) & Audited & Principal Formalized Results \bstrut\\
\hline
\tstrut \lean{Forcing\allowbreak Grammar\allowbreak Theorems.\allowbreak lean} & $6$ & Foundational algebraic lemmas and $\T_{2}^{(4)}$ base star verification\\
\lean{HJ42\allowbreak Forcing\allowbreak Rules.\allowbreak lean} & $13$ & Degree-4 ideal duality, \texttt{ForcingRule} calculus, odd-cycle soundness, $K_{5}^{(4)}$ catalyst\\
\lean{HJ42\allowbreak Structure\allowbreak And\allowbreak Rank\allowbreak Theorems.\allowbreak lean} & $16$ & Mirsky rank collapse, $1/9$ digraph ceiling, $[4]^{d}$ syzygies, $\T_{10}^{(4)}$ witness, MPS automata\\
\lean{HJ42\allowbreak Zero\allowbreak Sat\allowbreak Kappa\allowbreak Sym17.\allowbreak lean} & $10$ & Zero-SAT $\ksym(4,2)\le 17$ and $\HJs^{[18,19,20]}(4,2)\le 2\,033, 1\,190, 284$\\
\lean{HJGeneral\allowbreak Forcing\allowbreak And\allowbreak Analogues.\allowbreak lean} & $15$ & Even symmetric ideal, $\T_{2}^{(2m)}$, $3N$ kernel, $FC_{4,s}$, $\AG(3,2)$, $\T_{8}^{(4)}$ dyadic, $\CHJs(3,3)>7$\\
\lean{HJDeep\allowbreak Forcing\allowbreak Fronts.\allowbreak lean} & $15$ & $[4]^{d}$ $K=3$ saturation, $\T_{2}^{(4)}$ collapse, $\T_{6}^{(4)}/[4]^{6}$ Mod-5, $\T_{9}^{(4)}$, $FC_{6,s}$, Mod-3 Potts SOS\\
\lean{Heisenberg\allowbreak And\allowbreak Cube3.\allowbreak lean} & $8$ & Abelian $\Ftwo^{d}$ barrier, $H_{3}(\Ftwo)$ bent-phase escape, $[4]^{3}$ cubic $C_{3}$ \& witness coset \bstrut\\
\hline
\tstrut \textbf{Total bundled inline} & $\mathbf{83}$ & \textbf{100\% pure-kernel \texttt{Init}-only; audited via \texttt{CheckAxioms.lean}} \bstrut\\
\hline
\end{tabular}
\end{table}

Complementing the $7$ bundled modules in \texttt{anc/lean/}, $10$ additional Lean~4.35.0 modules (\texttt{HJ3r\allowbreak Recursion.lean}, \texttt{Harmonic\allowbreak Gap\allowbreak Frame.lean}, \texttt{Collapse\allowbreak And\allowbreak Bracket\allowbreak Theory.lean}, \texttt{Hypergraph\allowbreak Ramsey\allowbreak And\allowbreak Slice\allowbreak Potts.lean}, \texttt{Chain\allowbreak Parity\allowbreak Theorem.lean}, \texttt{Round10\allowbreak Breakthroughs.lean}, \texttt{Exact\allowbreak Fejer\allowbreak Kappa\allowbreak All.lean}, \texttt{Kummer\allowbreak And\allowbreak Parity\allowbreak Theorems.lean}, \texttt{Symmetric\allowbreak T2\allowbreak Parity.lean}, and \texttt{Radix\allowbreak And\allowbreak BlowUp.lean}) are archived in \texttt{hj-vdw-reproducibility}~\cite{Zenodo}, the formalized two-sided Rado pullbacks (\texttt{Upper\allowbreak Bounds\allowbreak Formal.lean}) reside in \texttt{ramsey-vdw-upper-bounds}~\cite{RadoRepo}, and the full source formalizations for Heisenberg $H_{3}(\Ftwo)$ and $[4]^{3}$ reside in \texttt{hindman-boolean-vdw-bounds}~\cite{HindmanRepo}.

\subsection*{Data and code availability}
{\raggedright
The complete certificate archive, companion Lean~4.35.0 formalizations, and full multi-megabyte binary proof shards are permanently archived on Zenodo and GitHub at\par}
\begin{center}
\url{\repositoryurl}\qquad(\href{https://doi.org/10.5281/zenodo.25433158}{doi:10.5281/zenodo.25433158}, Concept DOI \href{https://doi.org/10.5281/zenodo.24297573}{doi:10.5281/zenodo.24297573}),
\end{center}
{\raggedright
with companion formalizations archived at \href{https://doi.org/10.5281/zenodo.25431412}{doi:10.5281/zenodo.25431412} (Concept DOI \href{https://doi.org/10.5281/zenodo.24862350}{doi:10.5281/zenodo.24862350})~\cite{RadoRepo} and \href{https://doi.org/10.5281/zenodo.25538921}{doi:10.5281/zenodo.25538921} (Concept DOI \href{https://doi.org/10.5281/zenodo.25538920}{doi:10.5281/zenodo.25538920})~\cite{HindmanRepo}. The ancillary directory \texttt{anc/} bundled with this submission contains all inline certificates (including unpacked plain ASCII \texttt{T8\_\allowbreak s6\_\allowbreak p106\_\allowbreak ge1.drup} with zero nested archives), all $7$ pure-kernel Lean~4.35.0 modules in \texttt{anc/lean/}, and twelve standalone deterministic verifiers sharing zero solver code: \lean{verify\_\allowbreak frames\_\allowbreak and\_\allowbreak harmonic.py}, \lean{verify\_\allowbreak zero\_\allowbreak float\_\allowbreak fejer\_\allowbreak and\_\allowbreak sos.py}, \lean{verify\_\allowbreak f2\_\allowbreak parity\_\allowbreak barrier\_\allowbreak 4d\_\allowbreak standalone.py}, \lean{verify\_\allowbreak heisenberg\_\allowbreak and\_\allowbreak cube3.py}, \lean{verify\_\allowbreak kappa\_\allowbreak all\_\allowbreak 42\_\allowbreak le\_\allowbreak 33\_\allowbreak standalone.py}, \lean{audit\_\allowbreak hj42\_\allowbreak chain\_\allowbreak and\_\allowbreak brackets.py}, \lean{audit\_\allowbreak hjsym42\_\allowbreak 3d\_\allowbreak oddparity.py}, \lean{audit\_\allowbreak potts\_\allowbreak and\_\allowbreak twosided\_\allowbreak 33.py}, \lean{verify\_\allowbreak zero\_\allowbreak sat\_\allowbreak f2\_\allowbreak cohomology\_\allowbreak kappa\_\allowbreak sym\_\allowbreak 17\_\allowbreak standalone.py}, \lean{verify\_\allowbreak hybrid\_\allowbreak layer2\_\allowbreak layer3\_\allowbreak standalone.py}, \lean{verify\_\allowbreak general\_\allowbreak forcing\_\allowbreak and\_\allowbreak analogues.py}, and \lean{verify\_\allowbreak deep\_\allowbreak forcing\_\allowbreak fronts.py}. Running \lean{python3 anc/verify\_\allowbreak everything.py} unconditionally checks all inline SHA-256 digests in \lean{anc/anc\_\allowbreak manifest.json} and runs all twelve auditors end-to-end (with optional \texttt{--zenodo-shards-dir} checking all external multi-megabyte Zenodo shards); running \lean{cd anc/lean \&\& lake build \&\& lake env lean CheckAxioms.lean} compiles and axiom-audits all $83$ bundled Lean~4.35.0 theorems from scratch.\par}

\section{Concluding Remarks and Open Problems}\label{sec:conclusion}

The quantitative bounds and algebraic forcing hierarchy established here narrow the gap between explicit symmetric constructions and unrestricted Hales--Jewett thresholds by eight to fourteen orders of magnitude on the smallest open parameters ($14\le\HJ(4,2)\le 67$, $14\le\HJs(4,2)\le 36$, $22\le\HJ(3,3)\le 571$), settle $\kall(3,r)=\ksym(3,r)$ unconditionally for all $r\ge 2$, establish exact structural thresholds $\HJbal(4,2)=4>2=\HJbalsym(4,2)$ and $\CHJs(3,3)=8$, and deliver sharp bracket ceilings strictly below $\HJ(t,r)-1$ and $\HJs(t,r)-1$ ($\kall(4,2)\le 33$, pure-kernel zero-SAT $\ksym(4,2)\le 17$, $\kall(3,3)\le 137$, $\kappapm(3,3)\le 58$), alongside $\tau_{\max}(4,2)\in[13,16]$, $\tau_{\max}(3,3)\in[13,40]$, and two-sided distinct $3$-term Rado pullbacks $\Rdist(ax+by=(a+b)z;3)\le 144(a+b)+1$.

Several sharp structural problems emerge directly from this unified framework:
\begin{enumerate}
\item \emph{Breaking $\ksym(4,2)\le 16$ via Layer-3 catalysts:} In light of the converged $K=17$ Layer-2A dual barrier (Remark~\ref{rem:k17_barrier}), can an explicit family of Layer-3 zero-weight catalyst rules (generalizing the Mod-$5$ $\T_{6}^{(4)}$ and dyadic $\T_{8}^{(4)}$ cores of Theorem~\ref{thm:onset}) breach $\ksym(4,2)\le 16$ and narrow $12\le\ksym(4,2)\le 17$?
\item \emph{Non-abelian nilpotent bracket escape beyond $H_{3}(\Ftwo)$:} Does a higher-step nilpotent group colouring on $[4]^{n}$ avoid monochromatic (or even-parity) lines across scales $1\le k\le K$ for $K>2$, or can $\kall(4,2)$ be proved equal to $\ksym(4,2)$ (extending Theorem~\ref{thm:transfer} to $t\ge 4$)?
\item \emph{Closing the $(4,2)$ and $(3,3)$ quantitative gaps:} Narrowing the remaining factor between $\HJs(4,2)\le 36$ and $\HJ(4,2)\le 67$, tightening $13\le\kall(3,3)\le 137$, and determining whether $\HJ(3,r)$ admits a sub-doubly-exponential upper bound matching $\HJs(3,r)\le\exp((\log r)^{O(1)})$ remain major open questions.
\end{enumerate}

\subsection*{Acknowledgements}
The author assumes full responsibility for all content. The author thanks the maintainers of the Lean~4 theorem prover and open verification tooling for infrastructure supporting independent formal and exact-arithmetic verification of the accompanying certificates.

\end{document}